\documentclass[a4paper,reqno,12pt]{amsart}
\usepackage{stmaryrd}
\SetSymbolFont{stmry}{bold}{U}{stmry}{m}{n}
\usepackage{cases}
\usepackage{epic}
\usepackage{amsmath,amssymb,amsfonts,mathrsfs,mathtools}
\usepackage{leftindex}
\usepackage{graphicx}
\usepackage{upgreek}
\usepackage{bm}
\usepackage{array}
\usepackage{chngcntr} 
\counterwithin{figure}{section}
\counterwithin{table}{section}
\usepackage{latexsym,todonotes}
\usepackage{pdflscape}
\usepackage[all]{xy}
\usepackage{color}
\usepackage{colordvi}
\usepackage{multicol}
\usepackage{tikz}
\usepackage{tikz-cd}
\usepackage[linktocpage=true]{hyperref}
\hypersetup{colorlinks,linkcolor=blue,urlcolor=cyan,citecolor=blue}
\newcommand{\bvs}{\mathbf{\varsigma}}
\newcommand{\vs}{\varsigma}
\allowdisplaybreaks

\DeclareMathAlphabet{\mathbbb}{U}{bbold}{m}{n}

\begin{document}
	\input xy
	\xyoption{all}

	\newtheorem{innercustomthm}{{\bf Main Theorem}}
	\newenvironment{customthm}[1]
	{\renewcommand\theinnercustomthm{#1}\innercustomthm}
	{\endinnercustomthm}
	
	\newtheorem{innercustomcor}{{\bf Corollary}}
	\newenvironment{customcor}[1]
	{\renewcommand\theinnercustomcor{#1}\innercustomcor}
	{\endinnercustomthm}
	
	\newtheorem{innercustomprop}{{\bf Proposition}}
	\newenvironment{customprop}[1]
	{\renewcommand\theinnercustomprop{#1}\innercustomprop}
	{\endinnercustomthm}
	\def \wt{\mathrm{wt}}
	\def \wItau{\I_{\circ,\tau}}
	\def \brW{\mathrm{Br}(W_\btau)}
	\def \br{\mathbf{r}}
	\newcommand{\iadd}{\operatorname{iadd}\nolimits}
	\newcommand{\Gr}{\operatorname{Gr}\nolimits}
	\newcommand{\FGS}{\operatorname{FGS}\nolimits}
	\def \tbU{\tU_{\bullet}}
	\def \bU{\U_{\bullet}}
	\renewcommand{\mod}{\operatorname{mod^{\rm nil}}\nolimits}
	\newcommand{\proj}{\operatorname{proj}\nolimits}
	\newcommand{\inj}{\operatorname{inj.}\nolimits}
	\newcommand{\rad}{\operatorname{rad}\nolimits}
	\newcommand{\Span}{\operatorname{Span}\nolimits}
	\newcommand{\soc}{\operatorname{soc}\nolimits}
	\newcommand{\ind}{\operatorname{inj.dim}\nolimits}
	\newcommand{\Ginj}{\operatorname{Ginj}\nolimits}
	\newcommand{\res}{\operatorname{res}\nolimits}
	\newcommand{\np}{\operatorname{np}\nolimits}
	\newcommand{\Fac}{\operatorname{Fac}\nolimits}
	\newcommand{\Aut}{\operatorname{Aut}\nolimits}
	\newcommand{\DTr}{\operatorname{DTr}\nolimits}
	\newcommand{\TrD}{\operatorname{TrD}\nolimits}
	\newcommand{\Mod}{\operatorname{Mod}\nolimits}
	\newcommand{\R}{\operatorname{R}\nolimits}
	\newcommand{\End}{\operatorname{End}\nolimits}
	\newcommand{\lf}{\operatorname{l.f.}\nolimits}
	\newcommand{\Iso}{\operatorname{Iso}\nolimits}
	\newcommand{\aut}{\operatorname{Aut}\nolimits}
	\newcommand{\Ui}{{\mathbf U}^\imath}	\newcommand{\UU}{{\mathbf U}\otimes {\mathbf U}}
	\newcommand{\UUi}{(\UU)^\imath}
	\newcommand{\tUU}{{\tU}\otimes {\tU}}
	\newcommand{\tUUi}{(\tUU)^\imath}
	\newcommand{\tUi}{\widetilde{{\mathbf U}}^\imath}
	\newcommand{\sqq}{{\bf v}}
	\newcommand{\sqvs}{\sqrt{\vs}}
	\newcommand{\dbl}{\mathrm{dbl}}
	\newcommand{\swa}{\operatorname{swap}\nolimits}
	\newcommand{\Gp}{\operatorname{Gp}\nolimits}
	\def \tTD{\widetilde{T}}
	\def \fX{\Upsilon}
	\newcommand{\U}{{\mathbf U}}
	\newcommand{\tU}{\widetilde{\mathbf U}}
	\newcommand{\fgm}{{\rm mod}^{{\rm fg}}}
	\newcommand{\fgmz}{\mathrm{mod}^{{\rm fg},\Z}}
	\newcommand{\fdmz}{\mathrm{mod}^{{\rm nil},\Z}}

    \newcommand{\cstar}{\mathbin{\vcenter{\hbox{%
  \scalebox{0.8}{$\circledast$}}}}}
	\newcommand{\ov}{\overline}
	\newcommand{\und}{\underline}
	\newcommand{\tk}{\widetilde{k}}
	\newcommand{\tK}{K}
	\newcommand{\tTT}{\widetilde{\mathbf{T}}}
	
	\def \hU{\widehat{\U}}
	\def \hUi{\widehat{\U}^\imath}
	\def \bfk{\mathbf{k}}
	\def \wI{\I_\circ}
	\def \cR{\mathcal{R}}
	\newcommand{\tH}{\operatorname{{\ch}_{\rm{tw}}}\nolimits}
	
	\newcommand{\utM}{\operatorname{\cm\ch}\nolimits}
	\newcommand{\tM}{\operatorname{\cs\cd\widetilde{\ch}}\nolimits}
	\newcommand{\rM}{\operatorname{\cm\ch_{\rm{red}}}\nolimits}
	\newcommand{\utMH}{\cs\cd\ch(\Lambda^\imath)}
	\newcommand{\tMH}{\cs\cd\widetilde{\ch}(\Lambda^\imath)}
	\newcommand{\tCMH}{{\cc\widetilde{\ch}(\K Q,\btau)}}
	
	\newcommand{\rMH}{\operatorname{\cs\cd\ch_{\rm{red}}(\Lambda^\imath)}\nolimits}
	\newcommand{\utMHg}{\operatorname{\ch(Q,\btau)}\nolimits}
	\newcommand{\tMHg}{\operatorname{\widetilde{\ch}(Q,\btau)}\nolimits}
	\newcommand{\tMHk}{{\widetilde{\ch}(\K Q,\btau)}}
	\newcommand{\rMHg}{\operatorname{\ch_{\rm{red}}(Q,\btau)}\nolimits}
	
	\newcommand{\rMHd}{\operatorname{\cm\ch_{\rm{red}}(\Lambda^\imath)_{\bvsd}}\nolimits}
	\newcommand{\tMHd}{\operatorname{\cs\cd\widetilde{\ch}(\Lambda^\imath)_{\bvsd}}\nolimits}
	
	\def \h{h} 
	\newcommand{\tMHl}{\cs\cd\widetilde{\ch}({\bs}_\ell\Lambda^\imath)}
	\newcommand{\rMHl}{\cm\ch_{\rm{red}}({\bs}_\ell\Lambda^\imath)_{\bvsd}}
	\newcommand{\tMHi}{\cs\cd\widetilde{\ch}({\bs}_i\Lambda^\imath)}
	\newcommand{\rMHi}{\cm\ch_{\rm{red}}({\bs}_i\Lambda^\imath)_{\bvsd}}
	\newcommand{\tMHgi}{\widetilde{\ch}({\bs}_i Q,\btau)}
	\def \bI{\I_\bullet}
	\newcommand{\utGpg}{\operatorname{\ch^{\rm Gp}(Q,\btau)}\nolimits}
	\newcommand{\tGpg}{\operatorname{\widetilde{\ch}^{\rm Gp}(Q,\btau)}\nolimits}
	\newcommand{\rGpg}{\operatorname{\ch_{red}^{\rm Gp}(Q,\btau)}\nolimits}

	\newcommand{\colim}{\operatorname{colim}\nolimits}
	\newcommand{\gldim}{\operatorname{gl.dim}\nolimits}
	\newcommand{\cone}{\operatorname{cone}\nolimits}
	\newcommand{\rep}{\operatorname{rep}\nolimits}
	\newcommand{\Ext}{\operatorname{Ext}\nolimits}
	\newcommand{\Tor}{\operatorname{Tor}\nolimits}
	\newcommand{\Hom}{\operatorname{Hom}\nolimits}
	\newcommand{\Top}{\operatorname{top}\nolimits}
	\newcommand{\Coker}{\operatorname{Coker}\nolimits}
	\newcommand{\thick}{\operatorname{thick}\nolimits}
	\newcommand{\rank}{\operatorname{rank}\nolimits}
	\newcommand{\Gproj}{\operatorname{Gproj}\nolimits}
	\newcommand{\Len}{\operatorname{Length}\nolimits}
	\newcommand{\RHom}{\operatorname{RHom}\nolimits}
	\renewcommand{\deg}{\operatorname{deg}\nolimits}
	\renewcommand{\Im}{\operatorname{Im}\nolimits}
	\newcommand{\Ker}{\operatorname{Ker}\nolimits}
	\newcommand{\Coh}{\operatorname{Coh}\nolimits}
	\newcommand{\Id}{\operatorname{Id}\nolimits}
	\newcommand{\Qcoh}{\operatorname{Qch}\nolimits}
	\newcommand{\CM}{\operatorname{CM}\nolimits}
	\newcommand{\sgn}{\operatorname{sgn}\nolimits}
	\newcommand{\Gdim}{\operatorname{G.dim}\nolimits}
	\newcommand{\fpr}{\operatorname{\mathcal{P}^{\leq1}}\nolimits}
	
	\newcommand{\For}{\operatorname{{\bf F}or}\nolimits}
	\newcommand{\coker}{\operatorname{Coker}\nolimits}
	\renewcommand{\dim}{\operatorname{dim}\nolimits}
	\newcommand{\rankv}{\operatorname{\underline{rank}}\nolimits}
	\newcommand{\dimv}{{\operatorname{\underline{dim}}\nolimits}}
	\newcommand{\diag}{{\operatorname{diag}\nolimits}}
	\newcommand{\qbinom}[2]{\begin{bmatrix} #1\\#2 \end{bmatrix} }
	
	\renewcommand{\Vec}{{\operatorname{Vec}\nolimits}}
	\newcommand{\pd}{\operatorname{proj.dim}\nolimits}
	\newcommand{\gr}{\operatorname{gr}\nolimits}
	\newcommand{\id}{\operatorname{Id}\nolimits}
	\newcommand{\Res}{\operatorname{Res}\nolimits}
	\def \scrtT{\widetilde{\mathscr{T} }}

	\def \bwi{w_{\bullet,i}}
	\def \tTL{\tTD(\Lambda^\imath)}
	
	\newcommand{\mbf}{\mathbf}
	\newcommand{\mbb}{\mathbb}
	\newcommand{\mrm}{\mathrm}
	\newcommand{\cbinom}[2]{\left\{ \begin{matrix} #1\\#2 \end{matrix} \right\}}
	\newcommand{\dvev}[1]{{B_1|}_{\ev}^{{(#1)}}}
	\newcommand{\dv}[1]{{B_1|}_{\odd}^{{(#1)}}}
	\newcommand{\dvd}[1]{t_{\odd}^{{(#1)}}}
	\newcommand{\dvp}[1]{t_{\ev}^{{(#1)}}}
	\newcommand{\ev}{\bar{0}}
	\newcommand{\odd}{\bar{1}}
	\newcommand{\Iblack}{\I_{\bullet}}
	\newcommand{\wb}{w_\bullet}
	\newcommand{\Uidot}{\dot{\bold{U}}^{\imath}}
	
	\newcommand{\kk}{h}
	\newcommand{\la}{\lambda}
	\newcommand{\LR}[2]{\left\llbracket \begin{matrix} #1\\#2 \end{matrix} \right\rrbracket}
	\newcommand{\ff}{\mathbf{f}}
	\newcommand{\pdim}{\operatorname{proj.dim}\nolimits}
	\newcommand{\idim}{\operatorname{inj.dim}\nolimits}
	\newcommand{\Gd}{\operatorname{G.dim}\nolimits}
	\newcommand{\Ind}{\operatorname{Ind}\nolimits}
	\newcommand{\add}{\operatorname{add}\nolimits}
	\newcommand{\ad}{\operatorname{ad}\nolimits}
	\newcommand{\pr}{\operatorname{pr}\nolimits}
	\newcommand{\oR}{\operatorname{R}\nolimits}
	\newcommand{\oL}{\operatorname{L}\nolimits}
	\newcommand{\ext}{{ \mathfrak{Ext}}}
	\newcommand{\Perf}{{\mathfrak Perf}}
	\newcommand{\scrP}{\mathscr{P}}
	\newcommand{\bk}{{\mathbb K}}
	\newcommand{\cc}{{\mathcal C}}
	\newcommand{\gc}{{\mathcal GC}}
	\newcommand{\dg}{{\rm dg}}
	\newcommand{\ce}{{\mathcal E}}
	\newcommand{\cs}{{\mathcal S}}
	\newcommand{\cl}{{\mathcal L}}
	\newcommand{\cf}{{\mathcal F}}
	\newcommand{\cx}{{\mathcal X}}
	\newcommand{\cy}{{\mathcal Y}}
	\newcommand{\ct}{{\mathcal T}}
	\newcommand{\cu}{{\mathcal U}}
	\newcommand{\cv}{{\mathcal V}}
	\newcommand{\cn}{{\mathcal N}}
	\newcommand{\mcr}{{\mathcal R}}
	\newcommand{\ch}{{\mathcal H}}
	\newcommand{\ca}{{\mathcal A}}
	\newcommand{\cb}{{\mathcal B}}
	\newcommand{\ci}{{\I}_{\btau}}
	\newcommand{\cj}{{\mathcal J}}
	\newcommand{\cm}{{\mathcal M}}
	\newcommand{\cp}{{\mathcal P}}
	\newcommand{\cg}{{\mathcal G}}
	\newcommand{\cw}{{\mathcal W}}
	\newcommand{\co}{{\mathcal O}}
	\newcommand{\cq}{{Q^{\rm dbl}}}
	\newcommand{\cd}{{\mathcal D}}
	\newcommand{\ck}{\widetilde{\mathcal K}}
	\newcommand{\calr}{{\mathcal R}}
	\newcommand{\iLa}{\Lambda^{\imath}}
	\newcommand{\La}{\Lambda}
	\newcommand{\ol}{\overline}
	\newcommand{\ul}{\underline}
	\newcommand{\st}{[1]}
	\newcommand{\ow}{\widetilde}
	\renewcommand{\P}{\mathbf{P}}
	\newcommand{\pic}{\operatorname{Pic}\nolimits}
	\newcommand{\Spec}{\operatorname{Spec}\nolimits}
	
	\newtheorem{theorem}{Theorem}[section]
	\newtheorem{acknowledgement}[theorem]{Acknowledgement}
	\newtheorem{conjecture}[theorem]{Conjecture}
	\newtheorem{corollary}[theorem]{Corollary}
	\newtheorem{definition}[theorem]{Definition}
	\newtheorem{example}[theorem]{Example}
	\newtheorem{lemma}[theorem]{Lemma}
	\newtheorem{notation}[theorem]{Notation}
	\newtheorem{problem}[theorem]{Problem}
	\newtheorem{proposition}[theorem]{Proposition}
	\newtheorem{summary}[theorem]{Summary}
	\numberwithin{equation}{section}

	\newtheorem{alphatheorem}{Theorem}
	\newtheorem{alphacorollary}[alphatheorem]{Corollary}
	\newtheorem{alphaproposition}[alphatheorem]{Proposition}
	\renewcommand*{\thealphatheorem}{\Alph{alphatheorem}}
	
	\theoremstyle{remark}
	\newtheorem{remark}[theorem]{Remark}
	
	\newcommand{\dm}{\diamond}
	\newcommand{\Pd}{\pi_*}
	\def \bvs{{\boldsymbol{\varsigma}}}
	\def \bvsd{\boldsymbol{\varsigma}_{\diamond}}
	\def \btau{{{\tau}}}
	
	\def \Br{\mathrm{Br}}
	\def \bp{{\mathbf p}}
	\def \bq{{\bm q}}
	\def \bv{{v}}
	\def \bs{{r}}
	
	\def \bfK{{\mathbf K}}
	
	\def \bw{w_\bullet}
	
	\newcommand{\tCMHg}{\cc\widetilde{\ch}(Q,\btau)}
	\newcommand{\bfv}{\mathbf{v}}
	\def \bA{{\mathbf A}}
	\def \ba{{\mathbf a}}
	\def \bi{{\mathbf i}}
	\def \bL{{\mathbf L}}
	\def \bF{{\mathbf F}}
	\def \bS{{\mathbf S}}
	\def \bC{{\mathbf C}}
	\def \bU{{\mathbf U}}
	\def \bc{{\mathbf c}}
	\def \fpi{\mathfrak{P}^\imath}
	\def \Ni{N^\imath}
	\def \fp{\mathfrak{P}}
	\def \fg{\mathfrak{g}}
	\def \fk{\fg^\theta}  

	\def\Inv{\mathrm{Inv}}
	\def \bbW{W^{\circ}}
	\def \bbw{{\boldsymbol{w}}}
	\def \BB{\mathbf{B}}
	\def \tB{\widetilde{\mathbf{B}}}
	\def \hB{\widehat{\mathbf{B}}}
	\def \reW{W^\circ} 
	\def \fn{\mathfrak{n}}
	\def \fh{\mathfrak{h}}
	\def \fu{\mathfrak{u}}
	\def \fv{\mathfrak{v}}
	\def \fa{\mathfrak{a}}
	\def \fq{\mathfrak{q}}
	\def \Z{{\mathbb Z}}
	\def \F{{\mathbb F}}
	\def \D{{\mathbb D}}
	\def \C{{\mathbb C}}
	\def \N{{\mathbb N}}
	\def \Q{{\mathbb Q}}
	\def \G{{\mathbb G}}
	\def \P{{\mathbb P}}
	\def \K{{\mathbb K}}
	\def \J{{\mathbb J}}
	\def \E{{\mathbb E}}
	\def \A{{\mathbb A}}
	\def \L{{\mathbb L}}
	\def \I{{\mathbb I}}
	\def \BH{{\mathbb H}}
	\def \T{{\mathbb T}}
	\def \upLa {\raisebox{8pt}{\rotatebox{180}{$\Lambda$}}}
    \newcommand{\bau}{\overline{\phantom{o}}}
	\newcommand{\TT}
	{\operatorname{\mathbf{T}}\nolimits}
	\newcommand {\lu}[1]{\textcolor{red}{$\clubsuit$: #1}}

    \newcommand{\bfa}{\mathbf a}
    \newcommand{\calA}{\mathcal A}
    \newcommand{\bfb}{\mathbf{b}}
    \newcommand{\bfc}{\mathbf{c}}
    \newcommand{\bbBb}{\check{\mathbb{P}}^-_\bullet}
    \newcommand{\calB}{\mathcal B}
    \newcommand{\frb}{\mathfrak b}
     \newcommand{\fra}{\mathfrak a}
      \newcommand{\frc}{\mathfrak c}
    \newcommand{\bfC}{\mathbf C}
    \newcommand{\calE}{\mathcal E}
    \newcommand{\calF}{\mathcal F}
    \newcommand{\calH}{\mathcal H}
    \newcommand{\fri}{\mathfrak i}
    \newcommand{\calK}{\mathcal K}
    \newcommand{\bbK}{\mathbb K}
    \newcommand{\scrK}{\mathscr{K}}
    \newcommand{\calL}{\mathcal L}
    \newcommand{\tL}{\widetilde{L}}
    \newcommand{\cL}{\check{L}}
    \newcommand{\caltL}{\widetilde{\mathcal{L}}}
    \newcommand{\calcL}{\check{\mathcal L}}
    \newcommand{\tP}{\widetilde{P}}
    \newcommand{\cP}{\check{P}}
    \newcommand{\bbcP}{\check{\mathbb P}}
    \newcommand{\calP}{\mathcal P}
    \newcommand{\calcP}{\check{\mathcal P}}
    \newcommand{\caltP}{\widetilde{\mathcal P}}
    \newcommand{\calR}{\mathcal R}
    \newcommand{\bfr}{\mathbf r}
    \newcommand{\frr}{\mathfrak r}
    \newcommand{\tT}{\widetilde{T}}
    \newcommand{\calT}{\mathcal T}
    \newcommand{\BtTT}{\leftindex^{B}{\widetilde{\mathbf{T}}}}
    \newcommand{\BtT}{\leftindex^{B}{\widetilde{T}}}
    \newcommand{\calU}{\mathcal U}
    \newcommand{\bbtU}{\widetilde{\mathbb U}}
    \newcommand{\bbU}{{\mathbb U}}
    \newcommand{\caltU}{\widetilde{\mathcal{U}}}
    \newcommand{\calX}{\mathcal X}
    \newcommand{\calZ}{\mathcal Z}
    \newcommand{\cop}{\mathrm{cop}}
    \newcommand{\Bi}{\mathbf{P}_\bullet^\imath}
    \newcommand{\hBi}{\widehat{\mathbf{P}}_\bullet^\imath}
    \newcommand{\EuFo}[1]{\left \langle #1 \right \rangle}
    \newcommand{\bDel}{\underline{\Delta}}
    \newcommand{\od}{\,\raisebox{1.5pt}{\ensuremath{\scriptscriptstyle \odot}}\,}
    \newcommand{\tPhi}{\widetilde{\Phi}_\sharp}
    \newcommand{\Bal}{\mathcal{N}}
    \newcommand{\ltb}{\triangleright_\bullet}
    \newcommand{\rtb}{\triangleleft_\bullet}
    \newcommand{\biamond}{\mathbin{\vcenter{\hbox{\scalebox{0.5}{\rotatebox[origin=c]{45}{$\blacksquare$}}}}}}
    \newcommand{\intform}[1]{\leftindex_{\calA}{#1}}
    \newcommand{\ZBr}{\leftindex_{\calA}{\check{\mathbb{P}}}_\bullet^-}
    \newcommand{\ZBi}{\leftindex_{\calA}{\mathbf{P}}_\bullet^{\imath}}
    \newcommand{\ZhBr}{\leftindex_{\calA}{\widehat{B}}_\bullet^{\raw}}
    \newcommand{\ZhBi}{\leftindex_{\calA}{\widehat{\mathbf{P}}}_\bullet^{\imath}}
    \newcommand{\iov}[1]{\overline{#1}^\imath}
    \newcommand{\po}{\mathrm{po}}
    \newcommand{\wht}{\mathrm{ht}_\circ}
	
	\newcommand{\nc}{\newcommand}
	\newcommand{\browntext}[1]{\textcolor{brown}{#1}}
	\newcommand{\greentext}[1]{\textcolor{green}{#1}}
	\newcommand{\redtext}[1]{\textcolor{red}{#1}}
	\newcommand{\bluetext}[1]{\textcolor{blue}{#1}}
    \newcommand{\tealtext}[1]{\textcolor{teal}{#1}}
	\newcommand{\brown}[1]{\browntext{ #1}}
	\newcommand{\green}[1]{\greentext{ #1}}
	\newcommand{\red}[1]{\redtext{ #1}}
	\newcommand{\blue}[1]{\bluetext{ #1}}
    \newcommand{\teal}[1]{\tealtext{ #1}}
    
    \newcommand{\ZZcomments}[1]{
        \ 
        {\color{teal} \textbf{ZZ:} #1
        }
        \    }
	
	\newcommand{\wtodo}{\todo[inline,color=orange!20, caption={}]}
	\newcommand{\lutodo}{\todo[inline,color=green!20, caption={}]}
    \def \bIi{\I_{\bullet,i}}
    \def \wUp{\widetilde{\Upsilon}}
    \def \scH{\mathscr{H}}
    \def \tPsi{\widetilde{\Psi}}
    \def \poly{\text{poly}}
    \def \cA{\mathcal{A}}
    \def \cH{\mathcal{H}}
    \def \cF{\mathcal{F}}
    \def \cJ{\mathcal{J}}
    \newcommand{\wpb}{\wp_\bullet}

\title[Dual canonical bases of $\mathrm i$quantum groups II]{Dual canonical bases of $\mathrm i$quantum groups II: braid group symmetries}

\author[Ming Lu]{Ming Lu}
	\address{Department of Mathematics, Sichuan University, Chengdu 610064, P.R.China}
	\email{luming@scu.edu.cn}
    		

\author[Zhuoyi Zhao]{Zhuoyi Zhao}
	\address{Department of Mathematics, Sichuan University, Chengdu 610064, P.R.China}	\email{zhaozhuoyi@stu.scu.edu.cn}
    		
  \author[Xujie Zhou]{Xujie Zhou}
	\address{Department of Mathematics, Sichuan University, Chengdu 610064, P.R. China}
\email {zhouxujie@stu.scu.edu.cn}
    

\begin{abstract}
    We establish the invariance of the dual canonical bases of universal iquantum groups of finite type under braid group symmetries. By relating the iHopf algebra realization of universal iquantum groups to the star product construction of Kolb and Yakimov, we derive explicit formulas for the relative braid group symmetries on iHopf algebras. We then construct dual PBW bases for universal iquantum groups and establish their transformation formulas under relative braid group symmetries. Together with a characterization of the dual canonical bases in terms of dual PBW bases, these formulas yield the invariance of the dual canonical bases under the braid group symmetries associated with both black and white nodes of the Satake diagrams.
\end{abstract}

\maketitle
\setcounter{tocdepth}{1}
\tableofcontents

\section{Introduction}

\subsection{Background}

The theory of canonical bases for the halves of quantum groups was developed
by Lusztig and Kashiwara \cite{Lus90a,Ka91,Lus93}. Lusztig further constructed  canonical bases for modified quantum groups \cite{Lus93}. 
In the framework of quantum symmetric pairs, Bao and Wang
\cite{BW18a,BW18b,BW21} constructed canonical bases for modified
iquantum groups, generalizing Lusztig's construction for
modified quantum groups.

Dual canonical bases for Drinfeld double quantum groups
of ADE type were constructed geometrically by Qin \cite{Qin16}
using quantum Grothendieck rings associated with quiver varieties. As proved in \cite{LP26,CLPRW26}, the dual canonical bases of quantum groups coincide with the double canonical bases constructed algebraically by Berenstein and Greenstein \cite{BG17a}. 

For quasi-split universal iquantum groups of ADE type,
Lu and Wang \cite{LW21b} constructed dual canonical bases
using Nakajima--Keller--Scherotzke quiver varieties.
More recently, Lu and Pan \cite{LP25} gave a construction of
dual canonical bases in terms of iHall algebras and studied
their invariance under relative braid group symmetries.

The iHopf algebra realization of quasi-split universal
iquantum groups developed in \cite{CLPRW} provides a
framework for studying dual canonical bases algebraically.
In \cite{CLPRW26}, dual canonical bases were constructed
for quasi-split universal iquantum groups of arbitrary
finite type and were shown to be invariant under relative
braid group symmetries.
For Satake diagrams of diagonal type, this settles the braid invariance
conjecture of Berenstein and Greenstein for Drinfeld
double quantum groups.

Recently, Lu, Wang and Zhao \cite{LWZ26} developed a
Levi-relative iHopf algebra realization of universal
iquantum groups associated with arbitrary Satake diagrams,
using relative Hopf 2-cocycles and parabolic coinvariants.
This realization leads to a construction of dual canonical
bases for universal iquantum groups of arbitrary finite type.

The goal of the present paper is to establish the invariance
of these dual canonical bases under braid group symmetries,
generalizing the results of \cite{LP25,CLPRW26} beyond
quasi-split type.
In the presence of black nodes, the braid group symmetries of the universal iquantum group give rise to an action of the semidirect product of the braid group associated with the black Levi subalgebra and the relative braid group; see Theorem~\ref{thm:semidirect braid group action}.
While the braid invariance associated with the black nodes follows from the corresponding result for quantum groups, the presence of black nodes introduces new difficulties in establishing the invariance under relative braid group symmetries.
To this end, we establish a connection between the
Levi-relative iHopf algebra realization and the star
product construction of Kolb and Yakimov \cite{KY26}.

\subsection{Connecting two realizations of iquantum groups}

Let $(\I=\bI\sqcup\wI,\tau)$ be a Satake datum, and let $\tU$, $\tUi$ be the associated Drinfeld double quantum group and universal iquantum group, respectively.
Denote by $L_\bullet$ the black Levi subalgebra of $\tU$
and by $w_\bullet$ the longest element of the corresponding
Weyl group $W_\bullet$.

Recall that $\tUi$ is generated by $L_\bullet$,
the invertible elements $h_i=K_{\tau i}K_i'$ ($i\in\wI$),
and
\[
    B_i=F_i+\tT_{w_\bullet}(E_{\tau i})K_i',
    \qquad i\in\wI.
\]
 Let $P_\bullet^-$ be the subalgebra of $\tU$ generated by $L_\bullet$ and $F_i$ ($i\in\wI$).
In \cite{LWZ26}, starting with the algebra on the vector space
$\bbBb=
    P_\bullet^-\otimes
    \Q(v^{1/2})[t_i^{\pm1}\mid i\in\wI]$,
whose multiplication is determined by the Satake datum as in \eqref{eq:rawsource},
a new multiplication $\star$ on $\bbBb$ was constructed
using a relative Hopf 2-cocycle; see \eqref{eq:star}.
The resulting iHopf algebra
$\Bi=(\bbBb,\star)$
provides a realization of $\tUi$ via an isomorphism
$\xi_\bullet^\imath:\Bi
    \stackrel{\cong}{\longrightarrow}\tUi$; see Lemma~\ref{lem:character Gamma on Bi and the isomorphism between ihopf and iqg}.

On the other hand, the Letzter map provides a linear
isomorphism
$ \psi:\tUi\longrightarrow\cP_\bullet^-
$
onto the horospherical subalgebra $\cP_\bullet^-$ of $\tU$ defined in \eqref{eq:P=A}.
Transporting the multiplication of $\tUi$ via $\psi$
gives a star product $\cstar$ on $\cP_\bullet^-$;
see \cite{KY21,KY26} and Subsection~\ref{subsec:letzter map}.

Although both constructions realize universal iquantum groups as deformations of parabolic algebras, their multiplications arise in different ways. We establish an explicit connection between these two realizations. Recall the linear isomorphism $\aleph_\bullet:\bbBb\to\cP_\bullet^-$ coming from the associated graded algebra of $\Bi$; see \eqref{eq:twisted-linear-map}. Let $\wpb$ be the involution of $\cP_\bullet^-$ defined in \eqref{eq:def-wpb}. Recall also the anti-involution $\sigma^\imath$ and the $\imath$bar-involution $\bau^\imath$ of $\tUi$ from Lemma~\ref{lem:involution-iQG}.

\begin{alphatheorem}[Theorem \ref{thm:comparison}]\label{intro:comparison}
We have the following equality of $\Q$-algebra isomorphisms:
\[
    \wpb\circ\aleph_\bullet
    =\psi\circ\sigma^\imath\circ\bau^\imath\circ\xi_\bullet^\imath:
    \Bi\stackrel{\cong}{\longrightarrow}(\cP_\bullet^-,\cstar).
\]
\end{alphatheorem}

The proof relies on a formula for left multiplication by $F_i$ in
$\Bi$ (Proposition~\ref{prop:left-multiplication-star}), which is
expressed in terms of a skew derivation conjugated by the braid group
symmetry associated with $w_\bullet$. Comparing this formula with
that for the Kolb--Yakimov star product yields Theorem~\ref{intro:comparison}.

Denote the braid group symmetries transported from $\tUi$ to $\Bi$
and $(\cP_\bullet^-,\cstar)$ by ${}^\star\tTT_i$ and
${}^{\cstar}\tTT_i$, respectively  (see \eqref{eq:RBS on A and B}). A consequence of
Theorem~\ref{intro:comparison}, together with the compatibility of the two anti-involutions with the braid group symmetries (see Lemma~\ref{lem:wpbl commute ibraid}), is that
\[
    (\wpb\circ\aleph_\bullet)\circ{}^\star\tTT_i
    ={}^{\cstar}\tTT_i^{-1}\circ(\wpb\circ\aleph_\bullet),
    \qquad i\in\I.
\]
We can thus use the formulas for relative braid group symmetries in
the star product setting \cite{LZ26} to derive their counterparts
on $\Bi$; see Subsection~\ref{subsec:ibraid symmetries on ihopf}.

For $i\in\wI$ such that $\bI\cup\{i,\tau i\}$ is of finite type, recall the simple reflection
$\bfr_i=w_{\bullet,i}w_\bullet$
in the relative Weyl group $W^\circ$ (see Subsection~\ref{sec:2.3}), where $w_{\bullet,i}$
is the longest element of the Weyl group associated with
$\I_\bullet\cup\{i,\tau i\}$. Let $Q=\bigoplus_{i\in\I}\Z\alpha_i$ be the root lattice, and let $Q_\bullet$ and $Q_\circ$ be the sublattices spanned by the black and white simple roots, respectively. Denote by $p_\bullet,p_\circ$ the projections associated with $Q=Q_\bullet\oplus Q_\circ$, and set $\theta=-w_\bullet\circ\tau$. Denote by $\tau_{\bullet,i}$ the permutation characterized by $w_{\bullet,i}(\alpha_j)=-\alpha_{\tau_{\bullet,i}j}$ for $j\in\I_\bullet\cup\{i,\tau i\}$. The subalgebras $R_i,R_{\bullet,i}^{-,r}$ are defined in \eqref{eq:def of Ri and Rbi}, and $\sigma$ is the anti-involution in Lemma~\ref{lem:anti-involut-QG}. 

For $\lambda=\sum_{j\in\wI}m_j\alpha_j\in Q_\circ$, write $t_\lambda=\prod_{j\in\wI}t_j^{m_j}$. The scalars $d_\tau(\lambda)$ and $\vs_{\lambda,\dm}$ are given in \eqref{eq:d-tau-la} and \eqref{eq:vkHla}, respectively. Denote by $\wt(x)$ the weight of a homogeneous element $x$ of $\tU$ (see Subsection~\ref{subsec:QG}). 
We establish a parabolic decomposition adapted to $\bfr_i$
and derive explicit formulas for the relative braid group
symmetries on $\Bi$ in terms of Lusztig's braid group
symmetries on $\tU$.

\begin{alphatheorem}[Theorem \ref{cor:formula of iT on Bi}]
\label{intro:B}
For $i\in\wI$, let $h\in(L_\bullet)_{-\gamma}$, $u\in(R_i)_{-\mu}$, $x\in\sigma(R_{\bullet,i}^{-,r})_{-\nu}$ and $\lambda\in Q_\circ$. Set $\mu'=\tau_{\bullet,i}\tau\mu$. Then we have
    \begin{align*}
        {}^\star\tTT_i(t_\la hux)={}&v^{(p_\circ\br_i(\tau\la+\mu),p_\circ\bfr_i\nu)
-\frac12(\mu,\mu+\theta\mu+2\nu)+(\la-\tau\la,\gamma+\mu+\nu)}
\vs_{\mu+\la-\br_i\la,\dm}
\frac{d_\tau(\la)d_\tau(p_\circ\mu')}
     {d_\tau(p_\circ\br_i\la)}\\
&\times\tau_{\bullet,i}\tau(h)\,\tTD_{\br_i}(x)\,
\tTD_{w_\bullet}^{-2}\bigl(\tau_{\bullet,i}\tau(u)\bigr)
K_{p_\bullet\br_i(\tau\la+\mu)}K'_{p_\bullet(\br_i\la-\mu')}t_{p_\circ(\br_i\la-\mu')}.
    \end{align*}
\end{alphatheorem}

These results provide the algebraic ingredients for our study of dual canonical bases in finite type.

\subsection{Braid invariance of the dual canonical basis}

Throughout the remainder of the introduction, we assume
that the Cartan datum indexed by $\I$ is of finite type.

Let $w_0$ be the longest element of the Weyl group $W$, and let $\ell$ denote the length function. 
For any reduced expressions $w_\bullet=s_{\fri}$ and
$w_0=s_{\fri'}$, denote by
$\{E_{\fri,\bfa}\mid\bfa\in\N^{N_\bullet}\},
    \ 
    \{F_{\fri',\bfa'}\mid\bfa'\in\N^N\}$
the dual PBW bases of $L_\bullet^+$ and $\U^-$ (see \eqref{def:dual-PBW basis of f}),
respectively, where $N_\bullet=\ell(w_\bullet)$
and $N=\ell(w_0)$.

Using the iHopf realization of Drinfeld double quantum groups from \cite{CLPRW}, we define in \eqref{eq:definition of W} a bilinear map
\[
    \mathfrak D:\U^+\times\U^-\longrightarrow\tU.
\]
Its restriction to $L_\bullet^+\times\U^-$ takes
values in $P_\bullet^-$.
Set
\[
    \Lambda_\bullet
    =
    \{(\lambda,\lambda')\in Q\oplus Q
    \mid \lambda-\tau\lambda'\in Q_\bullet\}.
\]
Using the normalized elements $\bbK_{\lambda,\lambda'}$ from \eqref{eq:definition of bfK} and the $\diamond$-action in \eqref{eq:definition of biamond acion}, we obtain a basis
\[
    \left\{
    \bbK_{\lambda,\lambda'}\diamond
    \mathfrak D(E_{\fri,\bfa},F_{\fri',\bfa'})
    \ \middle|\
    (\lambda,\lambda')\in\Lambda_\bullet,\ 
        \bfa\in\N^{N_\bullet},\
        \bfa'\in\N^N
    \right\}
\]
of $\Bi$, called the dual PBW basis associated with $(\fri,\fri')$; see \eqref{def:dual PBW basis of ZBi}.

Let $\bfC$ denote the (rescaled) dual canonical basis
of Lusztig's algebra $\mathbf f$, and let $\bfC_\bullet$
denote its black Levi counterpart; see Subsection~\ref{subsec:intform on tU}.
Recall from \cite{LWZ26} that the dual canonical basis of the integral form $\ZBi$ of $\Bi$ is of the form
\[
    \bfC^\imath=
    \left\{
    C^\imath_{\lambda,\lambda',b_1,b_2}
    \mid
    (\lambda,\lambda')\in\Lambda_\bullet,\
    b_1\in\bfC_\bullet,\ b_2\in\bfC
    \right\}.
\]
The isomorphism $\xi_\bullet^\imath$ transfers this basis to a dual canonical basis of the corresponding integral form of $\tUi$.

In \cite{LWZ26}, the dual canonical basis of $\Bi$
was constructed from the dual (double) canonical basis elements lying in $P_\bullet^-$ by establishing the triangularity of the $\imath$bar-involution and applying Lusztig's lemma.

In this paper, we give a second characterization of the dual canonical basis in terms of the dual PBW bases constructed above; see Proposition~\ref{thm:DCB of ihopf via dual PBW basis} and Remark~\ref{rem:unique-dcb}.
Recall that the braid group associated with the relative
Weyl group $W^\circ$, together with the braid group
associated with the black Levi subalgebra, gives rise
to an action of the semidirect product
$\mathrm{Br}(W_\bullet)\rtimes\mathrm{Br}(W^\circ)$
on $\tUi$; see Theorem~\ref{thm:semidirect braid group action}.


\begin{alphatheorem}[Theorem \ref{thm:braid-DCB}]\label{intro:braid-DCB}
The dual canonical basis of $\tUi$ is invariant
under the braid group action of
$\mathrm{Br}(W_\bullet)\rtimes\mathrm{Br}(W^\circ)$.
In particular, it is preserved by
$\tTT_i$ ($i\in\I_\circ$) and $\tT_i$ ($i\in\I_\bullet$).
\end{alphatheorem}

The invariance under $\tT_i$ ($i\in\I_\bullet$) follows
from the invariance of double canonical bases for
Drinfeld double quantum groups under braid group symmetries
established in \cite{CLPRW26}.
For $i\in\wI$, Theorem~\ref{prop:RBS of ihopf on dual PBW}
shows that the composite braid group symmetry
${}^\star\tTT_{w_\bullet}\circ{}^\star\tTT_i$
transforms a dual PBW basis into another dual PBW basis.
It is remarkable that such a simple transformation formula
holds for the composite braid group symmetry, whereas
the corresponding formulas for the individual braid group
symmetries ${}^\star\tTT_i$ ($i\in\I_\circ$) are much more involved.
Together with the characterization of the dual canonical
basis via dual PBW bases and the compatibility of braid group
symmetries with the $\imath$bar-involution, this yields the
invariance under these composite braid group symmetries.
Combining this with the invariance under $\tT_i$
($i\in\I_\bullet$), we obtain the invariance under all
relative braid group symmetries.

We also show that the dual canonical basis of $\tUi$ is preserved by the anti-involution $\sigma^\imath$ and the diagram involution $\tau$; see Theorem~\ref{thm:dcb-antiinvol-tau}.

Theorem~\ref{intro:braid-DCB} recovers the invariance of double canonical
bases for quantum groups and that of dual canonical bases
for quasi-split iquantum groups under braid group symmetries  within a common algebraic
framework.
It will be interesting to explore further properties of
dual canonical bases for arbitrary finite-type Satake
diagrams, particularly the positivity of their
multiplication and embedding structure constants.

\subsection{Organization}
In Section~\ref{sec:QG and iQG}, we recall quantum groups, universal iquantum
groups and their braid group symmetries in terms of dual
Chevalley generators.
In Section~\ref{secihopf}, we review the Levi-relative iHopf algebra
construction and establish a left multiplication formula.

In Section~\ref{sec:ihopf and short star product}, we establish a connection between the iHopf
algebra realization and the star product construction of
Kolb and Yakimov, and use it to derive formulas for relative
braid group symmetries on the iHopf algebra.
In Section~\ref{sec:rbs permute PBW}, we construct dual PBW bases and establish their
transformation formulas under relative braid group symmetries.

In Section~\ref{sec:permutations on DCB}, we give a characterization of dual canonical
bases in terms of dual PBW bases and prove their invariance
under braid group symmetries.

\noindent{\bf Funding and Competing Interests.} 
ML is partially supported by the National Natural Science Foundation of China (No. 12671049, 12631002, W2612040). 

The authors have no competing interests to declare that are relevant to the content
of this article. The authors declare that the data supporting the findings of this study
are available within the paper.

\noindent{\bf Acknowledgment for AI Use.}
The authors used ChatGPT to help refine the formulation
of the braid transformation formulas, discuss mathematical
arguments, and proofread the manuscript.
The authors have verified all mathematical statements and
proofs and take full responsibility for the correctness
of the results.

\section{Quantum groups and iquantum groups} 
	\label{sec:QG and iQG}
	
	In this preliminary section, we recall quantum groups and iquantum groups in terms of  dual Chevalley generators. 
	
	\subsection{Quantum groups}
	\label{subsec:QG}
	
	Let $\I=\{1,\dots,n\}$. 
	Let $C=(c_{ij})_{i,j \in \I}$ be the symmetrizable Cartan matrix of a  Kac--Moody Lie algebra $\fg$. Let $D=\diag(\epsilon_i\mid i\in \I)$ with $\epsilon_i\in\Z_{>0}$ be a symmetrizer of $C$, i.e., $DC$ is symmetric. 
	Let $\{\alpha_i\mid i\in\I\}$ be a set of simple roots of $\fg$, and denote
    \[Q=\bigoplus_{i\in\I}\Z\alpha_i,\qquad Q^+=\bigoplus_{i\in\I}\N\alpha_i.\]
    We define a symmetric bilinear form on $Q$ by setting
	\begin{align} \label{BilForm}
		(\alpha_i,\alpha_j)=\epsilon_ic_{ij},\quad \forall i,j\in\I.
	\end{align}
	The simple reflection $s_i:Q \rightarrow Q$ is defined to be $s_i(\alpha_j)=\alpha_j-c_{ij}\alpha_i$, for $i,j\in \I$.
	Denote the Weyl group by $W =\langle s_i\mid i\in \I\rangle$.
	
	Let $v$ be an indeterminate. Let 
	$$v_i=v^{\epsilon_i},\qquad \forall i\in\I.$$
	For $A,B$ in a $\Q(v^{\frac12})$-algebra, we write $[A, B]=AB-BA$, and $[A,B]_q=AB-qBA$ for any $q\in\Q(v^{\frac12})^\times$. Denote, for $r\in\N,m \in \Z$,
	\[
	[m]_{v_i}=\frac{v_i^m-v_i^{-m}}{v_i-v_i^{-1}},
	\quad
	[r]_{v_i}^!=\prod_{s=1}^r [s]_{v_i}, \quad \qbinom{m}{r}_{v_i} =\frac{[m]_{v_i}[m-1]_{v_i}\ldots [m-r+1]_{v_i}}{[r]_{v_i}^!}.
	\]
	Following \cite{Dr87, BG17a}, the (Drinfeld double) quantum group $\tU := \tU_v(\fg)$ is defined to be the $\Q(v^{\frac12})$-algebra generated by $E_i,F_i, \tK_i,\tK_i'$, $i\in \I$, where $\tK_i,\tK_i'$ are invertible, subject to the following relations:  for $i, j \in \I$,
	\begin{align}
		[E_i,F_j]= \delta_{ij}(v_i^{-1}-v_i) (\tK_i-\tK_i'),  &\qquad [\tK_i,\tK_j]=[\tK_i,\tK_j']  =[\tK_i',\tK_j']=0,
		\label{eq:KK}
		\\
		\tK_i E_j=v_i^{c_{ij}} E_j \tK_i, & \qquad \tK_i F_j=v_i^{-c_{ij}} F_j \tK_i,
		\label{eq:EK}
		\\
		\tK_i' E_j=v_i^{-c_{ij}} E_j \tK_i', & \qquad \tK_i' F_j=v_i^{c_{ij}} F_j \tK_i',
		\label{eq:K2}
	\end{align}
	and the Serre relations. 
	
	  The algebra $\tU$ is $Q$-graded by setting 
	$$\deg E_i=\alpha_i, \qquad\deg F_i=-\alpha_i,\qquad \deg K_i=0=\deg K_i'.$$ 
	Let $\tU_\mu$ be the homogeneous subspace of degree $\mu$.   We write $\wt(x)=\mu$ for homogeneous $x\in\tU_\mu$. Then $\tU=\oplus_{\mu\in Q} \tU_\mu$.
	
	
    Let $\U^+$ be the subalgebra of $\tU$ generated by $E_i$ $(i\in \I)$, and let $\U^-$ be the subalgebra generated by $F_i$ $(i\in\I)$. Let $\tU^0$ be the subalgebra of $\tU$ generated by $\tK_i^{\pm 1},\tK_i'^{\pm 1}$ $(i\in \I)$. Then the algebra $\tU$ has the triangular decomposition:
	\begin{align}
		\widetilde{\bU} =\U^+\otimes \widetilde{\bU}^0\otimes\U^-.
    \label{eq:triangular decomposition of tU}
	\end{align}
	For any $\mu=\sum_{i\in\I}m_i\alpha_i\in Q$, we denote $K_\mu=\prod_{i\in\I} K_i^{m_i}$, $K_\mu'=\prod_{i\in\I} (K_i')^{m_i}$.

	The algebra $\tU$ is a Hopf algebra, with coproduct $\Delta$, counit $\varepsilon$, and antipode $S$ defined by
	\begin{align}
		\begin{split}
			\Delta(E_i)=E_i\otimes 1+K_i\otimes E_i,\quad &\Delta(F_i)=1\otimes F_i+F_i\otimes K_i',
			\\
			\Delta(K_i)=K_i\otimes K_i,\quad &\Delta(K_i')=K_i'\otimes K_i';
			\\
			\varepsilon(E_i)=0=\varepsilon(F_i),\qquad &\varepsilon(K_i)=1=\varepsilon(K_i');
			\\
			S(E_i)=-K_i^{-1}E_i,\quad S(F_i)=-F_iK_i'^{-1},\quad &S(K_i)=K_i^{-1},\quad S(K_i')=K_i'^{-1}.
		\end{split}
        \label{eq:qgdelta}
	\end{align}

    The Drinfeld--Jimbo quantum group $\U$ is isomorphic to $\tU/(K_iK_i'-1\mid i\in\I)$.
	
	The following two lemmas are either standard or easy to verify.
	\begin{lemma}[see e.g. \cite{BG17a}] 
		\label{lem:anti-involut-QG}
		\quad
		\begin{enumerate}
			\item There exists an anti-involution (called the bar-involution) $u\mapsto \ov{u}$ on $\tU$ given by $\ov{v^{1/2}}=v^{-1/2}$, $\ov{E_i}=E_i$, $\ov{F_i}=F_i$, and $\ov{K_i}=K_i$, $\ov{K_i'}=K_i'$, for $i\in\I$.
			\item 
			There exists an anti-involution $\sigma$ on $\tU$ given by $\sigma(E_i)=E_i$, $\sigma(F_i)=F_i$, and $\sigma(K_i)=K_i'$, for $i\in\I$.
			\item 
			There exists a Chevalley involution $\omega$ on $\tU$ given by $\omega(E_i)=F_i$, $\omega(F_i)=E_i$, and $\omega(K_i)=K_i'$, for $i\in\I$.
		\end{enumerate}
	\end{lemma}
	
	\begin{lemma} \label{lem:twisting Psi}
		Let $\F$ be the algebraic closure of $\Q(v^{\frac{1}{2}})$ and $\F^\times=\F\setminus\{0\}$. For scalars $\ba=(a_i)_{i\in\I}\in (\F^{\times})^\I$, we have an automorphism $\widetilde{\Psi}_{\ba}$ on the $\F$-algebra $\F\otimes_{\Q(v^{1/2}}\tU$ such that
		\[
		\widetilde{\Psi}_{\ba}:K_i\mapsto a_i^{\frac{1}{2}}K_i,\quad K'_i\mapsto a_i^{\frac{1}{2}}K'_i,\quad E_i\mapsto a_i^{\frac{1}{2}}E_i,\quad F_i\mapsto F_i.
		\]
	\end{lemma}

    Let
$\widetilde{T}_i:=\widetilde{T}_{i,+1}'',\  \widetilde{T}_i^{-1}:=\widetilde{T}_{i,-1}'$ ($i\in\I$) be the braid group symmetries of $\tU$ (see, e.g., \cite[Propositions 6.20–6.21]{LW22b} or \cite[\S37.1.3]{Lus93}). In this paper, we use the normalized braid group symmetries given in \cite{BG17a}; see also \cite[Propositions 3.5, 3.6]{CLPRW}. We have $\tT_i^{-1}=\sigma\circ \tT_i\circ \sigma$. For any $r \in \N$, denote
    \[ E_i^{(r)}=E_i^r/[r]_{v_i}^!, \quad F_i^{(r)}=F_i^r/[r]_{v_i}^!. \]
    The explicit formulas for $\tT_i$ ($i\in \I$) are given below.
    
	\begin{proposition}
		\label{prop:BG2U}
        For $i \in \I$, the automorphism (called the braid group symmetry) $\tT_i$ of $\tU$ is given by
		\begin{align*}
			&\tT_i(K_\mu)= K_{s_i(\mu)},
			\qquad \tT_i(K'_\mu)= K'_{s_i(\mu)},\;\;\forall \mu\in Q,\\
			&\tT_i(E_i)=v_i (K_i')^{-1}F_i,\qquad \tT_i(F_i)=v_i^{-1} E_iK_i^{-1},\\
			&\tT_i(E_j)
			=v_i^{-\frac{c_{ij}}{2}} (v_i-v_i^{-1})^{c_{ij}} \sum_{r+s=-c_{ij}}(-1)^r v_i^{-r}E_i^{(s)}E_jE_i^{(r)}, \quad\forall j\neq i,
			\\
			& \tT_i(F_j)
			= v_i^{-\frac{c_{ij}}{2}} (v_i-v_i^{-1})^{c_{ij}} \sum_{r+s=-c_{ij}}(-1)^r v_i^{-r}F_i^{(s)}F_jF_i^{(r)}, \quad\forall j\neq i.
		\end{align*}
	\end{proposition}

	\begin{lemma}\label{lem:QGbraid-bar}
		The braid group symmetries $\widetilde{T}_{i}$ commute with the bar-involution, i.e., $\ov{\widetilde{T}_{i}(u)}=\widetilde{T}_{i}(\ov{u})$ for any $u\in\tU$.
	\end{lemma}
	
	The $\widetilde{T}_i$'s satisfy the braid group relations and so 
	$\widetilde{T}_w 
	:= \widetilde{T}_{i_1}\cdots
	\widetilde{T}_{i_r} \in \Aut(\tU)$ is well defined,
	where $w = s_{i_1}\cdots s_{i_r}$ is any reduced expression of $w \in W$.

    For any subset $S \subseteq \I$ of finite type, let $W_{S}=\EuFo{s_i \mid i \in S}$, $w_{S}$ be the longest element in $W_{S}$ and $\tau_{S}$ be the permutation on $S$ such that
    \[ w_{S}(\alpha_i)=-\alpha_{\tau_{S} i}, \quad \forall i \in S. \]

    \begin{lemma}[cf. {\cite[Proposition 8.20]{Jan96}, \cite[Lemma 3.4]{Ko14}, \cite[Lemma 4.4]{WZ23}}]
        \label{lem:Tw-on-b}
        For any subset $S \subseteq \I$ of finite type and $i\in S$, one has
        \begin{align*}
            \tTD_{w_S}(E_i)&=v_i (K_{\tau_S i}')^{-1} F_{\tau_S i} ,\qquad
            \tTD_{w_S}(F_i)=v_i^{-1} E_{\tau_S i} K_{\tau_S i}^{-1},\\
            \tTD_{w_S}^{-1}(E_i)&=v_i^{-1} K_{\tau_S i}^{-1} F_{\tau_S i},\qquad
            \tTD_{w_S}^{-1}(F_i)=v_iE_{\tau_S i} (K_{\tau_S i}')^{-1}.
        \end{align*}
    \end{lemma}

    \subsection{$\mathrm i$Quantum groups}
Let $(\mathbb I=\mathbb I_\circ\sqcup\mathbb I_\bullet,\tau)$
be a Satake datum (see \cite[Definition 2.3]{Ko14});
that is, $\mathbb I_\bullet$ is of finite type and $\tau$
is a diagram involution of $\mathbb I$ preserving
$\mathbb I_\bullet$ such that
\begin{equation}
 \tau|_{Q_\bullet}=-w_\bullet|_{Q_\bullet},
 \qquad
 \alpha_i(\rho_\bullet^\vee)\in\mathbb Z,
 \quad \forall i\in\mathbb I_\circ\text{ with }\tau i=i,
\end{equation}
where $Q_\bullet=\mathbb Z\mathbb I_\bullet$,
$w_\bullet$ is the longest element of the Weyl group
$W_\bullet$ associated with $\mathbb I_\bullet$, and
$\rho_\bullet^\vee$ is half the sum of the positive
black coroots.

Set $\theta:=-w_\bullet\circ\tau$.
We define $Q_\bullet^+$, $Q_\circ$ and $Q_\circ^+$
analogously to $Q$ and $Q^+$.
Let $p_\bullet:Q\to Q_\bullet$ and
$p_\circ:Q\to Q_\circ$ be the projections associated
with the decomposition $Q=Q_\bullet\oplus Q_\circ$.
Note that these projections are not necessarily orthogonal.

For $\lambda\in Q$, set $h_\lambda=K_{\tau\lambda}K_\lambda'$
and write $h_i=h_{\alpha_i}$ for short. Denote
\begin{equation}\label{def:bI to quantum group and iCartan}
     L_\bullet=\EuFo{E_b,F_b,K_b^{\pm1},
	(K'_b)^{\pm1}\mid b\in\bI}, \quad \cL_\bullet=\langle L_\bullet,h_i^{\pm1}\mid i\in\wI\rangle.
\end{equation}
The universal $\mathrm i$quantum group $\widetilde \U^\imath$
is the following $\mathbb Q(v^{1/2})$-subalgebra of $\widetilde \U$
\begin{equation}
 \tUi=\left\langle \cL_\bullet,
 B_i=F_i+\widetilde T_{w_\bullet}(E_{\tau i})K_i',
 \mid i\in\mathbb I_\circ\right\rangle\subseteq\tU.
\end{equation}
The algebra $\widetilde \U^\imath$ is a right coideal
subalgebra of $\widetilde \U$, and the pair
$(\widetilde \U,\widetilde \U^\imath)$ is called a
quantum symmetric pair. Letzter's iquantum group $\Ui$, defined as a subalgebra of $\U$ (see \cite{Let99,Ko14}), can be obtained from $\tUi$ by central reduction.

For $n\in\mathbb Z$, set
$\boldsymbol{\varsigma}_\diamond^n
=(\varsigma_{i,\diamond}^n)_{i\in\mathbb I}$,
where the distinguished parameters
$\varsigma_{i,\diamond}$ are defined by
\begin{equation}\label{eq:dual-parameter}
\vs_{i,\dm}=
\begin{cases}
1,&i\in\bI,\\
v^{(\alpha_i,\theta\alpha_i)/2},&i\in\wI,
\end{cases}
\end{equation}
	
\begin{lemma}[see e.g. {\cite[Lemma 2.4]{LWZ26}}] 
		\label{lem:involution-iQG}
		\quad
		\begin{enumerate}
			\item 
			There exists an anti-involution $\sigma^\imath$ on $\tUi$ given by $\sigma^\imath(B_i)=B_i$, $\sigma^\imath(x)=\sigma(x)$, for $i\in\wI,x\in\cL_\bullet$.
			\item There exists an anti-involution (called $\imath$bar-involution) $\bau^\imath$ on $\tUi$ given by $\ov{v^{1/2}}^\imath=v^{-1/2}$, $\ov{B_i}^\imath=B_i$, $\ov{x}^\imath=\ov x$, and $\ov h_i^\imath=\vs_{i,\dm}^{-2}h_i$, for $i\in\wI,x\in L_\bullet$. 
		\end{enumerate}
\end{lemma}
Moreover, by the proof of \cite[Lemma 2.4]{LWZ26}, we know
\begin{equation}\label{eq:bauc-res-baui}
    \bau^\imath=\widetilde{\Psi}_{\bvsd^{-2}}\circ\bau|_{\tUi}.
\end{equation}

\subsection{Braid group symmetries}\label{sec:2.3}
Fix a set $\I_{\circ,\tau}$ of representatives of the $\tau$-orbits in $\wI$. For $i\in \wI$, set
\begin{align}
    \label{eq:Iib}
    \I_{\bullet,i}:=\bI\cup \{i,\tau i\}.
\end{align}
For the relative Weyl group, put
\[
 \I_{\circ,\tau}^{\rm fin}
 =\{i\in\I_{\circ,\tau}\mid \I_{\bullet,i}\text{ is of finite type}\}.
\]
Whenever $w_{\bullet,i}$, $\tau_{\bullet,i}$, $\br_i$ or the corresponding
relative braid group symmetry is used, we assume that $\I_{\bullet,i}$
is of finite type. This convention places no restriction on the other
white nodes.
We write $W_{\bullet,i}:=W_{\I_{\bullet,i}},w_{\bullet,i}=w_{\I_{\bullet,i}}$ and $\tau_{\bullet,i}:=\tau_{\I_{\bullet,i}}$, for short. Define $Q_{\bullet,i}$ and $Q^+_{\bullet,i}$ as for $Q$ and $Q^+$. Denote by $\ell$ the length function of the Coxeter system ($W_{\bullet,i},\bIi$).
Define $\br_i\in W_{\bullet,i}$ such that
\begin{align}\label{def:bsi}
\bwi= \br_i w_\bullet \, (=w_\bullet \br_i),
\qquad \text{ where }
\ell(\bwi) = \ell(\br_i) + \ell(w_\bullet).
\end{align}
The subgroup of $W$,
\[
W^\circ :=\langle \br_i\mid i\in \I_{\circ,\tau}^{\rm fin} \rangle,
\]
is itself a Weyl group with simple reflections identified with $\{\br_i \mid i\in \I_{\circ,\tau}^{\rm fin}\}$.

The {\em relative Weyl group} associated to the Satake diagram $(\I=\bI \cup \wI,\tau)$ can be identified with $W^\circ$. Let $\{\ov\alpha_i\mid i\in \I_{\circ,\tau}^{\rm fin}\}$  be the simple system of the relative (or restricted) root system, where $\ov\alpha_i$ is identified with the following element (cf. \cite[\S 2.3]{DK19})
\begin{align}
 \label{def:balpha}
\ov\alpha_i:=\frac{\alpha_i - \theta(\alpha_i)}{2},\qquad (i\in \wI).
\end{align}
Note that $\ov\alpha_i=\ov\alpha_{\tau i}$.

We shall refer to the braid group associated to the relative Weyl group $W^\circ$ as the {\em relative braid group} and denote it by $\mathrm{Br}(W^\circ)$. Accordingly, we denote the braid group associated to $W_\bullet$ by $\mathrm{Br}(W_\bullet)$. It is well known that (see, e.g., \cite[\S 2.2]{DK19})
\begin{equation}\label{eq:small weyl group}
    W_\bullet \rtimes W^\circ\cong W^\theta=\{w\in W\mid w\circ\theta=\theta\circ w\}.
\end{equation}
The action of $W^\circ$ on $W_\bullet$ is determined by
\begin{equation}\label{eq:mixed Weyl group relation}
    \br_i s_j=s_{\tau_{\bullet,i}\tau(j)}\br_i,
    \qquad i\in\I_{\circ,\tau}^{\rm fin},\ j\in\bI.
\end{equation}
This action 
lifts to an action of $\mathrm{Br}(W^\circ)$ on $\mathrm{Br}(W_\bullet)$ by
permuting its standard generators according to \eqref{eq:mixed Weyl group relation},
giving rise to the semidirect product
$\mathrm{Br}(W_\bullet)\rtimes\mathrm{Br}(W^\circ)$.


Viewing $B_i$ as an element of $\tU$, set 
$$B_i^\sigma=\sigma(B_i)=F_i+K_i\tTD^{-1}_{\bw}( E_{\tau i})\text{ for }i\in\I_\circ.$$ 
\begin{proposition}
		[\text{\cite[Theorem~3.6]{WZ23}}]
		\label{prop:Kmatrix}
There exists a unique element $\wUp=\sum_{\mu \in Q^+} \wUp^{\mu}$ such that $\wUp^0=1, \wUp^{\mu}\in \tU_{\mu}^+$ and the following intertwining relations hold:
 \begin{align}\label{eq:fX2}
 \begin{split}
 B_i  \wUp &=  \wUp B_i^{\sigma},\qquad (i\in \wI),\\
 x  \wUp &= \wUp x,\qquad (x\in \cL_\bullet).
 \end{split}
 \end{align}
 Moreover, $\wUp^\mu =0$ unless $\theta (\mu) =-\mu$.
 \end{proposition}

The element $\widetilde{\Upsilon}$ is called the quasi $K$-matrix; see \cite{BW18b,BK19,AV22}.
Denote by $\tU_{\bullet,i}$ the quantum group associated to $ \I_{\bullet,i}$. Let $\widetilde{\Upsilon}_i$ be the rank-one quasi $K$-matrix associated to $ \I_{\bullet,i}$, i.e., $\widetilde{\Upsilon}_i=\sum_{m\in \N}\widetilde{\Upsilon}_{i,m}$ with $\widetilde{\Upsilon}_{i,m}\in\tU_{m(\alpha_i-\theta\alpha_i)}^+$, and $\widetilde{\Upsilon}_{i,0}=1$ by \cite[Remark 3.10]{WZ23}. 

    Recall the automorphism $\widetilde{\Psi}_{\varsigma_{\diamond}}$ of $\tU$ from Lemma~\ref{lem:twisting Psi}, and set
	\begin{equation}\label{eq: T_i twisted def}
		\scrtT_i:=\widetilde{\Psi}_{\bvs_\diamond}^{-1}\circ\tTD_i\circ \widetilde{\Psi}_{\bvs_\diamond},
		\qquad \scrtT_i^{-1}:=\widetilde{\Psi}_{\bvs_\diamond}^{-1}\circ\tTD_i^{-1}\circ \widetilde{\Psi}_{\bvs_\diamond}.
	\end{equation}
	Clearly $\scrtT_i$ and $\scrtT_i^{-1}$, for $i\in\I$, are automorphisms of (the scalar extension of) $\tU$ and satisfy the braid group relations. Hence, we define
	$\scrtT_w:=\scrtT_{i_1}\cdots \scrtT_{i_r},$
	where $w=s_{i_1}\cdots s_{i_r}$ is any reduced expression.

\begin{proposition}[\text{cf. \cite[Theorem 4.2]{BW18b}}]
  \label{prop:Tjblack}
  Let $i\in \bI$. The automorphism $\tTD_{i}^{-1}$ on $\tU$ restricts to an automorphism of $\tUi$. Moreover, the action of $\tT_{i}^{-1}$ on $B_j \; (j\in \wI)$ is given by
  \begin{align}\label{eq:newb-1}
  \begin{split}
  \tT_{i}^{-1}(B_j)=v_i^{-\frac{c_{ij}}{2}}(v_i-v_i^{-1})^{c_{ij}}\sum_{r=0}^{-c_{ij}} (-1)^r v_i^{-r} F_i^{(r)} B_j F_i^{(-c_{ij}-r)}.
  \end{split}
  \end{align}
\end{proposition}

    \begin{theorem}[{cf. \cite{WZ23}}]
		\label{thm: relative T_i conjugate}
		For $i\in\I_\circ$, there are mutually inverse automorphisms $\tTT'_{i,-1}$ and $\tTT_{i,+1}''$ of $\tUi$ such that, for all $x\in\tUi$,
		\begin{align}
			\label{eq:relbraid1}
			\tTT'_{i,-1}(x)\widetilde{\Upsilon}_i &=\widetilde{\Upsilon}_i\scrtT_{\br_i}^{-1}(x),
			\\
			\label{eq:relbraid2}
			\tTT_{i,+1}''(x)\scrtT_{\br_i}(\widetilde{\Upsilon}_i)^{-1} &=\scrtT_{\br_i}(\widetilde{\Upsilon}_i)^{-1}\scrtT_{\br_i}(x).
		\end{align}
		Moreover, $\tTT'_{i,-1}=\sigma^\imath\circ \tTT_{i,+1}''\circ \sigma^\imath$, and there exists a group homomorphism $\mathrm{Br}(W^\circ)\rightarrow \Aut(\tUi)$, $\br_i\mapsto \tTT''_{i,+1}$ for $i\in\I_\circ$.
	\end{theorem}
We write $\tTT_i:=\tTT_{i,+1}''$ and $\tTT_i^{-1}:=\tTT_{i,-1}'$ for $i\in\I_\circ$ for short. 

The following theorem gives the braid group symmetries of $\tUi$. 
\begin{theorem}[{\cite[Theorem 9.3 and Remark 9.4]{WZ23}}]
\label{thm:semidirect braid group action}
There is an action of $\mathrm{Br}(W_\bullet)\rtimes\mathrm{Br}(W^\circ)$
on $\tUi$, with the standard generators acting
by $\tT_j$ for $j\in\bI$ and $\tTT_i$ for $i\in\I_{\circ,\tau}$.
In particular, the following relations hold:
\begin{equation}\label{eq:mixed braid relations}
    \tTT_i\circ\tT_j=\tT_{\tau_{\bullet,i}\tau(j)}\circ\tTT_i,
    \qquad i\in\wI,\ j\in\bI.
\end{equation}
\end{theorem}

For $\lambda=\sum_{i\in \I} m_i \alpha_i \in Q$, define
\begin{align}
  \label{eq:vkHla}
\vs_{\lambda,\dm}:=\prod_{i\in \I}\vs_{i,\dm}^{m_i},\qquad
\mathbb{H}_\lambda=K_\lambda K_{-\theta\lambda}'.
\end{align}
Write $\mathbb H_i=\mathbb H_{\alpha_i}$ for $i\in\I$.
\begin{proposition}[{\cite[Proposition 4.1,Theorem 4.14 ]{WZ23}\label{prop:iT on bUi}}]
For $i\in\wI$, the following formulas hold:
\begin{align*}
    \tTT_i^{-1}(u)=&\tau_{\bullet,i}\circ\tau(u),\qquad u\in L_\bullet,\\
    \tTT^{-1}_{i}(h_j)=&\vs_{\br_i\alpha_j-\alpha_j,\dm}^{-1}h_{\br_i\alpha_j},\qquad j\in\wI,\\
    \tTT^{-1}_{i}(B_i)=&v_i\vs_{i,\dm}^2\tT_{\bw}^2(B_{\tau_{\bullet,i}\tau i})\mathbb{H}^{-1}_{\tau_{\bullet,i}\tau i}.
\end{align*}
\end{proposition}

\begin{lemma}\label{lem:bauc-braid}
The braid group symmetries $\tT_j$ for $j\in\bI$ and $\tTT_i$ for $i\in\I_{\circ,\tau}^{\rm fin}$ commute with the $\imath$bar-involution, i.e.,
\begin{equation}\label{eq:bauc-braid}
 \bau^\imath\circ\tT^{-1}_{j}=\tT^{-1}_{j} \circ \bau^\imath,\qquad\bau^\imath\circ\tTT^{-1}_{i}=\tTT^{-1}_{i} \circ \bau^\imath.
\end{equation}
\end{lemma}
\begin{proof}
Recall the distinguished parameters $\bvsd^n$ in \eqref{eq:dual-parameter} and the automorphism $\widetilde{\Psi}_\ba$ in Lemma \ref{lem:twisting Psi}. Set
\begin{equation}\label{eq:bauc}
    \bau^{c}:=\widetilde{\Psi}_{\bvsd^{-2}}\circ\bau:\tU\rightarrow\tU.
\end{equation}
Note that $\bau^c$ is an anti-involution of $\tU$.
By \eqref{eq:bauc-res-baui}, we have $\bau^{c}|_{\tUi}=\bau^\imath$.

By \eqref{eq:dual-parameter} and Proposition~\ref{prop:BG2U}, we know that $\tT_j$ commutes with $\widetilde{\Psi}_{\bvsd^{-2}}$. Thus, by Lemma~\ref{lem:QGbraid-bar} and \eqref{eq:bauc}, we have $\bau^\imath\circ\tT^{-1}_{j}=\tT^{-1}_{j} \circ \bau^\imath$.

For $k\in\{i,\tau i\}$, since $\ov B_k^c=B_k$ and $\bau^c\circ\sigma=\sigma\circ\bau^c$, applying $\bau^c$ to the intertwining relations in Proposition~\ref{prop:Kmatrix} gives
\[
 \ov\wUp_i^cB_k=\sigma(B_k) \ov\wUp_i^c.
\]
By the intertwining relations with $\cL_\bullet$ and the uniqueness of the quasi $K$-matrix, it follows that $\ov\wUp_i^c=\wUp_i^{-1}$.
A direct check on generators shows
\begin{equation}\label{eq:dec-bauc}
  \bau^c=\tPsi_{\bvs_\dm}^{-1}\circ\bau\circ\tPsi_{\bvs_\dm}.
\end{equation}
By Lemma~\ref{lem:QGbraid-bar} and
\eqref{eq:dec-bauc}, we get
\begin{equation}\label{eq:bauc commute with scrtT-br}
  \bau^c\circ\scrtT_{\br_i}^{-1}
  =\tPsi_{\bvs_\dm}^{-1}\circ\bau\circ\tTD_{\br_i}^{-1}\circ\tPsi_{\bvs_\dm}
  =\scrtT_{\br_i}^{-1}\circ\bau^c.  
\end{equation}
Finally, for $x\in\tUi$, \eqref{eq:bauc-res-baui} and the above give
\begin{align*}
 \ov{\tTT_{i}^{-1}(x)}^\imath
  &=\ov{\wUp_i
       \scrtT_{\br_i}^{-1}(x)\wUp_i^{-1}}^c=\wUp_i\scrtT_{\br_i}^{-1}(\ov x^c)\wUp_i^{-1}
   =\tTT_{i}^{-1}(\ov x^\imath).
\end{align*}
\end{proof}

\section{\texorpdfstring{$\mathrm i$}{i}Hopf algebra realization}
\label{secihopf}

We review the $\mathrm i$Hopf construction $\Bi$ from \cite{LWZ26} and establish a formula for left multiplication by $F_i$ ($i\in\wI$).

\subsection{The deformed quantum group $\bbtU_\bullet$ and parabolic coinvariants}
\label{subsec:2-cocycle and para-cova}

Recall \cite{Lus93} that $\ff$ is the $\Q(v^{\frac{1}{2}})$-algebra generated by $\vartheta_i$ $(i\in\I)$ subject to the Serre relations
\[ \sum_{r=0}^{1-c_{ij}} (-1)^r \qbinom{1-c_{ij}}{r}_{v_i} \vartheta_i^{r} \vartheta_j \vartheta_i^{1-c_{ij}-r}=0, \quad \forall i \neq j \in \I. \]
This algebra $\ff$ is $Q^+$-graded by setting $\wt(\vartheta_i)=\alpha_i$. Write $\ff=\oplus_{\mu \in Q^+} \ff_\mu$. The Borel algebra $\tB$ is generated by $\ff$ and $t_\lambda$, for $\lambda\in Q$, with 
\begin{gather*}
	t_\lambda t_\mu=t_{\lambda+\mu},\quad t_0=1,\quad
	t_\lambda\vartheta_i t_{-\lambda}
	=v^{(\lambda,\alpha_i)}\vartheta_i,\quad \forall i\in\I,\; \lambda,\mu\in Q.
    \end{gather*}
We further denote $t_i=t_{\alpha_i}$. The Borel algebra $\tB$ is a Hopf algebra, with the coproduct $\Delta_B$, counit $\varepsilon_B$, antipode $S_B$ given by   
    \begin{gather*}
\Delta_B(\vartheta_i)=\vartheta_i\otimes1+t_i\otimes\vartheta_i,\quad
	\Delta_B(t_\lambda)=t_\lambda\otimes t_\lambda,\\
    \varepsilon_B(\vartheta_i)=0, \quad \varepsilon_B(t_i)=1, \\
	S_B(\vartheta_i)=-t_i^{-1}\vartheta_i, \quad S_B(t_i)=t_i^{-1}.
\end{gather*}
Then multiplication provides an isomorphism of vector spaces:
$\tB  \cong \Q(v^{\frac{1}{2}})[t_i^{\pm 1} \mid i \in \I] \otimes  \ff$. In the rest of the paper we use Sweedler notation $\Delta_B(a)=\sum a_{(1)} \otimes a_{(2)}$.

There exist algebra embeddings $(\cdot)^\pm:\tB \rightarrow \tU$ defined by
\begin{align}
    \vartheta_i^+=E_i, \quad t_i^+=K_i, \quad \vartheta_i^-=F_i, \quad t_i^-=K'_i, \quad \forall i \in \I; \label{eq:positive and negative embedding of Borel in tU}
\end{align}
see \cite{Lus93}. It is clear that $(\cdot)^+$ is comultiplicative but $(\cdot)^-$ is anti-comultiplicative, i.e., for any $a \in \tB$ we have
\begin{gather*}
    \Delta(a^+)=\sum (a_{(1)})^+ \otimes (a_{(2)})^+, \quad \Delta(a^-)=\sum (a_{(2)})^- \otimes (a_{(1)})^-.
\end{gather*}
Let $\tB^{\cop}$ be the co-opposite Hopf algebra of $\tB$.
It has the same underlying algebra and counit as $\tB$, with
coproduct and antipode given by
\[
\Delta_{\tB^{\cop}}(x):=\Delta_B^{\cop}(x)=\sum x_{(2)}\otimes x_{(1)},
\qquad S_{\tB^{\cop}}(x):=S_B^{-1}(x),
\qquad \forall x\in\tB.
\]
By \eqref{eq:triangular decomposition of tU}, there is a coalgebra isomorphism between $\tU$ and $\tB \otimes \tB^{\cop}$ given by
\begin{align}
\label{eq:underlying space of tU is B otimes B}
    a \otimes b \longleftrightarrow a^+ b^-, \quad \forall a,b \in \tB.
\end{align}

There exist unique skew derivations $\partial_i^L,\partial_i^R$ of $\ff$ satisfying $\partial_i^{L,R}(\vartheta_j)=\delta_{i,j}$, and for any $a \in \ff_\mu,b \in \ff_{\mu'}$,
  \begin{align}
      &\partial_i^L(ab)=a\partial_i^L(b)+v^{(\alpha_i,\mu')}\partial_i^L(a)b, \quad
      \partial_i^R(ab)=v^{(\alpha_i,\mu)}a\partial_i^R(b)+\partial_i^R(a)b, \label{eq:recursive formula of derivation on ff}\\
      &\Delta_B(a) \in \, a \otimes 1+\partial^L_i(a) t_i \otimes \vartheta_i+\sum_{0\neq\nu\in Q^+\setminus\{\alpha_i\}} \ff_{\mu-\nu} t_{\nu} \otimes \ff_{\nu}, \label{eq:left skew derivation on ff by comultiplication} \\
      &\Delta_B(a) \in \, t_\mu \otimes a+\vartheta_i t_{\mu-\alpha_i} \otimes \partial^R_i(a)+\sum_{0\neq\nu \in Q^+\setminus\{\alpha_i\}} \ff_{\nu} t_{\mu-\nu} \otimes \ff_{\mu-\nu}. \label{eq:right skew derivation on ff by comultiplication}
  \end{align}
The skew derivations can be defined on $\U^{\pm}$ via $(\cdot)^{\pm}$, still denoted by $\partial_i^{L,R}$. That is,
$(\cdot)^\pm \circ \partial_i^{L,R}=\partial_i^{L,R} \circ (\cdot)^\pm$; see \cite{Lus93}. It is known that for any $x\in \U^+, y\in \U^-$,
\begin{align}
    & [x,F_i]=-(v_i-v_i^{-1})(\partial^L_i(x)K_i-K'_i \partial^R_i(x)), \label{eq:posipartialbyK} \\
    & [y,E_i]=(v_i-v_i^{-1})(K_i \partial^R_i(y)-\partial^L_i(y) K'_i). \label{eq:negapartialbyK}
\end{align}
Moreover, we have $\omega \partial^L_{i}=\partial^L_{i} \omega$ and $\partial_i^L \partial^R_j=\partial^R_j \partial_i^L$ for any $i,j \in \I$.

Recalling the projection $p_\circ: Q \rightarrow Q_\circ$, we define the symmetric bilinear pairing
\begin{align}
\begin{split}
c_\bullet:Q\times Q &\longrightarrow \Z,
\\
c_\bullet(\lambda,\mu)&=(\lambda,\mu)-(p_\circ\lambda,p_\circ\mu).
\end{split}
	\label{eq:cform}
\end{align}
Let $\bbtU_\bullet$ be the $\Q(v^{\frac{1}{2}})$-algebra generated by $\calE_i,\calF_i,\calK_i,\calK_i' \; (i \in \I)$, with $\calK_i,\calK_i'$ invertible, subject to the following relations:
\begin{align}
		\begin{split}
			& [\calK_i,\calK_j]=[\calK_i',\calK_j']=[\calK_i,\calK_j']=0,\\
			&\calK_i\calE_j\calK_i^{-1}
			=v^{(\alpha_i,\alpha_j)}\calE_j, \quad
			\calK'_i \calF_j(\calK'_{i})^{-1}
			=v^{(\alpha_i,\alpha_j)}\calF_j, \\
			&\calK_i\calF_j\calK_i^{-1}
			=v^{-c_\bullet(\alpha_i,\alpha_j)}\calF_j, \quad
			\calK'_i \calE_j (\calK'_i)^{-1}
			=v^{-c_\bullet(\alpha_i,\alpha_j)}\calE_j,\\
			&[\calE_i,\calF_j]=
			\begin{cases}
				\delta_{ij}(v_i-v_i^{-1})(\calK'_i-\calK_i),&i\in\bI,\\
				0,&i\in\wI,
			\end{cases}
		\end{split}\label{eq:rawrelations}
	\end{align}
    and the Serre relations on $\mathcal E_i$ and $\mathcal F_i$.
Below we denote the multiplication of $\bbtU_\bullet$ by $m_\bullet$ or $\cdot_\bullet$. We omit the $\cdot_\bullet$ whenever the ambient algebra is clear from the context. 

By \cite[\S 3.1]{LWZ26},  $\bbtU_\bullet$ is a Hopf algebra with the comultiplication $\Delta_\bullet$, counit $\varepsilon_\bullet$ and the antipode $S_\bullet$ formally given by the same formula as in \eqref{eq:qgdelta}. 
Similar to $\tU$, the multiplication gives a triangular decomposition
    \begin{align}
        \label{eq:D_bullet triangular}
        \bbtU_\bullet \cong \bbU_\bullet^+ \otimes \bbtU_\bullet^{0} \otimes \bbU_\bullet^-,
    \end{align}
    where $\bbU_\bullet^{+}=\EuFo{\calE_i \mid i \in \I}, \bbU_\bullet^{-}=\EuFo{\calF_i \mid i \in \I}$ and $\bbtU_\bullet^{0}=\EuFo{\mathcal K_i^{\pm 1}, (\mathcal K'_i)^{\pm 1} \mid i \in \I}$; there exist algebra embeddings $(\cdot)^{\pm_\bullet}: \tB \rightarrow \bbtU_\bullet$ such that
    \[ \vartheta_i^{+_\bullet}=\calE_i, \quad t_i^{+_\bullet}=\calK_i, \quad \vartheta_i^{-_\bullet}=\calF_i, \quad t_i^{-_\bullet}=\calK'_i, \quad \forall i \in \I. \]
    This gives a coalgebra isomorphism between $\bbtU_\bullet$ and $\tB \otimes \tB^{\cop}$ given by
    \begin{align}
        a \otimes b \longleftrightarrow a^{+_\bullet} b^{-_\bullet}, \quad \forall a,b \in \tB.
        \label{eq:caltU=B otimes B}
    \end{align}
    Combining this with \eqref{eq:underlying space of tU is B otimes B}, we obtain a coalgebra isomorphism $\jmath : \tU \rightarrow \bbtU_\bullet$ given by
    \begin{align}
        \label{eq:carrier}
        \jmath(a^+b^-)=a^{+_\bullet} b^{-_\bullet}, \quad \forall a,b \in \tB.
    \end{align}
    In particular, we have $\jmath(\U^\pm)=\bbU_\bullet^\pm$ and $\jmath(\tU^0)=\bbtU_\bullet^0$.

In the rest of the paper, we will always identify $\bbtU_\bullet$ with $\tB \otimes \tB$ as vector spaces by \eqref{eq:caltU=B otimes B}. One has that
\begin{equation}\label{eq:ordered-product}
(a\otimes1)\cdot_\bullet(1\otimes b)=a\otimes b, \quad \forall a,b \in \tB.
\end{equation}

There exists a symmetric Hopf pairing $\varphi_B$ on $\tB$ determined by
\begin{equation}
	\varphi_B(\vartheta_i,\vartheta_j)=\delta_{ij}(v_i-v_i^{-1}),\quad
	\varphi_B(t_\lambda,t_\mu)=v^{(\lambda,\mu)},\quad
	\varphi_B(\vartheta_i,t_\lambda)
	=\varphi_B(t_\lambda,\vartheta_i)=0.
	\label{eq:fullpair}
\end{equation}
Moreover, $\varphi_B$ is symmetric and nondegenerate on the subspace $\ff$; cf. \cite[\S 1.2.12]{Lus93}; we follow the  normalization given in \cite[\S4.1]{CLPRW}. 

\begin{lemma}[{\cite[Lemma 3.1]{LWZ26}}]
	\label{lem:prepair}
	There exists a symmetric Hopf pairing $\varphi_\bullet:\tB \otimes \tB \rightarrow \Q(v^{\frac{1}{2}})$ such that for any $i,j \in \I, \lambda,\mu \in Q$,
	\begin{equation}
		\varphi_\bullet(t_\lambda,t_\mu)=v^{c_\bullet(\lambda,\mu)}, \quad
		\varphi_\bullet(\vartheta_i,t_\lambda)=0,\quad
		\varphi_\bullet(\vartheta_i,\vartheta_j)=
		\begin{cases}\delta_{ij}(v_i-v_i^{-1}),&i\in\bI,\\0,&i\in\wI.\end{cases}
		\label{eq:prepair}
	\end{equation}
	In particular, $\varphi_\bullet$ coincides with the counit pairing $\varepsilon_B \otimes \varepsilon_B$ when $\bI=\varnothing$ and coincides with $\varphi_B$ when $\wI=\varnothing$.
\end{lemma}
For later application, we define a bilinear form $\kappa_\bullet^{-1}$ on $\bbtU_\bullet$: 
\begin{equation}\label{eq:formula-inverse of kapa}
    \kappa_\bullet^{-1}(a\otimes b,c\otimes d)
 =\varepsilon_B(a)\varepsilon_B(d)\sum
  \varphi_\bullet(c_{(1)},S_B^{-1}(b_{(2)}))
  \varphi_B(c_{(2)},b_{(1)}), \quad \forall a,b,c,d \in \tB.
\end{equation}
For any $\mu \in Q$, denote
\[(\bbtU_\bullet)_\mu=\jmath(\tU_\mu), \quad (\bbU_\bullet^\pm)_\mu=\jmath(\U^\pm_\mu), \quad \calK_\mu=\jmath(K_\mu), \quad \calK'_\mu=\jmath(K'_\mu), \quad \mathfrak{h}_\mu=\calK_{\tau\mu}\calK'_\mu.\]
Write $\fh_i=\fh_{\alpha_i}$ for short. Recall the subalgebras $L_\bullet$ and $\cL_\bullet$ given by \eqref{def:bI to quantum group and iCartan}. Let
\begin{gather*}
    \widetilde{L}_\bullet
	=\langle L_\bullet, K_i^{\pm1},(K'_i)^{\pm1}\mid i\in\I\rangle, \quad
    \tP_\bullet^+= \langle\tL_\bullet,E_i \mid i \in \wI\rangle, \quad
    \tP_\bullet^-= \langle\tL_\bullet,F_i \mid i \in \wI\rangle,
\end{gather*}
and
\[ \calL_\bullet=\jmath(L_\bullet), \quad \calcL_\bullet=\jmath(\cL_\bullet), \quad \caltL_\bullet=\jmath(\tL_\bullet), \quad \caltP_\bullet^\pm=\jmath(\tP^\pm_\bullet). \]
These are Hopf subalgebras of $\tU$ and $\bbtU_\bullet$, respectively. Then \eqref{eq:D_bullet triangular} gives isomorphisms $\calL_\bullet \cong \calL_\bullet^+ \otimes \calL_\bullet^0 \otimes \calL_\bullet^-$, $\widetilde{\calL}_\bullet \cong \calL_\bullet^+ \otimes \widetilde{\calL}_\bullet^0 \otimes \calL_\bullet^-$ and $\calcL_\bullet \cong \calL_\bullet^+ \otimes \calcL_\bullet^0 \otimes \calL_\bullet^-$, where $\calL_\bullet^\pm:=\bbU_\bullet^{\pm}\cap \calL_\bullet$, $\calL_\bullet^0:=\widetilde{\bbU}_\bullet^0\cap \calL_\bullet$, and the remaining notation is defined analogously. 

We also denote
\begin{align*}
    P_\bullet^+=\langle L_\bullet,E_i\mid i\in\wI\rangle,& \quad
    P_\bullet^-=\langle L_\bullet,F_i\mid i\in\wI\rangle,\qquad \calP_\bullet^\pm=\jmath(P_\bullet^\pm).
\end{align*}
These are subalgebras of $\tU$ and $\bbtU_\bullet$, respectively. The restrictions of $\jmath$ give Hopf algebra isomorphisms
\[ \jmath_{L_\bullet}: L_\bullet \rightarrow \calL_\bullet, \quad \jmath_{\widetilde{L}_\bullet}: \widetilde{L}_\bullet \rightarrow \widetilde{\calL}_\bullet, \quad \jmath_{\check{L}_\bullet}:\check{L}_\bullet \rightarrow \calcL_\bullet,\]
coalgebra isomorphisms $\jmath_{\tP_\bullet^\pm}: \tP_\bullet^\pm \rightarrow \caltP_\bullet^\pm$, 
and algebra isomorphisms
\[ \jmath_{\U^\pm}:\U^\pm \rightarrow \bbU_\bullet^\pm, \quad \jmath_{P^{\pm}_\bullet}:P^\pm_\bullet \rightarrow \calP^\pm_\bullet;\]
see \cite[\S 3.1]{LWZ26}.

We have the split Hopf projections:
\[
\pi_\bullet^\pm:\caltP_\bullet^\pm\longrightarrow\widetilde{\calL}_\bullet,
\]
where both projections fix $\widetilde{\calL}_\bullet$ and $\pi_\bullet^+(\calE_i)=\pi_\bullet^-(\calF_i)=0$, for $i \in \I_\circ$. We also define Hopf projections $\pi^\pm :\tP_\bullet^\pm \rightarrow \tL_\bullet$ in a similar way.
Let 
\begin{align}
	R_\bullet^{\pm,l}&=\{p\in\tP_\bullet^\pm\mid (\id\otimes\pi^\pm)\Delta(p)=p\otimes1\}, \label{eq:left radical} \\
    R_\bullet^{\pm,r}&=\{a\in\tP_\bullet^\pm \mid
	(\pi^\pm \otimes\id)\Delta(a)=1\otimes a\}, \label{eq:right radical} \\
    \calR_\bullet^{\pm,l}&=\{p\in\caltP_\bullet^\pm\mid (\id\otimes\pi_\bullet^\pm)\Delta_\bullet(p)=p\otimes1\}, \label{eq:left cal radical} \\
    \calR_\bullet^{\pm,r}&=\{a\in\caltP_\bullet^\pm \mid
	(\pi_\bullet^\pm \otimes\id)\Delta_\bullet(a)=1\otimes a\}. \label{eq:right cal radical}
\end{align}
(Note that the counterparts of $R_\bullet^{\pm,l}, R_\bullet^{\pm,r}$ were denoted by  $\calR_{\I_\bullet}^{\pm,l},\calR_{\I_\bullet}^{\pm,r}$ in \cite[\S 2.2]{KY26}.  For the Drinfeld double version, see also \cite[Proposition 2.6]{LZ26}. The counterparts of $\calR_\bullet^{+,l}, \calR_\bullet^{-,r}$ were denoted by $\calR_{\bullet}^{+},\calR_{\bullet}^{-}$ in \cite[\S 3.2]{LWZ26}.) Since $\jmath: \tU\rightarrow \bbtU_\bullet$ is a coalgebra isomorphism, we have $\jmath(R_\bullet^{\pm,l})=\calR_\bullet^{\pm,l}$, $\jmath(R_\bullet^{\pm,r})=\calR_\bullet^{\pm,r}$.
Define
\begin{align}
    \bDel_{\calR_\bullet^{-,r}}(a)=\sum a^{(1)}\otimes a^{(2)}=\sum a_{(1)} \otimes S_\bullet(\pi_\bullet^-(a_{(2)}))a_{(3)}, \quad \forall a \in \calR_\bullet^{-,r}. \label{eq:braidcoproduct of calR_bullet^-}
\end{align}
It follows from \cite[Proposition 2.4, Lemma 2.5]{KY26} that 
\begin{equation}\label{eqn:descriptionR}
R_\bullet^{-,r}=\bigcap_{i\in \I_\bullet}\ker\partial_i^L|_{\U^-}
      =\U^-\cap \tTD_{\bw}(\U^-).
  \end{equation}

\begin{lemma}[{\cite[\S 3.2]{LWZ26}}]
    \label{lem:structure of calR_bullet^-}
    (1) The multiplication gives the following isomorphisms of vector spaces
    \begin{align}
        \caltP_\bullet^+ \cong \calR_\bullet^{+,l} \otimes \caltL_\bullet, \quad \caltP_\bullet^- \cong \caltL_\bullet \otimes \calR_\bullet^{-,r}. \label{eq:P_bullet^pm cong caltL_bullet otimes R_bullet^pm}
    \end{align}

    (2) $(\calR_\bullet^{-,r},\bDel_{\calR_\bullet^{-,r}},\varepsilon_\bullet)$ is a coalgebra.
\end{lemma}

\subsection{The base algebra \texorpdfstring{$\bbBb$}{bbBb} and iHopf algebra \texorpdfstring{$\Bi$}{Bi}}

Recall that the restrictions of $\jmath$ give algebra isomorphisms $\jmath_{\U^-}: \U^- \rightarrow \bbU_\bullet^-$ and $\jmath_{P_\bullet^+}: P_\bullet^+ \rightarrow \calP_\bullet^+$. We define the algebra homomorphism
\begin{equation}
	\Theta_\bullet:\bbU_\bullet^- \rightarrow \calP_\bullet^+,\quad
	\Theta_\bullet
	=\jmath_{P_\bullet^+} \circ \widetilde{T}_{\wb} \circ \tau \circ \omega
	\circ \jmath_{\U^-}^{-1}.
	\label{eq:Theta}
\end{equation}
Denote 
$\calX_i=\Theta_\bullet(\calF_i)$. Then $\calX_b=v_b^{-1}\calF_b(\calK'_b)^{-1}$ if $b \in \I_\bullet$, and $\calX_i=\jmath_{P_\bullet^+}\tTD_{w_\bullet}(E_{\tau i})$ if $i \in \wI$.

Let
\[  \calcP_\bullet^-=\langle \calcL_\bullet,\calF_i\mid i\in\wI\rangle. \]
Multiplication induces the following linear isomorphisms
\[ \calcL_\bullet^{\ge 0} \otimes \bbU_\bullet^-
\cong \calcP_\bullet^-\cong \check{\calL}_\bullet \otimes \calR_\bullet^{-,r},\]
where $\calcL_\bullet^{\ge 0}=\calL_\bullet^+ \calcL^0_\bullet$. Using this factorization and \cite[Proposition 3.7]{LWZ26}, we have an algebra homomorphism
\begin{align}
\begin{split}
	\eta:\calcP_\bullet^- & \longrightarrow \caltP_\bullet^+,
    \qquad
	\eta(hx) =g_\bullet(\nu) h \Theta_\bullet(x)\calK'_\nu,
	\qquad \forall h \in \calcL_\bullet^{\ge 0}, x\in (\bbU_\bullet^-)_{-\nu}.
\end{split}
	\label{eq:etadefinition}
\end{align}
where every product on the right is in $\bbtU_\bullet$, and
\begin{equation}
	g_\bullet(\nu)=v^{\frac{1}{2}\left(c_\bullet(\nu,\theta \nu)-\sum_i n_i c_\bullet(\alpha_i,\theta \alpha_i)\right)}	\prod_{b\in\bI}v_b^{n_b}, \quad \forall \nu=\sum_i n_i\alpha_i\in Q.
	\label{eq:gexplicit}
\end{equation}
Moreover, it satisfies 	\begin{equation}		
        \eta|_{\calcL_\bullet}=\id_{\calcL_\bullet},\quad
	    \eta(\calF_i)=\calX_i\calK'_i, \quad \forall  i\in\wI.
		\label{eq:etagenerators}
	\end{equation}
    
For $\lambda\in Q_\circ$ and $\nu\in Q$, let
\begin{equation}
	\omega_\bullet^\tau(\lambda,\nu)
	=(\lambda,\nu)-(\tau\lambda,p_\bullet\nu).
	\label{eq:rawweight}
\end{equation}
We define an algebra $\bbBb$ on the  underlying space  $P_\bullet^{-}\otimes\Q(v^{\frac{1}{2}})[t_i^{\pm 1} \mid i \in \I_\circ]$ with multiplication given by
\begin{equation}
	(x \otimes t_\lambda) (y \otimes t_\mu)= v^{\omega_\bullet^\tau(\lambda,\nu)} xy \otimes t_{\lambda+\mu}, \quad \forall x,y \in P_\bullet^-, \lambda,\mu \in Q_\circ \text{ with } y \in \tU_{-\nu}.
	\label{eq:rawsource}
\end{equation}
We will abbreviate $x \otimes t_\lambda$ as $xt_\lambda$. By \cite[Lemma 3.6]{LWZ26},  there is an injective algebra homomorphism
	\[
	\check{\iota}:\bbBb \longrightarrow \bbtU_\bullet,\quad
	ut_\lambda\longmapsto\jmath_{P_\bullet^-}(u)\fh_\lambda, \quad \forall u \in P_\bullet^-, \lambda \in Q_\circ.
	\]
Its image is 
	$\calcP_\bullet^-\cong \check{\calL}_\bullet \otimes \calR_\bullet^{-,r}$. 
\begin{lemma}[{\cite[Propositions 3.10, 3.11]{LWZ26}}]
	\label{lem:maps from LWZ26}
    
    (1) There exists an algebra embedding
	\begin{equation}
		\check{\jmath}:\bbBb\longrightarrow \bbtU_\bullet,\quad
		\check{\jmath}(\check{\iota}^{-1}(ha))
		=h\sum\eta(a^{(1)})a^{(2)},
		\quad \forall h\in \calcL_\bullet, a\in\calR_\bullet^{-,r}.
		\label{eq:j}
	\end{equation}
	The image of $\check{\jmath}$ is a right coideal of $\bbtU_\bullet$.

    (2) The map
	\begin{equation}
		\check{\delta}:\bbBb \rightarrow \bbBb \otimes \bbtU_\bullet,\quad
		\check{\delta}=(\check{\jmath}^{-1} \mid_{\check{\jmath}(\bbBb)} \otimes \id) \Delta_\bullet \check{\jmath}
		\label{eq:deltaexplicit}
	\end{equation}
	provides a right $\bbtU_\bullet$-comodule algebra structure on $\bbBb$. Write (cf. \cite[Proposition 5.12]{Ko14})
    \begin{align}
        \label{eq:coproduct of TbwE}
        \Delta(\tT_{w_\bullet}(E_{\tau i}))=\tT_{w_\bullet}(E_{\tau i}) \otimes 1+\sum_r \ell_{ir} K_{\tau i} \otimes p_{ir}, \quad \ell_{ir} \in L_\bullet, p_{ir} \in \U^+ \cap \ker \varepsilon.
    \end{align}
    Then on the generators of $\bbBb$ we have
    \begin{equation}
        \begin{array}{@{}l@{\qquad}l@{}}
            \check{\delta}(l)=\sum l_{(1)}\otimes\jmath_{\widetilde{L}_\bullet}(l_{(2)}), & \forall l \in L_\bullet, \\
            \check{\delta}(t_\lambda)=t_\lambda \otimes \fh_\lambda, & \forall \lambda \in Q_\circ, \\
		    \check{\delta}(F_i)=F_i\otimes\calK'_i+1\otimes\calF_i
		    +\sum_r\ell_{ir}t_i \otimes \mathfrak{p}_{ir} \calK'_i, & \forall i \in \wI,
        \end{array} \label{eq:deltagen}
    \end{equation}
    where $\mathfrak{p}_{ir}=\jmath(p_{ir})$.
\end{lemma}
Note that $\check{\iota}(\bbBb)=\calcP_\bullet^-$ and $\check{\iota}|_{P_\bullet^{-}}=\jmath|_{P_\bullet^{-}}$.
\begin{lemma}\label{lem:eta-ex and injective}
 For $x\in(\tTD_{\bw}^{-1}(\U^-))_{-\gamma}$ and $\gamma\in Q$, we have
 \begin{equation}
     \label{eq:eta-extended}
 \eta(\jmath(x))=g_\bullet(\gamma)
      \jmath\bigl((\tau\circ\omega\circ\tTD_{\bw})(x)\bigr)
      \mathcal K_\gamma'.
 \end{equation}
 Moreover, $\eta\circ\check{\iota}:\bbBb\rightarrow \caltP_\bullet^+$ is injective.
\end{lemma}
\begin{proof}
 By Lemma \ref{lem:Tw-on-b} and \eqref{eqn:descriptionR}, we know $\tTD_{\bw}^{-1}(\U^-)=\langle\tTD_{\bw}^{-1}(F_i),E_bK_b'^{-1}\mid i\in\wI,b\in\bI\rangle\subseteq P_\bullet^{-}$. A direct check shows that $E_bK_b'^{-1}$ satisfies \eqref{eq:eta-extended} for $b\in\bI$. Together with \eqref{eq:etadefinition}, we find that the generators of $\tTD_{\bw}^{-1}(\U^-)$ satisfy \eqref{eq:eta-extended}. Suppose that  $x\in(\tTD_{\bw}^{-1}(\U^-))_{-\mu}$ and $y\in(\tTD_{\bw}^{-1}(\U^-))_{-\nu}$ both satisfy \eqref{eq:eta-extended}. By \eqref{eq:rawrelations}, we have
 \begin{align*}
   \eta(\jmath(xy))=&  \eta(\jmath(x))\cdot_\bullet \eta(\jmath(y))=g_\bullet(\mu)g_\bullet(\nu)
      \jmath\bigl((\tau\circ\omega\circ\tTD_{\bw})(x)\bigr)\mathcal K_\mu'\cdot_\bullet\jmath\bigl((\tau\circ\omega\circ\tTD_{\bw})(y)\bigr)\mathcal K_\nu'\\
      =&g_\bullet(\mu)g_\bullet(\nu)v^{c_\bullet(\mu,\theta\nu)}
      \jmath\bigl((\tau\circ\omega\circ\tTD_{\bw})(xy)\bigr)\mathcal K_{\mu+\nu}'\\
      =&g_\bullet(\mu+\nu)
      \jmath\bigl((\tau\circ\omega\circ\tTD_{\bw})(xy)\bigr)\mathcal K_{\mu+\nu}'.
 \end{align*}
 The last equality follows from the definition of $g_\bullet$ and $c_\bullet(\mu,\theta\nu)=c_\bullet(\theta\mu,\nu)$. Hence \eqref{eq:eta-extended} follows by induction.

 The PBW decomposition of $\bbBb$ gives a linear isomorphism
\begin{equation}\label{eq:pbw-bbBb}
 \tTD_{\bw}^{-1}(\U^-)\otimes L_\bullet^0\otimes L_\bullet^-
                 \otimes\Q(v^{\frac{1}{2}})[t_i^{\pm 1} \mid i \in \I_\circ]\xrightarrow{\ \mathrm{mult}\ }\bbBb.
\end{equation}
By \eqref{eq:etagenerators} and \eqref{eq:eta-extended}, we can see that $\eta\circ\check{\iota}|_{L_\bullet^-},\ \eta\circ\check{\iota}|_{\tTD_{\bw}^{-1}(\U^-)}$ are injective and 
\begin{equation}\label{eq:im of res-eta}
  \eta\circ\check{\iota}(L_\bullet^-)\subseteq\oplus_{\nu\in Q_\bullet^+}(\bbU_\bullet^-)_{-\nu},\qquad\eta\circ\check{\iota}(\tTD_{\bw}^{-1}(\U^-))\subseteq\oplus_{\mu\in Q^+} (\bbU_\bullet^+)_{\mu}\mathcal K'_{-\theta\mu}.
\end{equation} 
So $\eta\circ\check{\iota}$ gives a linear isomorphism
\begin{align}\label{eq:pbw-eta}
    \tTD_{\bw}^{-1}(\U^-)\otimes L_\bullet^0\otimes L_\bullet^-
                 \otimes&\Q(v^{\frac{1}{2}})[t_i^{\pm 1} \mid i \in \I_\circ]\xrightarrow{\ \eta\circ\check{\iota}\ }\\
                 &\eta(\check{\iota}(\tTD_{\bw}^{-1}(\U^-)))\otimes \mathcal L_\bullet^0\otimes\eta(\mathcal L_\bullet^-)\otimes\Q(v^{\frac{1}{2}})[\mathfrak h_i^{\pm 1} \mid i \in \I_\circ].\notag
\end{align}
By \eqref{eq:D_bullet triangular} and \eqref{eq:im of res-eta}, the multiplication
\begin{equation*}
   \eta(\check{\iota}(\tTD_{\bw}^{-1}(\U^-)))\otimes \mathcal L_\bullet^0\otimes\eta(\mathcal L_\bullet^-)\otimes\Q(v^{\frac{1}{2}})[\mathfrak h_i^{\pm 1} \mid i \in \I_\circ]\xrightarrow{\ \cdot_\bullet\ }\bbtU_\bullet 
\end{equation*}
is injective. Hence $\eta\circ\check{\iota}$ is injective, as desired.
\end{proof}

Now we can introduce the iHopf algebra $\Bi$. Denote $\check{\delta}(x)=\sum x_{\langle0\rangle} \otimes x_{\langle1\rangle}$ for $x \in \bbBb$, where the second factor belongs to $\bbtU_\bullet$. Recall the bilinear form $\kappa_\bullet^{-1}$ given by \eqref{eq:formula-inverse of kapa}. The iHopf algebra $\Bi=(\bbBb,\star)$ is an associative unital algebra with underlying vector space  $\bbBb$, and multiplication $\star$ given by 
\begin{equation}
	x\star y
	=\sum x_{\langle0\rangle}y_{\langle0\rangle}
	\kappa_\bullet^{-1}(x_{\langle1\rangle},y_{\langle1\rangle}),
	\quad \forall x,y \in \bbBb.
	\label{eq:star}
\end{equation} 
Here the juxtaposition of the first factors is the ordinary product in
$\bbBb$. The map
	\begin{equation}
		\delta=(\id\otimes\jmath^{-1})\check{\delta}:
		\Bi\longrightarrow\Bi\otimes \tU
		\label{eq:deformedcoaction}
	\end{equation}
	is a right comodule-algebra coaction; see \cite[Theorem 3.12]{LWZ26}. 

For any $xt_\lambda \in \bbBb$ with $\wt(x)=-\nu$, $p_\circ(\nu)$ lies in $Q^+_\circ$. Then $(\bbBb,\deg_\circ)$ becomes an $\N$-graded algebra by setting  $\deg_\circ(xt_\lambda)=|p_\circ \nu|$, where $ |p_\circ \nu|=\sum_{i \in \wI} n_i$ if $p_\circ \nu=\sum_{i \in \wI} n_i\alpha_i$. Write $\bbBb=\oplus_{n \in \N} \bbcP_{\bullet,n}^-$.

We define a new multiplication $\od$ on $\bbBb$: for $\lambda,\mu \in Q_\circ$ and homogeneous elements $x,y\in P_\bullet^{-}$ with weights $-\nu,-\gamma$, respectively, let
\begin{align}
 (xt_\lambda)\od(yt_\mu)
 =& v^{(\lambda+p_\circ \nu, \tau \mu)} (xt_\lambda)(yt_\mu) 
=v^{(\lambda+p_\circ \nu, \tau \mu)+\omega_\bullet^\tau(\lambda,\gamma)}  xyt_{\lambda+\mu}.
 \label{eq:topproduct}
\end{align}
Here the juxtaposition is the ordinary product in $\bbBb$. By \cite[\S 4.1]{LWZ26}, we have the following.

\begin{lemma}[{\cite[Proposition 4.1]{LWZ26}}]
    \label{lem:Bi is a N-filtered algebra and its graded algebra}
    $\Bi$ is an $\N$-filtered algebra with filtration $F_n \Bi:= \oplus_{r \le n} \bbcP_{\bullet,r}^-$. Its associated graded algebra $\gr \Bi$ is isomorphic to $(\bbBb,\od)$.  Moreover, for $x\in \bbcP_{\bullet,r}^-$ and $y\in \bbcP_{\bullet,s}^-$,
\begin{align}
 \label{eq:support}
 x\star y-x\od y\in\bigoplus_{1\leq t\leq\min(r,s)}\bbcP_{\bullet,r+s-2t}^-.
\end{align}
In particular, the two multiplications agree when one factor lies in $\bbcP_{\bullet,0}^-=L_\bullet\otimes\Q(v^{\frac{1}{2}})[t_i^{\pm 1} \mid i \in \I_\circ]$. 
\end{lemma}
Let 
\begin{equation}\label{eq:P=A}
    \check{P}_\bullet^-=\langle P_\bullet^-,h_i^{\pm1}\mid i\in\wI\rangle
\end{equation}
be the horospherical subalgebra corresponding to $(\I=\wI\cup\bI,\tau)$; see \cite[\S 2.4]{KY26}.
For $\la=\sum_{i\in\wI}m_i\alpha_i$, we set
\begin{equation}\label{eq:d-tau-la}
    d_\tau(\la)=v^{\frac{1}{2}\big(\sum_{i\in\wI}m_i(\alpha_i,\alpha_{\tau i})-(\la,\tau \la)\big)}.
\end{equation}
It is routine to check that
\begin{align}
    \label{eq:dtauproperty}
    d_\tau(\lambda+\lambda')=v^{-(\lambda,\tau \lambda')} d_\tau(\lambda) d_\tau(\lambda') , \quad \forall \lambda,\lambda' \in Q_\circ.
\end{align}
\begin{lemma}[{\cite[Lemma 5.2]{LWZ26}}]
  There exists an isomorphism of $\N$-graded algebras:
  \begin{equation}\label{eq:twisted-linear-map}
      \aleph_\bullet:(\bbBb,\od)\longrightarrow\check{P}_\bullet^-,\quad ut_\la\mapsto d_\tau(\la)v^{-(\tau \la,p_\circ \nu)}uh_\la,\quad \la\in Q_\circ,u\in P_\bullet^-\cap\tU_{-\nu}.
  \end{equation}
\end{lemma}

\begin{lemma}[{\cite[Theorem 4.6, Lemma 5.1, Theorem 5.3]{LWZ26}}]
    \label{lem:character Gamma on Bi and the isomorphism between ihopf and iqg}
    
    (1) There exists a character $\Gamma_\bullet:\Bi \rightarrow \Q(v^{\frac{1}{2}})$ such that
    \[ \Gamma_\bullet(l t_\lambda)=\varepsilon(l) d_\tau(\lambda), \quad \Gamma_\bullet(F_i)=0, \quad \forall l \in L_\bullet, \lambda \in Q_\circ, i \in \wI. \]

    (2) The map \[ \xi_\bullet^\imath=(\Gamma_\bullet \otimes \id) \delta=(\Gamma_\bullet \otimes \jmath^{-1}) \check{\delta}:\Bi\longrightarrow \tU \] defines an algebra isomorphism from $\Bi$ onto $\tUi$.
 Moreover, for $\la\in Q_\circ,i\in\wI$ and $x\in L_\bullet$,
    we have
    \begin{equation}\label{eq:formula for xi on generators}
      \xi_\bullet^\imath(x)=x,\qquad \xi_\bullet^\imath(F_i)=B_i,\qquad \xi_\bullet^\imath(t_\la)=d_\tau(\la)h_\la.
    \end{equation}
\end{lemma}
\subsection{A left multiplication formula}
For $i\in\wI$, we define the linear function:
\begin{equation}\label{eq:lambda}
 \lambda_i:\bbtU_\bullet\longrightarrow\Q(v^{\frac{1}{2}}),\qquad
 \lambda_i(c\otimes d)=\varphi_B(c,\vartheta_i)\varepsilon_B(d).
\end{equation}

\begin{lemma}\label{lem:general-left}
For $i\in\wI$ and $z\in\bbBb$,
\begin{equation}\label{eq:general-left}
 F_i\star z=F_i\od z+(\id\otimes\lambda_i)(\check{\delta}(z)).
\end{equation}
\end{lemma}
\begin{proof}
  Using \eqref{eq:deltagen} and \eqref{eq:star}, we have
  \begin{align*}
    F_i\star z=\sum\Big( F_iz_{\langle0\rangle}
	\kappa_\bullet^{-1}(\calK'_i,z_{\langle1\rangle})+z_{\langle0\rangle}
	\kappa_\bullet^{-1}(\calF_i,z_{\langle1\rangle})+\sum_r\ell_{ir}t_iz_{\langle0\rangle}\kappa_\bullet^{-1}(\mathfrak{p}_{ir} \calK'_i,z_{\langle1\rangle}) \Big).
  \end{align*}
 By \eqref{eq:coproduct of TbwE}, $p_{ir}\in\U^+\cap\ker\varepsilon$.
Write $p_{ir}=\widetilde p_{ir}^+$ with $\widetilde p_{ir}\in\ff$.
Then $\mathfrak p_{ir}\calK'_i=\widetilde p_{ir}\otimes t_i$ by
\eqref{eq:ordered-product}. Since $\varepsilon_B(\widetilde p_{ir})=0$,
the last term vanishes by \eqref{eq:formula-inverse of kapa}.
  
  Since $i\in\wI$, by using \eqref{eq:formula-inverse of kapa}, we have for $c\otimes d\in\bbtU_\bullet$ 
  \begin{align*}
  \kappa_\bullet^{-1}(\calF_i,c\otimes d)=&\varepsilon_B(d)\big(\sum\varphi_B(\varepsilon_B(c_{(1)})c_{(2)},\vartheta_i)+\varphi_\bullet(c_{(1)},S_B^{-1}(\vartheta_i))
\varphi_B(c_{(2)},t_i)\big)\\
=&\varepsilon_B(d)\varphi_B(c,\vartheta_i)\\
=&\la_i(c\otimes d).
  \end{align*}
Then we have $\sum z_{\langle0\rangle}
	\kappa_\bullet^{-1}(\calF_i,z_{\langle1\rangle})=(\id\otimes\lambda_i)(\check{\delta}(z))$.
  By \eqref{eq:formula-inverse of kapa} and Lemma~\ref{lem:Bi is a N-filtered algebra and its graded algebra}, we have 
  \begin{equation*}
     \sum F_iz_{\langle0\rangle}
	\kappa_\bullet^{-1}(\calK'_i,z_{\langle1\rangle})=F_i\od z .
  \end{equation*}
This proves \eqref{eq:general-left}. 
\end{proof}
Recall the algebra $\caltP_\bullet^+$ defined in Subsection \ref{subsec:2-cocycle and para-cova}. By definition of $\bbtU_\bullet$, we can define a Hopf projection
\begin{equation}\label{eq:rho+}
 \rho^+:\bbtU_\bullet\longrightarrow \caltP_\bullet^+,\qquad
 \rho^+|_{\widetilde{\mathcal P}_\bullet^+}=\id_{\widetilde{\mathcal P}_\bullet^+}, \qquad
 \rho^+(\mathcal F_i)=0\quad(i\in\wI).
\end{equation}
\begin{lemma}
We have
\begin{equation}\label{eq:rho-identities}
 \rho^+\circ \check{\jmath}=\eta\circ\check{\iota},
 \qquad\lambda_i\circ\rho^+=\lambda_i\quad(i\in\wI).
\end{equation}
Consequently, for $z\in\bbBb$,
\begin{equation}\label{eq:key-contraction}
 \eta\circ\check{\iota}\circ
   (\id\otimes\lambda_i)\circ\check{\delta}(z)
 =(\id\otimes\lambda_i)\circ
   \Delta_\bullet\circ\eta\circ\check{\iota}(z).
\end{equation}
\end{lemma}
\begin{proof}
   Since $\rho^+\circ \check{\jmath}$ and $\eta\circ\check{\iota}$ are algebra homomorphisms, a direct check on generators implies $\rho^+\circ \check{\jmath}=\eta\circ\check{\iota}$.

  There is a Hopf projection $p^\flat_\bullet:\tB\longrightarrow\langle\vartheta_i,t_\la\mid i\in\bI,\la\in Q\rangle$ given by
\begin{equation}\label{eq:borel-projection}
 p_\bullet^\flat(t_\lambda)=t_\lambda,\qquad
 p_\bullet^\flat(\vartheta_j)
 =\begin{cases}\vartheta_j,&j\in\bI,\\0,&j\in\wI.
   \end{cases}
\end{equation}
For $a\otimes b\in\bbtU_\bullet$, using \eqref{eq:ordered-product}, we have
 \begin{align*}
 \rho^+(a\otimes b)&=\rho^+(a\otimes 1)\cdot_\bullet\rho^+(1\otimes b)=\rho^+(a\otimes 1)\cdot_\bullet\rho^+(1\otimes p_\bullet^\flat(b))=a\otimes p_\bullet^\flat(b),\\
 \lambda_i(\rho^+(a\otimes b))
 &=\varphi_B(a,\vartheta_i)
     \varepsilon_B(p_\bullet^\flat(b))=\varphi_B(a,\vartheta_i)
     \varepsilon_B(b)=\lambda_i(a\otimes b).
 \end{align*}
 It follows that $\lambda_i\circ\rho^+=\lambda_i$ for $i\in\wI$.

 Finally, since $\rho^+$ is a Hopf algebra homomorphism, using \eqref{eq:deltaexplicit} and \eqref{eq:rho-identities}, we get
 \begin{align*}
    ((\eta\circ\check{\iota})\otimes\rho^+)\circ\check{\delta}
 &=(\rho^+\otimes\rho^+)\circ(\check{\jmath}\otimes\id)\circ\check{\delta}\\
 &=(\rho^+\otimes\rho^+)\circ\Delta_\bullet\circ \check{\jmath}\\
 &=\Delta_\bullet\circ\eta\circ\check{\iota}. 
 \end{align*}
 Applying $\id\otimes\lambda_i$ to the above and using \eqref{eq:rho-identities}, we have
\begin{align*}\label{eq:contraction-sum}
(\id\otimes\lambda_i)\circ
   \Delta_\bullet\circ\eta\circ\check{\iota}(z)=&(\id\otimes\lambda_i)\circ((\eta\circ\check{\iota})\otimes\rho^+)\circ\check{\delta}(z)
   =((\eta\circ\check{\iota})\otimes\la_i)\circ\check{\delta}(z).
\end{align*}
This proves \eqref{eq:key-contraction}.
\end{proof}

Recall the subalgebra $R_\bullet^{-,r}$ in \eqref{eq:right radical}.

\begin{proposition}\label{prop:left-multiplication-star}
    For $i\in\wI$ and $u\in\sigma(R_{\bullet}^{-,r})_{-\nu}$, we have
    \begin{equation}\label{eq:multiplication formula}
        F_i\star u=F_i\od u+(v_i-v_i^{-1})v^{-(\alpha_i,\theta\alpha_i+\alpha_{\tau i}+p_\bullet\nu)}(\tTD_{\bw}^{-1}\circ\partial_{\tau i}^L\circ\tTD_{\bw})(u)K'_{-\theta\alpha_i-\alpha_{\tau i}}t_{\tau i}.
    \end{equation}
\end{proposition}    
\begin{proof}
Let $\tU^+_{\geq0}$ (resp. $\bbtU_{\bullet,\geq0}^+$) be the Hopf subalgebra generated by $E_i,K_i^{\pm1}$ $(i\in\I)$ (resp. $\mathcal E_i,\mathcal K_i^{\pm1}$ $(i\in\I)$). Since $\jmath|_{\tU^+_{\geq0}}:\tU^+_{\geq0}\rightarrow\bbtU_{\bullet,\geq0}^+$ is a Hopf algebra isomorphism, for $p\in\U^+$, we get
\begin{equation}\label{eq:positive-extract}
 (\id\otimes\lambda_i)\circ\Delta_\bullet(\jmath(p)\mathcal K_\nu')
 =(v_i-v_i^{-1})\jmath(\partial_i^L p)\mathcal K_i\mathcal K_\nu'.
\end{equation}
By \eqref{eqn:descriptionR}, we know that $\sigma(R_{\bullet}^{-,r})=\U^{-}\cap\tT_{w_\bullet}^{-1}(\U^-)$. Thus $\tTD_{\bw}(u)\in\U^-$.
Using $\partial_i^L\circ\tau\circ\omega=\tau\circ\omega\circ\partial_{\tau i}^L$, \eqref{eq:etadefinition} and \eqref{eq:key-contraction} give
\begin{align*}
    (\eta\circ\check{\iota})((\id\otimes\lambda_i)\circ\check{\delta}(u))=&(\id\otimes\lambda_i)\circ
   \Delta_\bullet(\eta\circ\check{\iota}(u))\\
   =&(v_i-v_i^{-1})g_\bullet(\nu)\jmath\bigl((\tau\circ\omega\circ\partial_{\tau i}^L\circ\tTD_{\bw})(u)\bigr)\mathcal K_i\mathcal K_\nu'.
\end{align*}

 On the other hand, \eqref{eq:eta-extended} gives
 \begin{align*}
    (\eta\circ\check{\iota})\Big((\tTD_{\bw}^{-1}\circ\partial_{\tau i}^L\circ\tTD_{\bw})(u)K'_{-\theta\alpha_i-\alpha_{\tau i}}t_{\tau i}\Big)= &g_\bullet(\nu+\theta\alpha_i)
 \jmath\bigl((\tau\circ\omega\circ\partial_{\tau i}^L
                         \circ\tTD_{\bw})(u)\bigr)
       \mathcal K_{\nu-\alpha_{\tau i}}'\mathfrak h_{\tau i}\\
       =&g_\bullet(\nu+\theta\alpha_i)
 \jmath\bigl((\tau\circ\omega\circ\partial_{\tau i}^L
                         \circ\tTD_{\bw})(u)\bigr)
       \mathcal K_{i}\mathcal K_{\nu}'.
 \end{align*}
 Since $g_\bullet(\nu+\theta\alpha_i)=v^{(\alpha_i,\theta\alpha_i+\alpha_{\tau i}+p_\bullet\nu)}g_\bullet(\nu)$, we obtain
 \begin{align*}
  (\eta\circ\check{\iota})((\id\otimes\lambda_i)\circ\check{\delta}(u))
  =&(v_i-v_i^{-1})v^{-(\alpha_i,\theta\alpha_i+\alpha_{\tau i}+p_\bullet\nu)}(\eta\circ\check{\iota})
  \\
  &\times\Big((\tTD_{\bw}^{-1}\circ\partial_{\tau i}^L\circ\tTD_{\bw})(u)K'_{-\theta\alpha_i-\alpha_{\tau i}}t_{\tau i}\Big).
 \end{align*}
 By Lemma \ref{lem:eta-ex and injective}, $\eta\circ\check{\iota}$ is injective. It follows that 
 \begin{equation*}
     (\id\otimes\lambda_i)\circ\check{\delta}(u)=(v_i-v_i^{-1})v^{-(\alpha_i,\theta\alpha_i+\alpha_{\tau i}+p_\bullet\nu)}(\tTD_{\bw}^{-1}\circ\partial_{\tau i}^L\circ\tTD_{\bw})(u)K'_{-\theta\alpha_i-\alpha_{\tau i}}t_{\tau i}.
 \end{equation*}
 This implies \eqref{eq:multiplication formula}.
\end{proof} 

Note that \eqref{eq:multiplication formula} can be rewritten as 
\begin{equation}\label{eq:twisted product-left multipication}
  F_i\star u=F_i\od u+(v_i-v_i^{-1})v^{-(\alpha_i,\theta\alpha_i+\nu)}(\tTD_{\bw}^{-1}\circ\partial_{\tau i}^L\circ\tTD_{\bw})(u)K'_{-\theta\alpha_i-\alpha_{\tau i}}\od t_{\tau i}.  
\end{equation}
\section{A comparison between iHopf algebras and the star product}
\label{sec:ihopf and short star product}

In this section, we review the star product $(\cP_\bullet^-,*)$ from \cite{KY26} and prove that $\Bi$ and $(\cP_\bullet^-,*)$ are isomorphic using the map $\aleph_\bullet$ defined in \eqref{eq:twisted-linear-map}. 

\subsection{The Letzter map and star product}
\label{subsec:letzter map}

The left and right adjoint actions $\ad_l$ and $\ad_r$ of $\tU$ are defined as
\begin{equation}\label{adjoint action}
    \ad_l(a)(b)=\sum a_{(1)}bS(a_{(2)}),\quad \ad_r(a)(b)=\sum S(a_{(1)})ba_{(2)},
\end{equation}
where $\Delta(a)=\sum a_{(1)}\otimes a_{(2)}$ is written in Sweedler notation.

Recall the subalgebras $R_\bullet^{\pm,r}$ of $\tU$ defined in \eqref{eq:right radical}. The arguments of \cite[\S 2.2]{KY26} show that
\begin{align}
    R_{\bullet}^{-,r}=\langle\ad_r(L_\bullet)(F_i)\mid i\in\wI\rangle,\qquad R_{\bullet}^{+,r}=\langle \ad_r(L_\bullet)(E_iK_i^{-1})\mid i\in\wI\rangle.
\end{align}
Multiplication induces the following linear isomorphisms:
\begin{align}
     R_\bullet^{-,r}\otimes \tL_\bullet &\otimes R_\bullet^{+,r}\cong \tU,\qquad
     \label{eq:triang_Upm of R}
    R_\bullet^{-,r}\otimes L_\bullet^-\cong \U^-, &\qquad S(L_\bullet^+)\otimes R_\bullet^{+,r} \cong S(\U^+).
\end{align}
Recall that $R_\bullet^{\pm,r}$ are right coideal
subalgebras of $\tU$. For the descriptions of $R_\bullet^{-,r}$ in terms of skew derivations and braid group symmetries, see \eqref{eqn:descriptionR}.

Recall the subalgebra $\cL_\bullet$ from \eqref{def:bI to quantum group and iCartan} and $\cP_\bullet^-\subset \tU$ from \eqref{eq:P=A}. 
By \eqref{eq:triang_Upm of R} and \cite[Theorem 2.1]{KY21}, multiplication gives the linear isomorphisms
\begin{align}\label{eq:A-triang-1}
    R_\bullet^{-,r}\otimes \cL_\bullet\longrightarrow \cP_\bullet^-,\qquad \cL_\bullet\otimes R_\bullet^{-,r} \longrightarrow \cP_\bullet^-.
\end{align}

Consider the subalgebra $\tU^{\text{poly}}\subset \tU$ defined by
\begin{equation*}
    \tU^{\text{poly}}=\langle\cP_\bullet^-,E_jK_j^{-1},K_j^{-1}\mid j\in\wI\rangle.
\end{equation*}
Adapting the arguments of \cite[\S 2.5]{KY26}
to the Drinfeld double setting (see also \cite{LZ26}), multiplication
gives a linear isomorphism
\begin{align}
    \label{eq:Upoly-triang-1}
    \cP_\bullet^-\otimes \Q(v^\frac{1}{2})[K_i^{-1}\,|\,i\in \I_\circ]\otimes R_{\bullet}^{+,r}\cong \tU^\poly.
\end{align}
Set $R_{\bullet,+}^{+,r}=R_\bullet^{+,r}\cap\ker\varepsilon$ and consider the left ideal $\cJ_\bullet$ of $\tU^\poly$ defined by
\begin{equation}\label{eq:J-triang}
   \cJ_\bullet=\tU^\poly\Bigl(R_{\bullet,+}^{+,r}
+\sum_{j\in\wI}\Q(v^\frac{1}{2}) K_j^{-1}\Bigr)= \tU^\poly\Span\{E_jK_j^{-1},K_j^{-1}\mid j\in\wI\}\cL_\bullet.
\end{equation}
The triangular decomposition \eqref{eq:Upoly-triang-1} yields the vector space decomposition
  \begin{align}\label{eq:Upoly-decomp}
     \tU^\poly = \cP_\bullet^-\oplus \cJ_{\bullet}.
  \end{align}

Let $\psi:\tU^\poly\rightarrow \cP_\bullet^-$ denote the $\Q(v^\frac{1}{2})$-linear projection with respect to the direct sum decomposition \eqref{eq:Upoly-decomp}. Since $\tUi$ is a subalgebra of $\tU^{\text{poly}}$, $\psi$ restricts to a map $\psi:\tUi\rightarrow \cP_\bullet^-$, called the \textit{Letzter map}.

The algebra $\tUi$ has a natural $\N$-filtration $\cF_*$ determined by  
\begin{equation}
\begin{aligned}\label{eq:filt-def}
  \deg(B_i)=1 \quad \mbox{for $i\in \wI$},\qquad
  \deg(h)=0 \quad \mbox{for $h\in \cL_\bullet$.}
\end{aligned}
\end{equation}
The horospherical subalgebra $\cP_\bullet^-$ is $\N$-graded via the degree function given by
  \begin{align*}
     \deg(F_i)=1 \quad \mbox{for all $i\in \wI$,}\qquad
     \deg(h)=0 \quad \mbox{for all $h\in \cL_\bullet$}.
  \end{align*}
For $n\in \N$, let $\cP_{\bullet,n}^-$ denote the $n$-th graded component of $\cP_\bullet^-$ and write $\check{P}_{\bullet, <n}^-=\bigoplus_{m=0}^{n-1}\check{P}_{\bullet, m}^-$.
Let $\gr(\tUi)$ be the associated graded algebra. Following \cite[Lemma 2.7]{KY26}, there exists an algebra isomorphism
\begin{align}\label{eq:varphi}
  \psi':\cP_\bullet^- \rightarrow \gr(\tUi)
\end{align}
given by $\psi'(F_i)=B_{i}$ for all $i\in \wI$ and $\psi'(h)=h$ for all $h\in \cL_\bullet$.

By construction, the Letzter map $\psi:\tUi\rightarrow \cP_\bullet^-$ is a filtered linear map. Let
\begin{align*}
  \gr(\psi):\gr(\tUi)\rightarrow \gr(\cP_\bullet^-)\cong \cP_\bullet^-
\end{align*}
be the associated graded map. 

\begin{lemma} [{\cite[Lemmas 2.10 and 2.11]{KY21}}]
    \label{lem:Letzter-props}
    The Letzter map $\psi:\tUi\rightarrow \cP_\bullet^-$ is a linear isomorphism of filtered vector spaces with associated graded map $\gr(\psi)=\psi'^{-1}$. Moreover, the following hold:
    \begin{enumerate}
      \item $\psi(ab) = \psi(a\psi(b))$ for all $a,b\in \tUi$;
      \item $\psi(h_1bh_2) = h_1\psi(b) h_2$ for all $b\in \tUi$, $h_1,h_2\in \cL_\bullet$;
      \item $\psi(\tTD_i(b))=\tTD_i(\psi(b))$ for all $i\in \bI$ and $b\in\tUi$;
      \item $\psi(ab)-\psi(a)\psi(b)\in \cP_{\bullet,<m+n}^-$ for all $a\in \cF_m(\tUi)$, $b\in \cF_n(\tUi)$.  
    \end{enumerate}
\end{lemma}
Note that Lemma \ref{lem:Letzter-props} (1)-(3) are valid for all $a,b\in\tU^\poly$.

Following \cite[\S 3.2]{KY26}, we transport the
multiplication of $\tUi$ to $\cP_\bullet^-$
via the Letzter map $\psi$, defining the {\em star product}
\begin{equation}\label{eq:ast-def}
a\cstar b=\psi(\psi^{-1}(a)\psi^{-1}(b)),
\qquad a,b\in\cP_\bullet^-.
\end{equation}
The resulting associative algebra is denoted by
$(\cP_\bullet^-,\cstar)$, and
then $\psi:\tUi\rightarrow(\cP_\bullet^-,\cstar)$
is an algebra isomorphism; see also \cite{LZ26}. 

\begin{lemma}[cf. {\cite[Lemma 3.3]{KY21}}]\label{lem:left-multiplication-*}
For $i\in\wI$, $u\in R_{\bullet}^{-,r}$, and $h\in\cL_\bullet$,
\begin{equation}\label{eq:closed-target}
 F_i\cstar(uh)=F_iuh-(v_i-v_i^{-1})v^{-(\alpha_i,\theta\alpha_i)}K_i'K_{-\theta\alpha_i}
 \tTD_{\bw}\circ\partial_{\tau i}^R\circ\tTD_{\bw}^{-1}(u)h.
\end{equation}
\end{lemma}

\begin{proposition}[{\cite[Theorem 4.6, Corollary 4.7]{KY26}}]\label{prop:sigma of (A,*)}
The map $\sigma:\cP_\bullet^-\rightarrow \cP_\bullet^-$ is an anti-involution of $(\cP_\bullet^-,\cstar)$. Moreover, $\sigma^\imath=\psi^{-1}\circ\sigma\circ\psi$.   
\end{proposition}
\begin{proof}
In the Drinfeld double setting, $\tau$ restricts
to an involutive automorphism of $\tUi$.
Since both summands in \eqref{eq:Upoly-decomp}
are $\tau$-stable, we have
$\tau\circ\psi=\psi\circ\tau$.
Hence $\tau$ is an automorphism of
$(\cP_\bullet^-,\cstar)$.

Adapting the arguments of
\cite[Theorems 4.5 and 4.6]{KY26}
to the Drinfeld double setting, we see that
$\sigma\circ\tau$ is an anti-automorphism of
$(\cP_\bullet^-,\cstar)$.
It follows that so is $\sigma$.

The last assertion follows by comparing
$\sigma^\imath$ and $\psi^{-1}\circ\sigma\circ\psi$
on the generators of $\tUi$.
\end{proof}

\subsection{A comparison between $(\cP_\bullet^-,\cstar)$ and $\Bi$}
Recall the linear isomorphism
$\aleph_\bullet:\bbBb\rightarrow\cP_\bullet^-$
in \eqref{eq:twisted-linear-map}.
We transport the multiplication of the iHopf algebra
$\Bi=(\bbBb,\star)$ to $\cP_\bullet^-$
via $\aleph_\bullet$, defining another product
$*_\imath$ on $\cP_\bullet^-$ by
\begin{equation}\label{eq:another product}
  a*_\imath b=
  \aleph_\bullet\big(
  \aleph_\bullet^{-1}(a)\star
  \aleph_\bullet^{-1}(b)\big),
  \qquad a,b\in\cP_\bullet^-.
\end{equation}
Then $(\cP_\bullet^-,*_\imath)$ is an associative
algebra, and
\begin{equation}\label{eq:twisted map is al-hom of Bi-tA}
  \aleph_\bullet:\Bi\longrightarrow
  (\cP_\bullet^-,*_\imath)
\end{equation}
is an algebra isomorphism.

Recall the anti-involution $\bau^c$ of $\tU$
in \eqref{eq:bauc}, which commutes with $\sigma$.
Both $\bau^c$ and $\sigma$ preserve $\cP_\bullet^-$.
Their composition restricts to a $\Q$-algebra involution
$\wpb$ on $\cP_\bullet^-$ given by
\begin{equation}\label{eq:def-wpb}
   \wpb:=(\sigma\circ\bau^c)|_{\cP_\bullet^-}:
   \cP_\bullet^-\longrightarrow\cP_\bullet^-.
\end{equation}
By \eqref{eq:dual-parameter},
Lemmas \ref{lem:twisting Psi}, \ref{lem:QGbraid-bar}, we have
$\sigma\circ\bau^c\circ\tT_i
=\tT_i^{-1}\circ\sigma\circ\bau^c$
for $i\in\bI$.
It follows that
\begin{equation}\label{eq:comute bau and bau on bR}
\begin{aligned}
  \wpb\circ\tTD_{\bw}|_{\cP_\bullet^-}
  &=\tTD_{\bw}^{-1}\circ\wpb,\qquad
  \wpb(R_\bullet^{-,r})
  =\U^-\cap\tTD_{\bw}^{-1}(\U^-)
  =\sigma(R_\bullet^{-,r}).
\end{aligned}
\end{equation}
\begin{lemma}
  For $j\in\I$, $\mu\in Q^+$ and $x\in\U^-_{-\mu}$, we have
  \begin{equation}\label{eq:bau commute partial}
      \wpb\circ\partial_j^R\circ\wpb(x)
       =v^{-(\alpha_j,\mu-\alpha_j)}\partial_j^L(x).
  \end{equation}
\end{lemma}
\begin{proof}
  Since $\wpb|_{\U^-}=\sigma\circ\bau|_{\U^-}$ and $\sigma\circ\partial_j^R=\partial_j^L\circ\sigma$, we only need to prove
  \begin{equation}
      \ov{\partial_j^L(\ov x)}=v^{-(\alpha_j,\mu-\alpha_j)}\partial_j^L(x),\qquad \forall x\in\U^-_{-\mu}.
  \end{equation}
  The identity holds for $x=1$ and for the generators $F_i$ of $\U^-$. We proceed by induction on the height of $\mu$. For $y\in\U^-_{-\la}$ and $z\in\U^-_{-\nu}$, by \eqref{eq:recursive formula of derivation on ff}, we have
  \begin{align*}
       \overline{\partial_j^L(\ov z\cdot \ov y)}=&v^{-(\alpha_j,\la)}\overline{\partial_j^L(\ov z)\ov y}+\overline{\ov z\partial_j^L(\ov y)}\\
       =&v^{-(\alpha_j,\la)-(\alpha_j,\nu-\alpha_j)}y\partial_j^L(z)+v^{-(\alpha_j,\la-\alpha_j)}\partial_j^L(y)z\\
       =&v^{-(\alpha_j,\la+\nu-\alpha_j)}\big(y\partial_j^L(z)+v^{(\alpha_j,\nu)}\partial_j^L(y)z\big)\\
       =&v^{-(\alpha_j,\la+\nu-\alpha_j)}\partial_j^L(yz).
  \end{align*}
  The proof is completed.
\end{proof}

\begin{proposition}\label{prop:wpb is al-homomorphism}
   The map $\wpb:(\cP_\bullet^-,*_\imath)\rightarrow(\cP_\bullet^-,\cstar)$ is a $\Q$-algebra isomorphism.
\end{proposition}
\begin{proof}
    Since $\aleph_\bullet|_{P_\bullet^-}=\id_{P_\bullet^-}$, by Lemma \ref{lem:Bi is a N-filtered algebra and its graded algebra} and \eqref{eq:twisted product-left multipication}, for $i\in\wI$ and $u\in\sigma(R_{\bullet}^{-,r})_{-\nu}, h\in\cL_\bullet$, we have
    \begin{equation}\label{eq:left multiplication of twisted A}
        F_i*_\imath (uh)=F_iuh+(v_i-v_i^{-1})v^{(\alpha_i,\alpha_i+\theta\nu)}K_iK_{-\theta\alpha_i}'\tTD_{\bw}^{-1}\circ\partial_{\tau i}^L\circ\tTD_{\bw}(u)h.
    \end{equation}
    Applying $\wpb$ to \eqref{eq:left multiplication of twisted A} and using \eqref{eq:comute bau and bau on bR}, \eqref{eq:bau commute partial} and \eqref{eq:closed-target}, we get
    \begin{align*}
     \wpb(  F_i*_\imath (uh))=&F_i\wpb(uh)- (v_i-v_i^{-1})v^{-(\alpha_i,\theta\alpha_i)}K_i'K_{-\theta\alpha_i}\tTD_{\bw}\circ\partial_{\tau i}^R\circ\tTD_{\bw}^{-1}(\wpb(u))\wpb(h)\\
     =&F_i\cstar(\wpb(u)\wpb(h)).
    \end{align*}
  For $h\in\cL_\bullet$ and $x\in\cP_\bullet^-$, it follows from Lemmas \ref{lem:Bi is a N-filtered algebra and its graded algebra}, \ref{lem:Letzter-props} that
  \begin{equation*}
      h\cstar x=hx=\aleph_\bullet\big(\aleph_\bullet^{-1}(h)\od\aleph_\bullet^{-1}(x)\big)=\aleph_\bullet\big(\aleph_\bullet^{-1}(h)\star\aleph_\bullet^{-1}(x)\big)=h*_\imath x.
  \end{equation*}
  
Using \eqref{eq:A-triang-1} and the anti-involution
$\sigma$, one can see
$\cP_\bullet^-=\sigma(R_\bullet^{-,r})\cL_\bullet
=R_\bullet^{-,r}\cL_\bullet$.
Since $\Bi$ is generated by $L_\bullet,t_j^{\pm1},F_j$ $(j\in\wI)$ under $\star$ by Lemma~\ref{lem:character Gamma on Bi and the isomorphism between ihopf and iqg}, $(\cP_\bullet^-,*_\imath)$ is generated over $\Q(v^{1/2})$ by
$\cL_\bullet$ and $F_i$ ($i\in\wI$), the above
identities and the semilinearity of $\wpb$ imply that $\wpb$ is a 
$\Q$-algebra homomorphism. Since $\wpb^2=\id$,
it is an isomorphism.
\end{proof}

The following theorem shows that there exists a natural isomorphism between the iHopf algebra $\Bi$ and $(\cP_\bullet^-,\cstar)$.
\begin{theorem}
\label{thm:comparison}
The following equality of $\Q$-algebra isomorphisms holds:  \begin{equation}\label{eq:decomposition of wpl}
    \wpb\circ\aleph_\bullet=\psi\circ\sigma^\imath\circ\bau^\imath\circ\xi^\imath_\bullet:\Bi\stackrel{\cong}{\longrightarrow} (\cP_\bullet^-,\cstar).
 \end{equation}
\end{theorem}
\begin{proof}
  By Proposition \ref{prop:wpb is al-homomorphism} and \eqref{eq:twisted map is al-hom of Bi-tA}, the composition $\wpb\circ\aleph_\bullet:\Bi\longrightarrow (\cP_\bullet^-,\cstar)$ is a $\Q$-algebra isomorphism. Using \eqref{eq:twisted-linear-map},\eqref{eq:def-wpb},\eqref{eq:formula for xi on generators}, \eqref{eq:bauc} and Lemma \ref{lem:involution-iQG}, we verify the equality on the generators of $\Bi$.
In particular, for $\lambda\in Q_\circ$, we have
  \begin{equation*}
      \wpb\circ\aleph_\bullet(t_\lambda)
 =d_\tau(\lambda)^{-1}\vs_{\lambda,\dm}^{-2}h_{\tau\lambda}
 =\psi\circ\sigma^\imath\circ\bau^\imath\circ\xi_\bullet^\imath(t_\lambda).
  \end{equation*}
\end{proof}
\subsection{Formulas for braid group symmetries on $\Bi$}
\label{subsec:ibraid symmetries on ihopf}

In this subsection, we derive formulas for the braid group symmetries on $\Bi$. Recall from Proposition \ref{prop:Tjblack} that $\tT_i$ restricts to an automorphism of $\tUi$ for $i \in \bI$. We define
\begin{align}
    {}^{\cstar}\tTT_i:=\begin{cases}
        \psi \circ \tT_i \circ \psi^{-1}, & i \in \bI, \\
        \psi \circ \tTT_i \circ \psi^{-1}, & i \in \wI,
    \end{cases} \qquad
    {}^\star\tTT_i:=\begin{cases}
        (\xi_\bullet^\imath)^{-1} \circ \tT_i \circ \xi_\bullet^\imath, & i \in \bI, \\
        (\xi_\bullet^\imath)^{-1} \circ \tTT_i \circ \xi_\bullet^\imath, & i \in \wI,
    \end{cases}
    \label{eq:RBS on A and B}
\end{align}
which are automorphisms of $(\cP_\bullet^-,\cstar)$ and $\Bi$ respectively. By Lemma \ref{lem:Letzter-props}~(3) it is clear that ${}^{\cstar}\tTT_i=\tT_i$ for $i \in \bI$. By Theorem~\ref{thm:semidirect braid group action}, the automorphisms
in \eqref{eq:RBS on A and B} give rise to actions of
$\mathrm{Br}(W_\bullet)\rtimes\mathrm{Br}(W^\circ)$ on
$(\cP_\bullet^-,\cstar)$ and $\Bi$, respectively.

\begin{lemma}
  \label{lem:wpbl commute ibraid}
  For $i\in\I$, we have
  \begin{equation}\label{eq:wpbl commute ibraid}
      \wpb\circ\aleph_\bullet\circ {{}^\star\tTT_i}={{}^{\cstar}\tTT_i^{-1}}\circ \wpb\circ\aleph_\bullet,\qquad\wpb\circ\aleph_\bullet\circ{{}^\star\tTT_i^{-1}}={\ {}^{\cstar}\tTT_i}\circ\wpb\circ\aleph_\bullet.
  \end{equation}
\end{lemma}

\begin{proof}
It follows from Proposition \ref{prop:Tjblack} and Lemma \ref{lem:bauc-braid} that  $\bau^\imath \circ \tT_i=\tT_i \circ \bau^\imath$ if $i \in \bI$ and $\bau^\imath \circ \tTT_i=\tTT_i \circ \bau^\imath$ if $i \in \wI$. Moreover, $\psi \circ \sigma^\imath=\sigma \circ \psi$ by Proposition \ref{prop:sigma of (A,*)}. Recall that $\sigma^\imath \circ \tTT_i \circ \sigma^\imath=\tTT_i^{-1}$ for $i \in \wI$ and $\sigma \circ \tT_i \circ \sigma=\tT_i^{-1}$ for $i \in \I$. Using \eqref{eq:decomposition of wpl} we have
\begin{align*}
    \wpb\circ\aleph_\bullet\circ{{}^\star\tTT_i}
    &=\psi\circ\sigma^\imath\circ\bau^\imath\circ\xi_\bullet^\imath\circ{{}^\star\tTT_i}
    =\psi\circ\sigma^\imath\circ\bau^\imath\circ\tT_{i}\circ\xi_\bullet^\imath \\
    &=\psi\circ\sigma^\imath\circ\tT_{i}\circ\bau^\imath\circ\xi_\bullet^\imath
    =\sigma \circ \psi \circ \tT_{i}\circ \bau^\imath\circ\xi_\bullet^\imath \\
    &=\sigma \circ \tT_i \circ \psi \circ \bau^\imath \circ \xi_\bullet^\imath
    = \tT_i^{-1} \circ \sigma \circ \psi \circ \bau^\imath \circ \xi_\bullet^\imath \\
    &={{}^{\cstar}\tTT_i^{-1}}\circ \wpb\circ\aleph_\bullet, \quad \text{ if } i \in \bI; \\
    \wpb\circ\aleph_\bullet\circ{{}^\star\tTT_i}
    &=\psi\circ\sigma^\imath\circ\bau^\imath\circ\xi_\bullet^\imath\circ{{}^\star\tTT_i}
    =\psi\circ\sigma^\imath\circ\bau^\imath\circ\tTT_{i}\circ\xi_\bullet^\imath \\
    &=\psi\circ\sigma^\imath\circ\tTT_{i}\circ\bau^\imath\circ\xi_\bullet^\imath
    =\psi\circ\tTT_{i}^{-1}\circ\sigma^\imath\circ\bau^\imath\circ\xi_\bullet^\imath \\
    &={{}^{\cstar}\tTT_i^{-1}}\circ \wpb\circ\aleph_\bullet, \quad \text{ if }i \in \wI.
\end{align*}
The proof is completed.
\end{proof}

\begin{lemma}
    \label{lem:RBS of ihopf for bI}
    For $i \in \bI$, we have
    \begin{align*}
        {}^\star\tTT_i(ut_\lambda)=\tT_i(u) K_{s_i \tau \lambda-\tau \lambda} K'_{s_i\lambda-\lambda} t_\lambda, \quad  \forall \lambda \in Q_\circ, u \in P_\bullet^- \cap \tU_{-\nu}.
    \end{align*}
\end{lemma}

\begin{proof}
    Since $\wpb \circ \tT_i=\tT_i^{-1} \circ \wpb$,  Lemma \ref{lem:wpbl commute ibraid} yields that 
    \[ {}^\star\tTT_i=(\wpb \circ \aleph_\bullet)^{-1} \circ {{}^{\cstar}\tTT_i^{-1}} \circ \wpb \circ \aleph_\bullet=\aleph_\bullet^{-1} \circ \tT_i \circ \aleph_\bullet.  \]
    Note that $\tT_i(P_\bullet^-) = P_\bullet^-$ and $p_\circ s_i \nu=p_\circ \nu$. Thus
    \[ {}^\star\tTT_i(ut_\lambda)= \aleph_\bullet^{-1} \left( d_\tau(\lambda) v^{-(\tau \lambda,p_\circ \nu)} \tT_i(u) K_{s_i \tau \lambda-\tau \lambda} K'_{s_i\lambda-\lambda} h_\lambda \right)=\tT_i(u) K_{s_i \tau \lambda-\tau \lambda} K'_{s_i\lambda-\lambda} t_\lambda, \]
    which is the desired result.
\end{proof}

For $i\in\wI$, recall the quantum group $\tU_{\bullet,i}$. Set
\begin{equation}\label{eq:def of Ri and Rbi}
R_i=\mathbf U_{\bullet,i}^-\cap
\widetilde T_{w_\bullet}(\mathbf U_{\bullet,i}^-),
\qquad R_{\bullet,i}^{-,r}=\mathbf U^-\cap
\widetilde T_{w_{\bullet,i}}(\mathbf U^-).
\end{equation}
By \eqref{eq:multiplication formula}, \eqref{eq:A-triang-1} and \eqref{eq:def of Ri and Rbi}, using $\sigma$, the multiplication of $\tU$ gives isomorphisms of vector spaces
\begin{align}\label{eq:dec-cA-1}
    \cP_\bullet^- \cong \cL_\bullet \otimes \sigma(R_i) \otimes R^{-,r}_{\bullet,i},\qquad \cP_\bullet^- \cong \cL_\bullet \otimes R_i \otimes \sigma(R^{-,r}_{\bullet,i}).
\end{align}

\begin{theorem}[Dual version of {\cite[Theorem 6.8]{LZ26}}]\label{thm:global}
For $i \in \wI$, $h\in\cL_\bullet$,
$u\in(\sigma(R_i))_{-\mu}$, and
$x\in(R_{\bullet,i}^{-,r})_{-\nu}$, one has
\begin{equation}\label{eq:global}
{{}^{\cstar}\tTT_i^{-1}}(hux)=\vs_{\mu,\dm}v^{(\mu,\mu+\theta\mu+2\nu)/2}
 \scrtT_{\br_i}^{-1}(h)\cdot\tTD_{\br_i}^{-1}(x)\cdot\tTD_{\bw}^2\bigl(\tau_{\bullet,i}\tau(u)\bigr)
 \mathbb H_{\tau_{\bullet,i}\tau\mu}^{-1}.
\end{equation}
\end{theorem}

Recall $\bbcP_{\bullet,0}^-=L_\bullet\otimes\Q(v^{\frac{1}{2}})[t_i^{\pm 1} \mid i \in \I_\circ]$ in Lemma~\ref{lem:Bi is a N-filtered algebra and its graded algebra}.
We define
\begin{equation}\label{eq:twisted T on Bi}
\scrtT^L_{\br_i}=\aleph_\bullet^{-1}\circ\scrtT_{\br_i}\circ\aleph_\bullet|_{\bbcP_{\bullet,0}^-}.
\end{equation}
Note that $\scrtT^L_{\br_i}(x)=\tau_{\bullet,i}\circ\tau(x)$ for $x\in L_\bullet$. 

Since $\aleph_\bullet:(\bbBb,\od)\longrightarrow\cP_\bullet^-$ is an algebra isomorphism, by \eqref{eq:dec-cA-1}, 
the multiplication of $(\bbBb,\od)$ gives a linear isomorphism
\begin{align}\label{eq:dec-bbBb-1}
    \bbBb \cong \bbcP_{\bullet,0}^- \otimes R_i \otimes \sigma(R^{-,r}_{\bullet,i}).
\end{align}

\begin{proposition}
    \label{prop:formula of iT on Bi}
    For $i\in\I_\circ$, $h\in \bbcP_{\bullet,0}^-,u\in(R_i)_{-\mu},x\in \sigma( R_{\bullet,i}^{-,r})_{-\nu}$, we have
    \begin{align}
{}^\star\tTT_i(hux)=&v^{(p_\circ\tau_{\bullet,i}\tau\mu,p_\circ\tau_{\bullet,i}\mu)-\frac12(\mu,\mu+\theta\mu+2\nu)}\vs_{\mu,\dm}d_\tau(p_\circ\tau_{\bullet,i}\tau\mu)\notag\\
        &\times\scrtT^L_{\br_i}(h)\od\widetilde T_{\mathbf r_i}(x)
\od\widetilde T_{w_\bullet}^{-2}\bigl(\tau_{\bullet,i}\tau(u)\bigr)\od
K_{p_\circ\tau_{\bullet,i}\mu+\theta\circ\tau_{\bullet,i}\tau\mu}K'_{-p_\bullet\tau_{\bullet,i}\tau\mu}t_{-p_\circ\tau_{\bullet,i}\tau\mu}.\label{eq:formula of iT on Bi}
    \end{align}
\end{proposition}
\begin{proof}
By \eqref{eq:rawsource} and \eqref{eq:topproduct}, we have $hux=h\od u\od x$.
Set
    \begin{equation*}
        H=\aleph_\bullet(h),\quad u'=\wpb(u)\in\sigma(R_i),\quad x'=\wpb(x)\in R_{\bullet,i}^{-,r}.
    \end{equation*}
Thus, $\wpb(H)u'x'=\wpb(Hux)=\wpb\circ\aleph_\bullet(h\od u\od x)=\wpb\circ\aleph_\bullet(hux)$.

Applying Theorem \ref{thm:global} to $\wpb(H)u'x'$ gives
\begin{equation*}
   {}^{\cstar}\tTT_i^{-1}\bigl(\wpb(H)u'x'\bigr)
=\vs_{\mu,\dm}
v^{\frac12(\mu,\mu+\theta\mu+2\nu)}\widetilde{\mathscr T}_{\mathbf r_i}^{-1}(\wpb(H))
\cdot\widetilde T_{\mathbf r_i}^{-1}(x')\cdot
\widetilde T_{w_\bullet}^{2}(\tau_{\bullet,i}\tau(u'))
\cdot\mathbb H_{\tau_{\bullet,i}\tau\mu}^{-1}.
\end{equation*}
By \eqref{eq:bauc commute with scrtT-br}, $\wpb\widetilde{\mathscr T}_{\mathbf r_i}^{-1}(\wpb(H))=\widetilde{\mathscr T}_{\mathbf r_i}(H)$. Since $x\in\sigma( R_{\bullet,i}^{-,r})_{-\nu}$, one can see $\wpb\circ\tTD_{\mathbf r_i}^{-1}\circ\wpb(x)=\tTD_{\mathbf r_i}(x)$.
Applying $\wpb$ to the above identity and using \eqref{eq:wpbl commute ibraid}, we get
\begin{equation}
\label{eq:aleph-Tihux}
 \aleph_\bullet\bigl({{}^\star\tTT_i}(hux)\bigr)
=\vs_{\mu,\dm}
v^{-\frac12(\mu,\mu+\theta\mu+2\nu)}\widetilde{\mathscr T}_{\mathbf r_i}(H)
\cdot\widetilde T_{\mathbf r_i}(x)
\cdot\widetilde T_{w_\bullet}^{-2}(\tau_{\bullet,i}\tau(u))
\cdot\mathbb H_{\theta\circ\tau_{\bullet,i}\tau\mu}.   
\end{equation}
For $\lambda=\tau_{\bullet,i}\tau\mu$, we have
\begin{align*}
  \aleph_\bullet^{-1}(\vs_{\la,\dm}\mathbb H_{\theta\la})=v^{(p_\circ\la,p_\circ\tau \la)}\vs_{p_\circ\lambda,\dm}d_\tau(p_\circ\lambda)K_{p_\circ\tau\la+\theta\la}K'_{-p_\bullet\lambda}t_{-p_\circ\lambda}.
\end{align*}
Note that $\vs_{p_\circ\lambda,\dm}=\vs_{\la,\dm}=\vs_{\mu,\dm}$. Applying $\aleph_\bullet^{-1}$ to \eqref{eq:aleph-Tihux}
now yields \eqref{eq:formula of iT on Bi}.
\end{proof}

While \eqref{eq:formula of iT on Bi} is expressed in terms
of the product $\od$, the following theorem provides
a formula for ${}^\star\tTT_i$ in terms of the ordinary product. 
\begin{theorem}
     \label{cor:formula of iT on Bi}
   For $i\in\wI$, let $h\in(L_\bullet)_{-\gamma}$, $u\in(R_i)_{-\mu}$, $x\in\sigma(R_{\bullet,i}^{-,r})_{-\nu}$ and $\lambda\in Q_\circ$. Set $\mu'=\tau_{\bullet,i}\tau\mu$. Then we have
    \begin{align*}
        {}^\star\tTT_i(t_\la hux)={}&v^{(p_\circ\br_i(\tau\la+\mu),p_\circ\bfr_i\nu)
-\frac12(\mu,\mu+\theta\mu+2\nu)+(\la-\tau\la,\gamma+\mu+\nu)}
\vs_{\mu+\la-\br_i\la,\dm}
\frac{d_\tau(\la)d_\tau(p_\circ\mu')}
     {d_\tau(p_\circ\br_i\la)}\\
&\times\tau_{\bullet,i}\tau(h)\,\tTD_{\br_i}(x)\,
\tTD_{w_\bullet}^{-2}\bigl(\tau_{\bullet,i}\tau(u)\bigr)
K_{p_\bullet\br_i(\tau\la+\mu)}K'_{p_\bullet(\br_i\la-\mu')}t_{p_\circ(\br_i\la-\mu')}.
    \end{align*}
\end{theorem}
\begin{proof}
    Since $\mu\in Q_{\bullet,i}$, we have 
    \begin{equation*}
        \theta\mu'=\br_i\mu,\qquad p_\circ\br_i\mu=-\tau p_\circ\mu',\qquad p_\circ\tau_{\bullet,i}\mu=-p_\circ\br_i\mu.
    \end{equation*}
    Since $\wt\Big(\widetilde{T}_{\mathbf r_i}(x)
\widetilde T_{w_\bullet}^{-2}\bigl(\tau_{\bullet,i}\tau(u)\bigr)\Big)=-\br_i\nu-\mu'$, using Proposition~\ref{prop:formula of iT on Bi} and \eqref{eq:topproduct}, we obtain
    \begin{align*}
{}^\star\tTT_i(hux)=&v^{(p_\circ\tau_{\bullet,i}\tau\mu,p_\circ\tau_{\bullet,i}\mu)-\frac12(\mu,\mu+\theta\mu+2\nu)}\vs_{\mu,\dm}d_\tau(p_\circ\tau_{\bullet,i}\tau\mu)\\
        &\times\scrtT^L_{\br_i}(h)\cdot\Big(\widetilde T_{\mathbf r_i}(x)
\widetilde T_{w_\bullet}^{-2}\bigl(\tau_{\bullet,i}\tau(u)\bigr)\od
K_{p_\circ\tau_{\bullet,i}\mu+\theta\circ\tau_{\bullet,i}\tau\mu}K'_{-p_\bullet\tau_{\bullet,i}\tau\mu}t_{-p_\circ\tau_{\bullet,i}\tau\mu}\Big)\\
=&v^{(p_\circ\mu',\tau p_\circ\mu')-\frac12(\mu,\mu+\theta\mu+2\nu)-(p_\circ\br_i\nu+p_\circ\mu', \tau p_\circ\mu')}\vs_{\mu,\dm}d_\tau(p_\circ\mu')\\
        &\times\tau_{\bullet,i}\tau(h)\,\widetilde T_{\mathbf r_i}(x)\widetilde T_{w_\bullet}^{-2}\bigl(\tau_{\bullet,i}\tau(u)\bigr)
K_{p_\bullet \br_i\mu}K'_{-p_\bullet\mu'}t_{-p_\circ\mu'}\\
=&v^{(p_\circ\br_i\nu,p_\circ\br_i\mu)-\frac12(\mu,\mu+\theta\mu+2\nu)}\vs_{\mu,\dm}d_\tau(p_\circ\mu')\\
        &\times\tau_{\bullet,i}\tau(h)\,\widetilde T_{\mathbf r_i}(x)\widetilde T_{w_\bullet}^{-2}\bigl(\tau_{\bullet,i}\tau(u)\bigr)
K_{p_\bullet \br_i\mu}K'_{-p_\bullet\mu'}t_{-p_\circ\mu'}.
    \end{align*}
For $\la\in Q_\circ$, we have 
\begin{align*}
   {}^\star\tTT_i(t_\la)=& \scrtT^L_{\br_i}(t_\la)=\aleph_\bullet^{-1}\circ\scrtT_{\br_i}\big(d_\tau(\la)h_\la\big)=d_\tau(\la)\cdot\aleph_\bullet^{-1}\big(\vs_{\la-\br_i\la,\dm}K_{\br_i\tau \la}K'_{\br_i\la}\big)\\
   =&\vs_{\la-\br_i\la,\dm}\frac{d_\tau(\la)}{d_\tau(p_\circ\br_i\la)}K_{p_\bullet\br_i\tau \la}K'_{p_\bullet\br_i\la}t_{p_\circ\br_i\la}.
\end{align*}
It follows from \eqref{eq:topproduct} and \eqref{eq:rawsource} that $t_\la hux=t_\la\od (hux)=t_\la\star (hux)$. So 
\begin{align*}
   {}^\star\tTT_i(t_\la hux)=& {{}^\star\tTT_i}(t_\la)\star{{}^\star\tTT_i}(hux)={{}^\star\tTT_i}(t_\la)\od{{}^\star\tTT_i}(hux)\\
   =&v^{(p_\circ\br_i\nu,p_\circ\br_i\mu)-\frac12(\mu,\mu+\theta\mu+2\nu)}\vs_{\mu+\la-\br_i\la,\dm}\frac{d_\tau(\la)d_\tau(p_\circ\mu')}{d_\tau(p_\circ\br_i\la)}\\
   &\times(K_{p_\bullet\br_i\tau \la}K'_{p_\bullet\br_i\la}t_{p_\circ\br_i\la})\od\big(\tau_{\bullet,i}\tau(h)\,\widetilde T_{\mathbf r_i}(x)\widetilde T_{w_\bullet}^{-2}\bigl(\tau_{\bullet,i}\tau(u)\bigr)
K_{p_\bullet \br_i\mu}K'_{-p_\bullet\mu'}t_{-p_\circ\mu'}\big)
\end{align*}
Note that $\wt\big(\tau_{\bullet,i}\tau(h)\,\widetilde T_{\mathbf r_i}(x)\widetilde T_{w_\bullet}^{-2}\bigl(\tau_{\bullet,i}\tau(u)\bigr)\big)=-(\br_i\gamma+\br_i\nu+\mu')$. Using \eqref{eq:topproduct}, we obtain 
\begin{align*}
   {}^\star\tTT_i(t_\la hux)=&v^{(p_\circ\br_i\nu,p_\circ\br_i\mu)-\frac12(\mu,\mu+\theta\mu+2\nu)-(p_\circ\br_i\la,\tau p_\circ\mu')+\omega_\bullet^\tau(p_\circ\br_i\la,\br_i\gamma+\br_i\nu+\mu')-(p_\bullet\br_i(\tau\la-\la),\br_i\gamma+\br_i\nu+\mu')}\\
   \times\vs_{\mu+\la-\br_i\la,\dm}&\frac{d_\tau(\la)d_\tau(p_\circ\mu')}{d_\tau(p_\circ\br_i\la)}\tau_{\bullet,i}\tau(h)\,\widetilde T_{\mathbf r_i}(x)\widetilde T_{w_\bullet}^{-2}\bigl(\tau_{\bullet,i}\tau(u)\bigr)
K_{p_\bullet \br_i(\mu+\tau \la)}K'_{p_\bullet(\br_i\la-\mu')}t_{p_\circ(\br_i\la-\mu')}.\\
\end{align*}
Since $\theta(\la-\tau\la)=\la-\tau\la$ and $p_\circ\br_i\gamma=0$, we have
\begin{align*}
 -&(p_\circ\br_i\la,\tau p_\circ\mu')+\omega_\bullet^\tau(p_\circ\br_i\la,\br_i\gamma+\br_i\nu+\mu')-(p_\bullet\br_i(\tau\la-\la),\br_i\gamma+\br_i\nu+\mu')\\
 =&-(p_\circ\br_i\la,\tau p_\circ\mu')+(\br_i(\la-\tau\la),\br_i\gamma+\br_i\nu+\mu')+\big(\tau p_\circ\br_i\la,p_\circ(\br_i\gamma+\br_i\nu+\mu')\big)\\
 =&(\br_i(\la-\tau\la),\br_i\gamma+\br_i\nu+\mu')+(\tau p_\circ\br_i\la,p_\circ\br_i\nu)\\
 =&(\la-\tau\la,\gamma+\nu+\theta\mu)+(\tau p_\circ\br_i\la,p_\circ\br_i\nu)\\
 =&(\la-\tau\la,\gamma+\nu+\mu)+(\tau p_\circ\br_i\la,p_\circ\br_i\nu).
\end{align*}
So
\begin{align*}
 {}{}^\star\tTT_i(t_\la hux)={}&v^{(p_\circ\br_i(\tau\la+\mu),p_\circ\mathbf r_i\nu)
-\frac12(\mu,\mu+\theta\mu+2\nu)+(\la-\tau\la,\gamma+\mu+\nu)}
\vs_{\mu+\la-\br_i\la,\dm}
\frac{d_\tau(\la)d_\tau(p_\circ\mu')}
     {d_\tau(p_\circ\br_i\la)}\\
&\times\tau_{\bullet,i}\tau(h)\,\tTD_{\br_i}(x)\,
\tTD_{\bw}^{-2}\bigl(\tau_{\bullet,i}\tau(u)\bigr)
K_{p_\bullet\br_i(\tau\la+\mu)}K'_{p_\bullet(\br_i\la-\mu')}t_{p_\circ(\br_i\la-\mu')}.   
\end{align*}
\end{proof}

\subsection{An anti-involution on $\Bi$}
We define 
\begin{equation}\label{eq:def of anti on Bi}
    \sigma^\star:=(\xi_\bullet^\imath)^{-1}\circ\sigma^\imath\circ\xi_\bullet^\imath:\Bi\rightarrow\Bi.
\end{equation}
Note that $\sigma^\star$ is an anti-involution of $\Bi$. Since $d_\tau(\lambda)=d_\tau(\tau\lambda)$, for $i\in\I,j\in\bI,\lambda\in Q_\circ$, one can see
\begin{align*}
    \sigma^\star(F_i)=F_i,\quad \sigma^\star(E_j)=E_j,\quad\sigma^\star(K_j)=K_j',\quad\sigma^\star(t_\lambda)=t_{\tau\lambda}.
\end{align*}
\begin{proposition}\label{prop:formula of sigma on Bi}
    For $u\in P_\bullet^-,\wt(u)=-\nu$ and $\la\in Q_\circ$, we have
    \begin{equation}\label{eq:formula of sigma on Bi}
       \sigma^\star(ut_\lambda)=v^{(\tau\lambda-\lambda,p_\bullet \nu)}\sigma(u)t_{\tau \lambda}.
    \end{equation}
\end{proposition}

\begin{proof}
Note that 
\begin{equation*}
    \sigma\circ\psi=\psi\circ\sigma^\imath,\qquad \bau^\imath\circ\sigma^\imath=\sigma^\imath\circ\bau^\imath
\end{equation*}
It follows from \eqref{eq:decomposition of wpl} that 
\begin{align*}
\wpb\circ\aleph_\bullet\circ\sigma^\star=&\psi\circ\sigma^\imath\circ\bau^\imath\circ\sigma^\imath\circ\xi_\bullet^\imath=\psi\circ\bau^\imath\circ\xi_\bullet^\imath=\sigma\circ\wpb\circ\aleph_\bullet.
\end{align*}
Note that 
\begin{equation*}
    \wpb=\sigma\circ\bau^c|_{\cP_\bullet^-},\qquad \sigma\circ\wpb=\wpb\circ\sigma.
\end{equation*}
It follows that
\begin{equation*}
    \sigma^\star=\aleph_\bullet^{-1}\circ\sigma\circ\aleph_\bullet.
\end{equation*}
Thus $\sigma^\star$ is also an anti-involution
of $(\bbBb,\od)$.
As $\sigma(P_\bullet^-)=P_\bullet^-$ and
$\aleph_\bullet|_{P_\bullet^-}=\id$, the same identity gives
$\sigma^\star|_{P_\bullet^-}=\sigma|_{P_\bullet^-}$.
Applying the formula for $\aleph_\bullet$
in \eqref{eq:twisted-linear-map} yields
\begin{equation*}
   \sigma^\star(ut_\lambda)=v^{(\tau\lambda-\lambda,p_\bullet \nu)}\sigma(u)t_{\tau \lambda}.
\end{equation*}
\end{proof}

\section{Braid group symmetries on dual PBW bases}
\label{sec:rbs permute PBW}

In this section, for a Cartan matrix $C$ of finite type and a fixed vertex
$i\in\wI$, we choose two dual PBW bases of $\Bi$ and show that the composite
${}^\star\tTT_{w_\bullet}\circ{}^\star\tTT_i$ sends one of these bases to the other.

\subsection{Two recursive formulas}
\label{subsec:resursive formulas of W}
In preparation for Proposition \ref{prop:T_bw TT_i on W},
we establish two recursive formulas in this subsection.
 Recall the $\mathrm i$Hopf construction $(\tB \otimes \tB)^\imath$ in \cite{CLPRW}, whose multiplication $*_{(\tB \otimes \tB)^\imath}$ is given by
\[ (a \otimes b) *_{(\tB \otimes \tB)^\imath} (c \otimes d):= \sum  \varphi_B( d_{(2)}, a_{(1)}) \varphi_B(c_{(2)},b_{(1)} ) a_{(2)}c_{(1)} \otimes b_{(2)}d_{(1)}, \quad \forall a,b,c,d \in \tB. \]
For any $a,b \in \tB$ we have
\begin{align}
\label{eq:tensor by star in diagonal type}
\begin{split}
    a \otimes b=& \sum \varphi_B(b_{(2)},S_B^{-1}(a_{(1)})) (a_{(2)} \otimes 1) *_{(\tB \otimes \tB)^\imath} (1 \otimes b_{(1)})\\
    =& \sum \varphi_B(S_B^{-1}(a_{(2)}),b_{(1)}) (1 \otimes b_{(2)}) *_{(\tB \otimes \tB)^\imath} (a_{(1)} \otimes 1); 
\end{split}
\end{align}
see \cite[Proposition 2.8]{CLPRW}.
There is a Hopf algebra isomorphism $\tPhi: \tU \rightarrow (\tB \otimes \tB)^\imath$ such that
\[ \tPhi(E_i) =\vartheta_i \otimes 1, \quad \tPhi(F_i) =1 \otimes \vartheta_i, \quad \tPhi(K_i) =t_i \otimes 1, \quad \tPhi(K'_i) =1 \otimes t_i, \quad \forall i \in \I. \]
Recall the algebra embeddings $(\cdot)^\pm:\tB \rightarrow \tU$ given by \eqref{eq:positive and negative embedding of Borel in tU}. It is clear that for any $a \in \tB$,
\begin{gather*}
    \Delta(a^+)=\sum (a_{(1)})^+ \otimes (a_{(2)})^+, \quad \Delta(a^-)=\sum (a_{(2)})^- \otimes (a_{(1)})^-.
\end{gather*}
Then by \eqref{eq:tensor by star in diagonal type}, for any $a,b \in \tB$,
\begin{align}
    \tPhi^{-1}(a \otimes b)=& \sum \varphi_B(b_{(2)},S_B^{-1}(a_{(1)})) \tPhi^{-1}((a_{(2)} \otimes 1) *_{(\tB \otimes \tB)^\imath} (1 \otimes b_{(1)})) \notag \\
    =& \sum \varphi_B(b_{(2)},S_B^{-1}(a_{(1)})) (a_{(2)})^+ (b_{(1)})^-, \label{eq:inverse of tPhi in positive-negative} \\
    \tPhi^{-1}(a \otimes b)=& \sum \varphi_B(S_B^{-1}(a_{(2)}),b_{(1)}) \tPhi^{-1} ((1 \otimes b_{(2)})  *_{(\tB \otimes \tB)^\imath} (a_{(1)} \otimes 1) ) \notag  \\
    =& \sum \varphi_B(S_B^{-1}(a_{(2)}),b_{(1)}) (b_{(2)})^- (a_{(1)})^+ . \label{eq:inverse of tPhi in negative-positive}
\end{align}

Now we define a $\Q(v^{\frac{1}{2}})$-bilinear map $\mathfrak{D} : \U^+ \times \U^- \rightarrow \tU$ as follows.  For any $x \in \U^+$ and $y \in \U^-$, there exist unique $a,b \in \ff$ such that $a^+=x,b^-=y$. Define
\begin{align}
    \mathfrak{D}(x,y):= \tPhi^{-1}(a \otimes b).
    \label{eq:definition of W}
\end{align}

\begin{lemma}
    \label{lem:two recursive formulas of W}
    Fix $i \in \I$. Then for any $x \in \U^+_\mu$ and $y \in \U^-_{-\nu}$, we have
    \begin{align}
        \mathfrak{D}(E_i x,y)=& E_i \mathfrak{D}(x,y) - v^{(\alpha_i,\alpha_i-\nu)} (v_i-v_i^{-1}) K'_i \mathfrak{D}(x,\partial^L_i(y)),\label{eq:positive recursive formula of W} \\
        \mathfrak{D}(x,F_i y)=& F_i \mathfrak{D}(x,y)-v^{(\alpha_i,\alpha_i-\mu)}(v_i-v_i^{-1})K_i \mathfrak{D}(\partial^L_i(x),y). \label{eq:negative recursive formula of W}
    \end{align}
\end{lemma}

\begin{proof} 
Let $a\in\ff_\mu$ and $b\in\ff_\nu$ be such that
$a^+=x$ and $b^-=y$. For simplicity, we write $*$
for the multiplication of $(\tB\otimes\tB)^\imath$.
By the definition of $*$ and
\eqref{eq:left skew derivation on ff by comultiplication},
we have
\begin{align*}
(\vartheta_i\otimes1)*(a\otimes b)
=&\sum\varphi_B(b_{(2)},t_i)
    \vartheta_i a\otimes b_{(1)}+\sum\varphi_B(b_{(2)},\vartheta_i)
    a\otimes b_{(1)}\\
=&\vartheta_i a\otimes b
  +(v_i-v_i^{-1})a\otimes\partial_i^L(b)t_i.
\end{align*}
On the other hand,
\begin{align*}
(1\otimes t_i)*(a\otimes\partial_i^L(b))
=&a\otimes t_i\partial_i^L(b)
=v^{(\alpha_i,\nu-\alpha_i)}
   a\otimes\partial_i^L(b)t_i.
\end{align*}
It follows that
\begin{align*}
\vartheta_i a\otimes b
=&(\vartheta_i\otimes1)*(a\otimes b)-v^{(\alpha_i,\alpha_i-\nu)}(v_i-v_i^{-1})
 (1\otimes t_i)*(a\otimes\partial_i^L(b)).
\end{align*}
Applying the algebra isomorphism $\tPhi^{-1}$ yields
\eqref{eq:positive recursive formula of W}.

The other identity follows similarly.
\end{proof}

\subsection{A braid transformation formula}
\label{subsec:a key proposition}

Let $\Lambda_\bullet=\{ (\lambda,\lambda') \in Q \oplus Q \mid \lambda-\tau \lambda' \in Q_\bullet\}$ be a sublattice of $Q \oplus Q$. For any $(\lambda, \lambda') \in \Lambda_\bullet$, set
\begin{align}
    \label{eq:definition of bfK}
    \bbK_{\lambda,\lambda'}:=& d_\tau(p_\circ \lambda')^{-1} \vs_{p_\circ \lambda',\diamond}^{-1} K_{p_\bullet \lambda} K'_{p_\bullet \lambda'} t_{p_\circ \lambda'} \in \Bi.
\end{align}
Then $L_\bullet^0 \otimes \Q(v^{\frac{1}{2}})[t_i^{\pm 1} \mid i \in \wI]$ is spanned by $\{ \bbK_{\lambda,\lambda'} \mid (\lambda,\lambda')\in \Lambda_\bullet \}$.  By \eqref{eq:d-tau-la} and \eqref{eq:topproduct}, we have
\begin{align}
    \bbK_{\lambda_1,\lambda_1'} \star \bbK_{\lambda_2,\lambda_2'}=\bbK_{\lambda_1+\lambda_2,\lambda_1'+\lambda_2'}.
    \label{eq:star of bfK}
\end{align}
Denote by $\calT_\star$ the subalgebra $(L_\bullet^0 \otimes \Q(v^{\frac{1}{2}})[t_i^{\pm 1} \mid i \in \wI],\star)$ of $\Bi$. Recall the $\diamond$-action of $\calT_\star$ on $\Bi$ of \cite[(6.21)]{LWZ26}: for any $(\lambda, \lambda') \in \Lambda_\bullet, \mu \in Q_\circ$ and $x \in P_\bullet^- \cap \tU_{-\nu} \subseteq \Bi$,
\begin{align}
    \bbK_{\lambda,\lambda'} \diamond (xt_\mu):=&v^{\frac{1}{2}(\lambda-\lambda',\nu)} \bbK_{\lambda,\lambda'} \star (xt_\mu).
    \label{eq:definition of biamond acion}
\end{align}
One can verify that for any $(\lambda, \lambda') \in \Lambda_\bullet$ and $\mu,\mu'\in Q_\bullet, x \in P_\bullet^- \cap  \tU_{-\nu}, x' \in P_\bullet^- \cap  \tU_{-\nu'}$,
\begin{align}
    (x'K_\mu K'_{\mu'}) \left( \bbK_{\lambda,\lambda'} \diamond x \right)
    = v^{\frac{1}{2}((\lambda+\mu-\lambda'-\mu',\nu')-(\mu-\mu',\nu))-(p_\circ \lambda,p_\circ \nu')}\bbK_{\lambda+\mu,\lambda'+\mu'} \diamond (x'x).
    \label{eq:a formula of diamond action}
\end{align}
Lemma \ref{lem:RBS of ihopf for bI} and Theorem \ref{cor:formula of iT on Bi} imply the following lemma.

\begin{lemma}
    \label{lem: applied formula of RBS on ihopf}
    For $(\lambda, \lambda') \in \Lambda_\bullet$, we have the following.
    
    (1) For $i \in \bI $ and $y \in \Bi$,
    \begin{align}
        \label{eq: applied formula of black RBS on ihopf}
        {}^\star\tTT_i(\bbK_{\lambda,\lambda'} \diamond y)=\bbK_{s_i\lambda,s_i \lambda'} \diamond {{}^\star\tTT_i}(y).
    \end{align}

    (2) For $i \in \wI$ and $a \in P_\bullet^-$,
    \begin{align}
        & {}^\star\tTT_i(\bbK_{\lambda,\lambda'} \diamond a)=\bbK_{\bfr_i \lambda,\bfr_i\lambda'} \diamond {{}^\star\tTT_i}(a). 
    \end{align}
    More explicitly, if $a=hux$ for some $h \in (L_\bullet)_{-\gamma}, u \in (R_i)_{-\mu}$ and $x\in \sigma(R_{\bullet,i}^{-,r})_{-\nu}$, then
    \begin{align}
        &{}^\star\tTT_i(\bbK_{\lambda,\lambda'} \diamond a) =v^{\frac{1}{2}(\theta\mu-\mu,\nu)+(\mu,\gamma)} \bbK_{\br_i (\la+\mu),\bfr_i \lambda'-\tau_{\bullet,i}\tau \mu} \diamond \left( \tau_{\bullet,i} \tau(h) \tT_{\br_i}(x) \tT_{w_\bullet}^{-2}\tau_{\bullet,i}\tau(u) \right). \label{eq: applied formula of white RBS on ihopf}
    \end{align}
\end{lemma}

\begin{proof}
    (1) By linearity, it suffices to consider $y=at_\mu$ with
    $\mu\in Q_\circ$ and $a\in P_\bullet^-\cap\tU_{-\gamma}$.
    By Lemma~\ref{lem:RBS of ihopf for bI} and $p_\circ s_i=p_\circ$,
    we have
    \begin{align*}
        {}^\star\tTT_i(\bbK_{\lambda,\lambda'})&=\bbK_{s_i\lambda,s_i\lambda'},\qquad {}^\star\tTT_i(y)=a't_\mu,
         \text{ where }a'=\tT_i(a)K_{s_i\tau\mu-\tau\mu}K'_{s_i\mu-\mu}
        \in P_\bullet^-\cap\tU_{-s_i\gamma}.
    \end{align*}
    It follows from Lemma~\ref{lem:Bi is a N-filtered algebra and its graded algebra}
    and \eqref{eq:topproduct} that
    \[
        \bbK_{\lambda,\lambda'}\star y
        =v^{(p_\circ\lambda',\tau\mu)}\bbK_{\lambda,\lambda'}y.
    \]
    Since $p_\circ s_i\lambda'=p_\circ\lambda'$, the same scalar occurs
    for $\bbK_{s_i\lambda,s_i\lambda'}$ and ${}^\star\tTT_i(y)$.
    As ${}^\star\tTT_i$ is an algebra automorphism of $\Bi$, we obtain
    \[
        {}^\star\tTT_i(\bbK_{\lambda,\lambda'}y)
        =\bbK_{s_i\lambda,s_i\lambda'}{}^\star\tTT_i(y).
    \]
    Therefore, by \eqref{eq:definition of biamond acion},
    \begin{align*}
        {}^\star\tTT_i(\bbK_{\lambda,\lambda'}\diamond y)
        &=v^{\frac12(\lambda-\lambda',\gamma)+(p_\circ\lambda',\tau\mu)}
          \bbK_{s_i\lambda,s_i\lambda'}{}^\star\tTT_i(y)=\bbK_{s_i\lambda,s_i\lambda'}\diamond{}^\star\tTT_i(y),
    \end{align*}
    where we use $(\lambda-\lambda',\gamma)=(s_i\lambda-s_i\lambda',s_i\gamma)$.
   
    (2) Since $\mu \in Q_{\bullet,i}$, we have
    \[ \br_i\mu+\tau \tau_{\bullet,i} \tau \mu= \br_i\mu+ \tau_{\bullet,i} \mu
    =w_{\bullet,i}(w_{\bullet} \mu -\mu) \in Q_\bullet. \]
    Hence $(\br_i\mu,-\tau_{\bullet,i}\tau\mu)\in\Lambda_\bullet$. Moreover, we have $\vs_{\mu,\dm} \vs_{-p_\circ\tau _{\bullet,i} \tau \mu,\dm}=1$
    since $\vs_{i,\diamond}=\vs_{\tau i,\diamond}$ and $\vs_{j,\diamond}=1$ if $j \in \bI$.
    Therefore by \eqref{eq:dtauproperty} one gets
    \begin{align*}
         \vs_{\mu,\dm} d_\tau(p_\circ \tau _{\bullet,i} \tau \mu) K_{p_\bullet\br_i\mu} K'_{-p_\bullet\tau _{\bullet,i} \tau \mu} t_{-p_\circ\tau _{\bullet,i} \tau \mu}  
        = v^{-(p_\circ\mu,p_\circ \tau \mu)}\bbK_{\br_i \mu,-\tau_{\bullet,i}\tau \mu}.
    \end{align*}
    Then Theorem \ref{cor:formula of iT on Bi} provides that
    \begin{align*}
        {}^\star\tTT_i(hux)
        =& v^{(p_\circ\br_i\mu,p_\circ\mathbf r_i\nu)-\frac{1}{2}(\mu,\mu+\theta\mu+2\nu)-(p_\circ\mu,p_\circ \tau \mu)} \tau_{\bullet,i}\tau(h) \tTD_{\br_i}(x) \tTD_{\bw}^{-2}\tau_{\bullet,i}\tau(u) \bbK_{\br_i \mu,-\tau_{\bullet,i}\tau \mu}.
    \end{align*}
    As $p_\circ \tau_{\bullet,i}=\tau_{\bullet,i} p_\circ$ on $Q_{\bullet,i}$ and $p_\circ=p_\circ w_\bullet$,
    \eqref{eq:a formula of diamond action} implies that
    \begin{align}
        {}^\star\tTT_i(hux)
        = v^{\frac{1}{2}(\theta\mu-\mu,\nu)+(\mu,\gamma)} \bbK_{\bfr_i\mu,-\tau_{\bullet,i}\tau \mu} \diamond \left( \tau_{\bullet,i} \tau(h) \tT_{\br_i}(x) \tT_{w_\bullet}^{-2}\tau_{\bullet,i}\tau(u) \right). \label{eq:starbfT(hux)}
    \end{align}

    On the other hand, since $\bfr_i=w_{\bullet,i} w_\bullet$ preserves $Q_\bullet$, we have $p_\circ \bfr_i p_\circ=p_\circ \bfr_i$ and $\tau_{\bullet,i}\tau p_\bullet=\bfr_i p_\bullet$. Then ${{}^\star\tTT_i}\left(\bbK_{\lambda,\lambda'}\right)= \bbK_{\bfr_i \lambda,\bfr_i \lambda'}$ thanks to Theorem \ref{cor:formula of iT on Bi}. 
    Note that $\theta(\lambda-\lambda')=\lambda-\lambda'$ since $\lambda-\tau \lambda' \in Q_\bullet$. By substituting \eqref{eq:starbfT(hux)} we have
    \begin{align*}
        {}^\star\tTT_i(\bbK_{\lambda,\lambda'} \diamond (hux))
        =& v^{\frac{1}{2}(\lambda-\lambda',\gamma+\mu+\nu)} {{}^\star\tTT_i}(\bbK_{\lambda,\lambda'}) \star {{}^\star\tTT_i}(hux) \\
        =& \bbK_{\bfr_i \lambda,\bfr_i \lambda'} \diamond {{}^\star\tTT_i}(hux)\\
        =& v^{\frac{1}{2}(\theta\mu-\mu,\nu)+(\mu,\gamma)} \bbK_{\br_i (\la+\mu),\bfr_i \lambda'-\tau_{\bullet,i}\tau \mu} \diamond \left( \tau_{\bullet,i} \tau(h) \tT_{\br_i}(x) \tT_{w_\bullet}^{-2}\tau_{\bullet,i}\tau(u) \right).
    \end{align*}
    The proof is completed.
\end{proof}

For any $u \in \U^-_{-\nu_1}, f \in \U^-_{-\nu_2}$ and $x \in \U^-_{-\nu_3}$, let
\begin{align}
    \label{eq:definition of balance}
    \Bal(u,f,x):=v^{\frac{1}{2}((\nu_1,\nu_2)+(\nu_1,\nu_3)+(\nu_2,\nu_3))} ufx.
\end{align}

There is a well-defined automorphism ${}^\star\tTT_w:={{}^\star\tTT_{i_1}} \cdots {{}^\star\tTT_{i_r}}$ for any reduced expression $w=s_{i_1} \cdots s_{i_r} \in W_\bullet$. Moreover, \eqref{eq:inverse of tPhi in negative-positive} ensures that $\mathfrak{D}(L^+_\bullet,\U^-) \subseteq P_\bullet^- \subseteq \Bi$. So we have the following proposition.

\begin{proposition}
    \label{prop:T_bw TT_i on W}
    Fix $i \in \wI$. For any $p \in (L^+_\bullet)_{\mu}, u\in (R_i)_{-\nu_1}, f \in  (L^-_\bullet)_{-\nu_2}, x \in \sigma(R^{-,r}_{\bullet,i})_{-\nu_3}$ with $\mu,\nu_2 \in Q_\bullet^+, \nu_1 \in Q_{\bullet,i}^+$ and $\nu_3 \in Q^+$, we have
    \begin{align}
        \label{eq:T_bw TT_i on W}
        \begin{split}&{{}^\star\tTT_{w_\bullet}} {{}^\star\tTT_i} (\mathfrak{D}(p,\Bal(u,f,x)))
        \\
        &=\bbK_{-\tau_{\bullet,i}(\nu_1+\nu_2), \tau_{\bullet,i}(\theta\nu_1-\mu)} \diamond \mathfrak{D}\Big(\omega \tau_{\bullet,i}(f), \Bal\big(\tT_{w_{\bullet,i}}(x),\omega \tau_{\bullet,i}(p), \tT_{w_\bullet}^{-1}\tau_{\bullet,i}\tau(u)\big)\Big).
        \end{split}
    \end{align}
\end{proposition}

\begin{proof}
We denote $y=\tT_{w_{\bullet,i}}(x), a=\tT_{w_\bullet}^{-1}\tau_{\bullet,i}\tau(u)$. By \eqref{eq:def of Ri and Rbi} we have $y\in R_{\bullet,i}^{-,r}$ and
$a\in\sigma(R_i)$, since $\tau_{\bullet,i}\tau$ preserves $R_i$.
    The proof is separated into three steps. 

    \underline{\bf{Step 1: $p=f=1$.}} In this case, $\mathfrak{D}(p,\Bal(u,f,x))=v^{\frac{1}{2}(\nu_1,\nu_3)} ux$. Then by Lemma \ref{lem: applied formula of RBS on ihopf}
    \begin{align*}
        {{}^\star\tTT_{w_\bullet}} {{}^\star\tTT_i}(\mathfrak{D}(p,\Bal(u,f,x)))
        =& v^{\frac{1}{2}(\theta \nu_1,\nu_3)} \bbK_{-\tau_{\bullet,i} \nu_1, \theta \tau_{\bullet,i} \nu_1} \diamond \left( \tT_{w_{\bullet
        ,i}}(x) \tT_{w_\bullet}^{-1}\tau_{\bullet,i}\tau(u) \right) \\
        =& \bbK_{-\tau_{\bullet,i} \nu_1,\theta \tau_{\bullet,i} \nu_1} \diamond \mathfrak{D}(1,\Bal(y,1,a)),
    \end{align*}
    since $(w_{\bullet,i}\nu_3,w_\bullet \tau_{\bullet,i} \tau \nu_1)=(\theta \nu_1,\nu_3)$.
    
    \underline{\bf{Step 2: $p=1$ and general $f$.}} We proceed by induction on the height of $\nu_2$. The case $\nu_2=0$ is exactly Step 1. Now fix $f \in (L_\bullet^-)_{-\nu_2}$ and suppose \eqref{eq:T_bw TT_i on W} holds for any suitable $u,x$ if $p=1$. Take any $j \in \bI$. Then
    \begin{align*}
        \Bal(u,F_jf,x)
        =& v^{\frac{1}{2}((\nu_1,\nu_2+\alpha_j)+(\nu_1,\nu_3)+(\nu_2+\alpha_j,\nu_3))} uF_j fx\\
        =& v^{\frac{1}{2}((\nu_1,\nu_2+\alpha_j)+(\nu_1,\nu_3)+(\nu_2+\alpha_j,\nu_3))} \left( \ad_r(F_j)(u)fx+v^{-(\alpha_j,\nu_1)} F_j ufx \right) \\
        =& v^{\frac{1}{2}(\alpha_j,\nu_1-\nu_2)} \Bal(\ad_r(F_j)(u),f,x)
        +v^{\frac{1}{2}(\alpha_j,\nu_3-\nu_1)} F_j \Bal( u,f,x).
    \end{align*}
    By Lemma \ref{lem:Tw-on-b} and \eqref{eq:negapartialbyK} we have
    \begin{align*}
        \tT^{-1}_{w_\bullet}\tau_{\bullet,i}\tau (\ad_r(F_j)(u))
        =& v_j a E_{\tau_{\bullet,i}j} (K'_{\tau_{\bullet,i}j})^{-1} -v^{-(\alpha_j,\nu_1)} v_j E_{\tau_{\bullet,i}j} (K'_{\tau_{\bullet,i}j})^{-1} a \\
        =& v_j (a E_{\tau_{\bullet,i}j}-E_{\tau_{\bullet,i}j}a) (K'_{\tau_{\bullet,i}j})^{-1} \\
        =& (v_j^2-1) (K_{\tau_{\bullet,i}j} \partial_{\tau_{\bullet,i}j}^R(a)-\partial_{\tau_{\bullet,i}j}^L(a) K'_{\tau_{\bullet,i}j}) (K'_{\tau_{\bullet,i}j})^{-1}\\
        =& -(v_j^2-1)\partial_{\tau_{\bullet,i}j}^L(a),
    \end{align*}
    where the last equality follows from \eqref{eqn:descriptionR} because $a \in \sigma(R_i)$ and $\partial_b^R(\sigma(R_i))=\sigma \partial_b^L(R_i)=0$ for all $b \in \bI$. Using \eqref{eqn:descriptionR} again, we also have
    \[ \partial^L_{\tau_{\bullet,i}j} \Bal(y,1,a)
    =v^{\frac{1}{2}(w_{\bullet,i}\nu_3,\tau_{\bullet,i}\alpha_j)}\Bal(y,1,\partial^L_{\tau_{\bullet,i}j}(a))
    =v^{-\frac{1}{2}(\alpha_j,\nu_3)} \Bal(y,1,\partial^L_{\tau_{\bullet,i}j}(a)), \]
    as $y \in R_{\bullet,i}^{-,r}$. Thus the induction hypothesis implies that
    \begin{align*}
        & v^{\frac{1}{2}(\alpha_j,\nu_1-\nu_2)}{{}^\star\tTT_{w_\bullet}} {{}^\star\tTT_i} (\mathfrak{D}(1,\Bal(\ad_r(F_j)(u),f,x))) \\
        =& -v^{\frac{1}{2}(\alpha_j,\nu_1-\nu_2)}(v_j^2-1)\bbK_{-\tau_{\bullet,i}(\nu_1+\nu_2+\alpha_j),\tau_{\bullet,i} \theta (\nu_1+\alpha_j)} \diamond \mathfrak{D}(\omega \tau_{\bullet,i}(f), \Bal(y,1,\partial_{\tau_{\bullet,i}j}^L(a))) \\
        =& -v^{\frac{1}{2}(\alpha_j, 2\nu_1+\nu_3+2\alpha_j)} (v_j-v_j^{-1}) \bbK_{-\tau_{\bullet,i}(\nu_1+\nu_2+\alpha_j),\tau_{\bullet,i} \theta \nu_1} \diamond \left( K'_{\tau_{\bullet,i} j} \mathfrak{D}(\omega \tau_{\bullet,i}(f), \Bal(y,1,\partial_{\tau_{\bullet,i}j}^L(a)))  \right)\\
        =& -v^{(\alpha_j,\alpha_j+\nu_1+\nu_3)} (v_j-v_j^{-1}) \bbK_{-\tau_{\bullet,i}(\nu_1+\nu_2+\alpha_j),\tau_{\bullet,i} \theta \nu_1} \diamond \left( K'_{\tau_{\bullet,i} j} \mathfrak{D}(\omega \tau_{\bullet,i}(f), \partial_{\tau_{\bullet,i}j}^L \Bal(y,1,a)) \right).
    \end{align*}

    On the other hand, Lemmas \ref{lem:Tw-on-b}, \ref{lem:Bi is a N-filtered algebra and its graded algebra}, \ref{lem: applied formula of RBS on ihopf} and the induction hypothesis show that
    \begin{align*}
        & v^{\frac{1}{2}(\alpha_j,\nu_3-\nu_1)} {{}^\star\tTT_{w_\bullet}} {{}^\star\tTT_i}\left(\mathfrak{D}(1, F_j \Bal( u,f,x)) \right)\\
        &= v^{\frac{1}{2}(\alpha_j,\nu_3-\nu_1)} {{}^\star\tTT_{w_\bullet}} {{}^\star\tTT_i} \left(  F_j \star \Bal( u,f,x) \right) \\
        &= v^{\frac{1}{2}(\alpha_j,\nu_3-\nu_1)} \left( v_j^{-1} E_{\tau_{\bullet,i}j} K_{\tau_{\bullet,i}j}^{-1}  \right) \star \left(\bbK_{-\tau_{\bullet,i}(\nu_1+\nu_2), \tau_{\bullet,i}\theta\nu_1} \diamond \mathfrak{D}(\omega \tau_{\bullet,i}(f), \Bal(y,1,a))\right) \\
        &= v^{\frac{1}{2}(\alpha_j,\nu_3-\nu_1-\alpha_j)} E_{\tau_{\bullet,i}j} K_{\tau_{\bullet,i}j}^{-1} \left(\bbK_{-\tau_{\bullet,i}(\nu_1+\nu_2), \tau_{\bullet,i}\theta\nu_1} \diamond \mathfrak{D}(\omega \tau_{\bullet,i}(f), \Bal(y,1,a))\right)\\
        &= \bbK_{-\tau_{\bullet,i}(\nu_1+\nu_2+\alpha_j), \tau_{\bullet,i}\theta\nu_1} \diamond \left( E_{\tau_{\bullet,i}j}  \mathfrak{D}(\omega \tau_{\bullet,i}(f), \Bal(y,1,a))\right),
    \end{align*}
    where we used $F_j,E_{\tau_{\bullet,i}j}K_{\tau_{\bullet,i}j}^{-1}\in L_\bullet$ and \eqref{eq:a formula of diamond action} in the last two equalities. 
    Note that $(\tau_{\bullet,i}\alpha_j,\tau_{\bullet,i}\alpha_j-w_{\bullet,i}\nu_3-w_\bullet \tau_{\bullet,i} \tau \nu_1)=(\alpha_j,\alpha_j+\nu_1+\nu_3)$, Lemma \ref{lem:two recursive formulas of W} gives that
    \begin{align*}
        & {{}^\star\tTT_{w_\bullet}} {{}^\star\tTT_i}(\mathfrak{D}(1,\Bal(u,F_jf,x)))\\
        &= \bbK_{-\tau_{\bullet,i}(\nu_1+\nu_2+\alpha_j), \tau_{\bullet,i}\theta\nu_1} \diamond \left( E_{\tau_{\bullet,i}j}  \mathfrak{D}(\omega \tau_{\bullet,i}(f), \Bal(y,1,a))\right) \\
        &\quad -v^{(\alpha_j,\alpha_j+\nu_1+\nu_3)} (v_j-v_j^{-1}) \bbK_{-\tau_{\bullet,i}(\nu_1+\nu_2+\alpha_j),\tau_{\bullet,i} \theta \nu_1} \diamond \left( K'_{\tau_{\bullet,i} j} \mathfrak{D}(\omega \tau_{\bullet,i}(f), \partial_{\tau_{\bullet,i}j}^L \Bal(y,1,a)) \right) \\
        &= \bbK_{-\tau_{\bullet,i}(\nu_1+\nu_2+\alpha_j), \tau_{\bullet,i}\theta\nu_1} \diamond \mathfrak{D}( E_{\tau_{\bullet,i}j} \omega \tau_{\bullet,i}(f), \Bal(y,1,a))\\
        &= \bbK_{-\tau_{\bullet,i}(\nu_1+\nu_2+\alpha_j), \tau_{\bullet,i}\theta\nu_1} \diamond \mathfrak{D}(\omega \tau_{\bullet,i}(F_jf), \Bal(y,1,a)).
    \end{align*}
    Therefore the proof of Step 2 is completed by induction.

    \underline{\bf{Step 3: general $p$.}} We proceed by induction on the height of $\mu$. The case $\mu=0$ is exactly Step 2. Now fix $p \in (L^+_\bullet)_\mu$ and suppose \eqref{eq:T_bw TT_i on W} holds for any suitable $u,f,x$. Fix $j \in \bI$. Since $u \in R_i$, \eqref{eqn:descriptionR} and Lemma \ref{lem:two recursive formulas of W} show that
    \begin{align*}
        & \mathfrak{D}(E_j p, \Bal(u,f,x))\\
        &= E_j\mathfrak{D}(p,\Bal(u,f,x))-v^{(\alpha_j,\alpha_j-\nu_1-\nu_2-\nu_3)} (v_j-v_j^{-1}) K'_j \mathfrak{D}(p,\partial_j^L \Bal(u,f,x)) \\
        &= E_j\mathfrak{D}(p,\Bal(u,f,x))
        -v^{\frac{1}{2}(\alpha_j,2\alpha_j-\nu_1-2\nu_2+\nu_3)} (v_j-v_j^{-1}) K'_j \mathfrak{D}(p,\Bal(u,\partial_j^L(f),x))
        \\
        &\quad-v^{\frac{1}{2}(\alpha_j,2\alpha_j-\nu_1-\nu_2-2\nu_3)} (v_j-v_j^{-1}) K'_j \mathfrak{D}(p, \Bal(u,f,\partial_j^L(x))).
    \end{align*}
    Similar to Step 2, by Lemma \ref{lem:Tw-on-b}, \ref{lem:Bi is a N-filtered algebra and its graded algebra}, \ref{lem: applied formula of RBS on ihopf} and the induction hypothesis, we have
    \begin{align*}
        & {{}^\star\tTT_{w_\bullet}}{{}^\star\tTT_i}(E_j\mathfrak{D}(p,\Bal(u,f,x))) \\
        &= v_j^{-1} F_{\tau_{\bullet,i}j}(K'_{\tau_{\bullet,i}j})^{-1} \left( \bbK_{-\tau_{\bullet,i}(\nu_1+\nu_2),\tau_{\bullet,i}(\theta \nu _1-\mu)} \diamond \mathfrak{D}(\omega\tau_{\bullet,i}(f),\Bal(y,\omega \tau_{\bullet,i}(p),a)) \right)\\
        &= v^{\frac{1}{2}(\alpha_j,\nu_3-\nu_1)} \bbK_{-\tau_{\bullet,i}(\nu_1+\nu_2),\tau_{\bullet,i}(\theta \nu _1-\mu-\alpha_j)} \diamond \left(F_{\tau_{\bullet,i}j} \mathfrak{D}(\omega\tau_{\bullet,i}(f),\Bal(y,\omega \tau_{\bullet,i}(p),a)) \right),
        \end{align*}
        and
        \begin{align*}
        & v^{-\frac{1}{2}(\alpha_j,\nu_3-\nu_1)} v^{\frac{1}{2}(\alpha_j,2\alpha_j-\nu_1-2\nu_2+\nu_3)} {{}^\star\tTT_{w_\bullet}}{{}^\star\tTT_i}( K'_j \mathfrak{D}(p,\Bal(u,\partial_j^L(f),x)))\\
        &= v^{\frac{1}{2}(\alpha_j,2\alpha_j-2\nu_2)} (K'_{\tau_{\bullet,i}j})^{-1} \left( \bbK_{-\tau_{\bullet,i}(\nu_1+\nu_2-\alpha_j),\tau_{\bullet,i}(\theta \nu_1-\mu)} \diamond \mathfrak{D}(\omega \tau_{\bullet,i}\partial_j^L(f),\Bal(y,\omega \tau_{\bullet,i}(p),a)) \right) \\
        &= v^{\frac{1}{2}(\alpha_j,\alpha_j+\nu_1-\nu_2+\nu_3-\mu)} \bbK_{-\tau_{\bullet,i}(\nu_1+\nu_2-\alpha_j),\tau_{\bullet,i}(\theta \nu_1-\mu-\alpha_j)} \diamond \mathfrak{D}(\partial_{\tau_{\bullet,i}j}^L\omega \tau_{\bullet,i}(f),\Bal(y,\omega \tau_{\bullet,i}(p),a))\\
        &= v^{(\alpha_j,\alpha_j-\nu_2)} \bbK_{-\tau_{\bullet,i}(\nu_1+\nu_2),\tau_{\bullet,i}(\theta \nu_1-\mu-\alpha_j)} \diamond \left( K_{\tau_{\bullet,i}j} \mathfrak{D}(\partial_{\tau_{\bullet,i}j}^L\omega \tau_{\bullet,i}(f),\Bal(y,\omega \tau_{\bullet,i}(p),a)) \right),
    \end{align*}
    where we have used $\tau_{\bullet,i} \partial^L_j=\partial^L_{\tau_{\bullet,i} j} \tau_{\bullet,i}$ and $\omega \partial^L_{\tau_{\bullet,i} j}=\partial^L_{\tau_{\bullet,i} j} \omega$.
    
    Denote $y'=\tT_{w_{\bullet,i}}\partial_j^L(x)$. Since $\partial_j^L$ commutes with all right skew derivations, \eqref{eqn:descriptionR} guarantees $\partial_j^L(x) \in \sigma(R_{\bullet,i}^{-,r})_{-\nu_3+\alpha_j}$. Then the induction hypothesis gives that
    \begin{align*}
        & v^{\frac{1}{2}(\alpha_j,2\alpha_j-\nu_1-\nu_2-2\nu_3)} {{}^\star\tTT_{w_\bullet}}{{}^\star\tTT_i}(K'_j \mathfrak{D}(p,\Bal(u,f,\partial_j^L(x)))) \\
        &= v^{\frac{1}{2}(\alpha_j,2\alpha_j-\nu_1-\nu_2-2\nu_3)} (K'_{\tau_{\bullet,i}j})^{-1} \left( \bbK_{-\tau_{\bullet,i}(\nu_1+\nu_2),\tau_{\bullet,i}(\theta \nu_1-\mu)} \diamond \mathfrak{D}(\omega \tau_{\bullet,i}(f),\Bal(y',\omega \tau_{\bullet,i}(p),a)) \right) \\
        &= v^{\frac{1}{2}(\alpha_j,\alpha_j-\mu-\nu_3)} \bbK_{-\tau_{\bullet,i}(\nu_1+\nu_2),\tau_{\bullet,i}(\theta \nu_1-\mu-\alpha_j)} \diamond \mathfrak{D}(\omega \tau_{\bullet,i}(f),\Bal(y',\omega \tau_{\bullet,i}(p),a)).
    \end{align*}
    Since $(\alpha_j,\alpha_j-\nu_2)=(\tau_{\bullet,i}\alpha_j,\tau_{\bullet,i}(\alpha_j-\nu_2))$, Lemma \ref{lem:two recursive formulas of W} implies that
    \begin{align*}
        & {{}^\star\tTT_{w_\bullet}}{{}^\star\tTT_i}(\mathfrak{D}(E_jp,\Bal(u,f,x)))\\
        &= v^{\frac{1}{2}(\alpha_j,\nu_3-\nu_1)} \bbK_{-\tau_{\bullet,i}(\nu_1+\nu_2),\tau_{\bullet,i}(\theta \nu _1-\mu-\alpha_j)} \diamond \Big(F_{\tau_{\bullet,i}j} \mathfrak{D}(\omega\tau_{\bullet,i}(f),\Bal(y,\omega \tau_{\bullet,i}(p),a)) \\
        &\quad-v^{(\alpha_j,\alpha_j-\nu_2)} (v_j-v_j^{-1})  K_{\tau_{\bullet,i}j} \mathfrak{D}(\partial_{\tau_{\bullet,i}j}^L\omega \tau_{\bullet,i}(f),\Bal(y,\omega \tau_{\bullet,i}(p),a)) \Big)\\
        &\quad-v^{\frac{1}{2}(\alpha_j,\alpha_j-\mu-\nu_3)} (v_j-v_j^{-1}) \bbK_{-\tau_{\bullet,i}(\nu_1+\nu_2),\tau_{\bullet,i}(\theta \nu_1-\mu-\alpha_j)} \diamond \mathfrak{D}(\omega \tau_{\bullet,i}(f),\Bal(y',\omega \tau_{\bullet,i}(p),a))\\
        &= v^{\frac{1}{2}(\alpha_j,\nu_3-\nu_1)} \bbK_{-\tau_{\bullet,i}(\nu_1+\nu_2),\tau_{\bullet,i}(\theta \nu _1-\mu-\alpha_j)} \diamond \mathfrak{D}(\omega\tau_{\bullet,i}(f),F_{\tau_{\bullet,i}j} \Bal(y,\omega \tau_{\bullet,i}(p),a))\\
        &\quad-v^{\frac{1}{2}(\alpha_j,\alpha_j-\mu-\nu_3)} (v_j-v_j^{-1}) \bbK_{-\tau_{\bullet,i}(\nu_1+\nu_2),\tau_{\bullet,i}(\theta \nu_1-\mu-\alpha_j)} \diamond \mathfrak{D}(\omega \tau_{\bullet,i}(f),\Bal(y',\omega \tau_{\bullet,i}(p),a)).
    \end{align*}

    On the other hand, as $x \in \sigma(R_{\bullet,i}^{-,r})$, Lemma \ref{lem:Tw-on-b}, \eqref{eq:negapartialbyK} and \eqref{eqn:descriptionR} imply that
    \begin{align*}
        yF_{\tau_{\bullet,i}j}=& \tT_{w_{\bullet,i}}(v_j x E_j(K'_j)^{-1} )\\
        =& \tT_{w_{\bullet,i}} \left(v_j(E_jx+(v_j-v_j^{-1})(K_j \partial_j^R(x)-\partial_j^L(x)K'_j))(K'_j)^{-1} \right)\\
        =& \tT_{w_{\bullet,i}} (v_j E_jx (K'_j)^{-1})-(v_j^2-1) \tT_{w_{\bullet,i}} \partial_j^L(x)\\
        =& v^{(\alpha_j,\nu_3)} F_{\tau_{\bullet,i}j}y-(v_j^2-1)y'.
    \end{align*}
    Then
    \begin{align*}
        \Bal(y,\omega \tau_{\bullet,i}(E_jp),a)
        =& v^{\frac{1}{2}(\alpha_j,\nu_3-\nu_1)} F_{\tau_{\bullet,i}j} \Bal( y, \omega \tau_{\bullet,i}(p),a)\\
        &-v^{\frac{1}{2}(\alpha_j,\alpha_j-\nu_3-\mu)}
        (v_j-v_j^{-1}) \Bal(y', \omega \tau_{\bullet,i}(p),a).
    \end{align*}
    Therefore we obtain
    \begin{align*}
        &{{}^\star\tTT_{w_\bullet}}{{}^\star\tTT_i}(\mathfrak{D}(E_jp,\Bal(u,f,x)))
        \\
&        =\bbK_{-\tau_{\bullet,i}(\nu_1+\nu_2),\tau_{\bullet,i}(\theta \nu _1-\mu-\alpha_j)} \diamond \mathfrak{D}(\omega\tau_{\bullet,i}(f), \Bal(y,\omega \tau_{\bullet,i}(E_jp),a)).
    \end{align*}
    The desired result follows from the induction hypothesis.
\end{proof}

\subsection{Braid group symmetries on dual PBW bases}
\label{subsec:RBS transfer dual PBW bases}

Throughout the rest of the paper, the Cartan datum indexed by $\I$ is of finite type.  For any sequence $\fri=(i_1,\dots,i_m)$ such that $s_{\fri}:=s_{i_1} \cdots s_{i_m}$ is a reduced expression in $W$, denote
\begin{gather*}
    E_{\fri,k}:=\tT_{i_1}^{-1} \cdots \tT_{i_{k-1}}^{-1} (E_{i_k}), \quad F_{\fri,k}:=\tT_{i_1}^{-1} \cdots \tT_{i_{k-1}}^{-1} (F_{i_k}), \\
    \beta_{\fri,k}:=s_{i_1} \cdots s_{i_{k-1}}(\alpha_{i_k})=\wt(E_{\fri,k})=-\wt(F_{\fri,k}), \quad \forall 1 \le k \le m.
\end{gather*}
Since the word is reduced, $E_{\fri,k}\in\U^+$ and $F_{\fri,k}\in\U^-$. Moreover, $\omega$ commutes with the braid operators by Proposition~\ref{prop:BG2U}, so $\omega(E_{\fri,k})=F_{\fri,k}$. Hence there exists a unique element $\vartheta_{\fri,k} \in \ff$ such that $\vartheta_{\fri,k}^+=E_{\fri,k},\vartheta_{\fri,k}^-=F_{\fri,k}$. For any $\bfa=(a_1,\dots,a_m) \in \N^m$, set
\begin{equation}\label{def:dual-PBW basis of f}
  \vartheta_{\fri,\bfa}:=v^{\frac{1}{2} \sum_{1 \le k < l \le m} a_ka_l(\beta_{\fri,k},\beta_{\fri,l})} \prod_{k=1}^m \vartheta_{\fri,k}^{a_k}, \quad E_{\fri,\bfa}:= \vartheta_{\fri,\bfa}^+, \quad F_{\fri,\bfa}:= \vartheta_{\fri,\bfa}^-.  
\end{equation} 

Let $w_0$ be the longest element of the Weyl group $W$ and take any reduced expression $w_0=s_\fri=s_{i_1} \cdots s_{i_N}$. It is known that $ \{ \beta_{\fri,k} \mid 1 \le k \le N \} $ is the set of positive roots and $\{ \vartheta_{\fri,\bfa} \mid \bfa \in \N^N \}$ forms a basis of $\ff$, called the dual PBW basis; see \cite{Lus93,BG17b}.

For $i \in \wI$, choose $\mathbf{c}_{\bullet,i} \in W$ such that
\[w_0=w_{\bullet,i} \mathbf{c}_{\bullet,i},\qquad \ell(w_0)=\ell(w_{\bullet,i})+\ell(\mathbf{c}_{\bullet,i}). \]
Take reduced expressions
\[ \bfr_i=s_{l_1} \cdots s_{l_{N_i}}, \quad w_\bullet=s_{j_1} \cdots s_{j_{N_\bullet}}, \quad \bfc_{\bullet,i}=s_{l'_1} \cdots s_{l'_{N'_i}} \]
and denote $\frr_i=(l_1,\dots,l_{N_i}), \frb=(j_1,\dots,j_{N_\bullet}),\frc_{i}=(l'_1,\dots,l'_{N'_i})$. Then
\[ \varpi_i:=(\frr_i,\frb,\frc_i)=(l_1,\dots,l_{N_i},j_1,\dots,j_{N_\bullet},l'_1,\dots,l'_{N'_i}) \]
induces a reduced expression $w_0=s_{\varpi_i}$. Let
\[ \varpi'_i:=(\frc_i,\tau_0 \tau_{\bullet,i} \frb,\tau_0 \tau \frr_i ), \]
where $\tau_0$ is the permutation on $\I$ such that $w_0(\alpha_i)=-\alpha_{\tau_0 i}$.

\begin{lemma}
    \label{lem:argument of reduced expression}
    (1) $\varpi'_i$ induces a reduced expression of $w_0=s_{\varpi'_i}$.

    (2) For any $\bfa_i \in \N^{N_i}, \bfa_\bullet \in \N^{N_\bullet}$ and $\bfa'_i \in \N^{N'_i}$, denote
    \begin{align}
    \label{eq:fgnotations}
    \begin{split}
        & u_{\varpi_i,\bfa_i}:=F_{\varpi_i,(\bfa_i,0,0)}\in R_i, \quad 
        f_{\varpi_i,\bfa_\bullet}:=F_{\varpi_i,(0,\bfa_\bullet,0)}\in L_\bullet^-, \quad
        x_{\varpi_i,\bfa'_i}:=F_{\varpi_i,(0,0,\bfa'_i)}\in\sigma(R_{\bullet,i}^{-,r}),\\
        & y_{\varpi'_i,\bfa'_i}:=F_{\varpi'_i,(\bfa'_i,0,0)}\in R_{\bullet,i}^{-,r}, \quad 
        g_{\varpi'_i,\bfa_\bullet}:=F_{\varpi'_i,(0,\bfa_\bullet,0)}\in L_\bullet^-, \quad
        a_{\varpi'_i,\bfa_i}:=F_{\varpi'_i,(0,0,\bfa_i)}\in\sigma(R_i).
        \end{split}
    \end{align}
    Then
    \begin{align*}
        \tT_{w_{\bullet,i}}(x_{\varpi_i,\bfa'_i})=y_{\varpi'_i,\bfa'_i}, \quad
        \tT_{w_\bullet}^{-1} \tau_{\bullet,i} \tau (u_{\varpi_i,\bfa_i})=a_{\varpi_i',\bfa_i}, \quad
        f_{\varpi_i,\bfa_\bullet}=F_{\tau_{\bullet,i}\tau \frb,\bfa_\bullet}, \quad g_{\varpi_i',\bfa_\bullet}=F_{\frb,\bfa_\bullet}.
    \end{align*}
\end{lemma}

\begin{proof}
    (1) Since $\tau$ preserves $\I_{\bullet,i}$, it induces an automorphism of $W_{\bullet,i}$, still denoted by $\tau$, such that $\tau(s_j)=s_{\tau j}$. There are also group automorphisms $\tau_{\bullet,i}$ of $W_{\bullet,i}$ and $\tau_0$ of $W$ in a similar way. Then $\tau_{\bullet,i} \tau (w_\bullet)=w_\bullet,\tau_{\bullet,i} \tau (w_{\bullet,i})=w_{\bullet,i}$ because $\tau_{\bullet,i}$ and $\tau$ preserve $\I_\bullet$. Hence $\tau_{\bullet,i} \tau (\bfr_i)=\bfr_i$. Note that for any $j \in \I_{\bullet,i}$,
    \[ \bfc_{\bullet,i} (\alpha_{\tau_0 \tau_{\bullet,i}j}) =\bfc_{\bullet,i} w_0 w_{\bullet,i} (\alpha_j)=\alpha_j. \]
    Therefore $\bfc_{\bullet,i} \circ \tau_0 \tau_{\bullet,i}(s_j)=s_j \circ \bfc_{\bullet,i}$, and
    \[ s_{\varpi'_i}=\bfc_{\bullet,i} \circ \tau_0 \tau_{\bullet,i}(w_\bullet) \circ \tau_0 \tau(\bfr_i)=w_\bullet \circ \tau_{\bullet,i} \tau(\bfr_i) \circ \bfc_{\bullet,i}= w_\bullet \bfr_i \bfc_{\bullet,i}=w_0,\]
    which is the desired result.

    (2) Since $w_{\bullet,i}^2=1$, for any $1 \le k \le N'_i$ we have $\tT_{w_{\bullet,i}}(F_{\varpi_i,N_i+N_\bullet+k})=F_{\mathfrak{c}_i,k}=F_{\varpi'_i,k}$. This implies $\tT_{w_{\bullet,i}}(x_{\varpi_i,\bfa'_i})=y_{\varpi'_i,\bfa'_i}$. Recall that $\bfc_{\bullet,i} (\alpha_{\tau_0\tau_{\bullet,i}j})=\alpha_j$ and $\bfc_{\bullet,i} \circ \tau_0 \tau_{\bullet,i}(s_j)=s_j \circ \bfc_{\bullet,i}$ if $j \in \I_{\bullet,i}$. Then $\tT_{\bfc_{\bullet,i}^{-1}}(F_j)=F_{\tau_0 \tau_{\bullet,i}j}$ \cite[Proposition 8.20]{Jan96}, $\bfc_{\bullet,i} w_\bullet=w_\bullet \bfc_{\bullet,i}$ $\bfc_{\bullet,i}\tau_0\tau_{\bullet,i}(w_\bullet)=w_\bullet\bfc_{\bullet,i}$ and
    \[ \tT^{-1}_{\bfc_{\bullet,i}^{-1}} \tT^{-1}_{\tau_0 \tau_{\bullet,i} j}= \tT^{-1}_{\tau_0 \tau_{\bullet,i}(s_j) \bfc_{\bullet,i}^{-1}}=\tT^{-1}_{\bfc_{\bullet,i}^{-1} s_j}=\tT^{-1}_{j} \tT^{-1}_{\bfc_{\bullet,i}^{-1}}. \]
    For any $1 \le k \le N_i$,
    \begin{align*}
        F_{\varpi_i',N'_i+N_\bullet+k}=& \tT_{( w_\bullet \bfc_{\bullet,i})^{-1}}^{-1} (F_{\tau_0 \tau \frr_i,k}) 
        = \tT^{-1}_{w_\bullet} \tT^{-1}_{\bfc_{\bullet,i}^{-1}} \tT^{-1}_{\tau_0 \tau l_1} \cdots \tT^{-1}_{\tau_0 \tau l_{k-1}}(F_{\tau_0 \tau l_k}) \\
        =& \tT^{-1}_{w_\bullet} \tT^{-1}_{\tau_{\bullet,i} \tau l_1} \cdots \tT^{-1}_{\tau_{\bullet,i} \tau l_{k-1}} \tT^{-1}_{\bfc_{\bullet,i}^{-1}} (F_{\tau_0 \tau l_k})        = \tT^{-1}_{w_\bullet} \tT^{-1}_{\tau_{\bullet,i} \tau l_1} \cdots \tT^{-1}_{\tau_{\bullet,i} \tau l_{k-1}} (F_{\tau_{\bullet,i} \tau l_k})\\
        =& \tT^{-1}_{w_\bullet} \tau_{\bullet,i} \tau \tT^{-1}_{l_1} \cdots \tT^{-1}_{ l_{k-1}} (F_{l_k})
        = \tT^{-1}_{w_\bullet} \tau_{\bullet,i} \tau(F_{\varpi_i,k}).
    \end{align*}
    By definition we have $\tT_{w_\bullet}^{-1} \tau_{\bullet,i} \tau (u_{\varpi_i,\bfa_i})=a_{\varpi'_i,\bfa_i}$.

    Finally, note that for any $j \in \bI$, we have $\bfr_i(\alpha_j)=w_{\bullet,i}w_\bullet(\alpha_j)=\alpha_{\tau_{\bullet,i} \tau j}$ and $\bfr_i s_j =\tau_{\bullet,i}\tau(s_j) \bfr_i$. Hence for any $1 \le k \le N_\bullet$, we have
       \begin{align*}
            F_{\varpi_i,N_i+k}
            =& \tT^{-1}_{\bfr_i^{-1}} \tT^{-1}_{j_1} \cdots \tT^{-1}_{j_{k-1}} (F_{j_k}) 
            = \tT^{-1}_{\tau_{\bullet,i}\tau j_1} \cdots \tT^{-1}_{\tau_{\bullet,i}\tau j_{k-1}} \tT^{-1}_{\bfr_i^{-1}} (F_{j_k}) \\
            =& \tT^{-1}_{\tau_{\bullet,i}\tau j_1} \cdots \tT^{-1}_{\tau_{\bullet,i}\tau j_{k-1}} (F_{\tau_{\bullet,i}\tau j_k}) 
            =F_{\tau_{\bullet,i}\tau \frb,k},\\
            F_{\varpi'_i,N'_i+k}
            =& \tT^{-1}_{\bfc_{\bullet,i}^{-1}} \tT^{-1}_{\tau_0 \tau_{\bullet,i}j_1} \cdots \tT^{-1}_{\tau_0 \tau_{\bullet,i} j_{k-1}} (F_{\tau_0 \tau_{\bullet,i} j_k})             =\tT^{-1}_{j_1} \cdots \tT^{-1}_{j_{k-1}} \tT^{-1}_{\bfc_{\bullet,i}^{-1}}(F_{\tau_0 \tau_{\bullet,i} j_k}) \\
            =& \tT^{-1}_{j_1} \cdots \tT^{-1}_{j_{k-1}}(F_{j_k}) 
            = F_{\frb,k}.
        \end{align*}
    These two identities give $f_{\varpi_i,\bfa_\bullet}=F_{\tau_{\bullet,i}\tau \frb,\bfa_\bullet}$ and $g_{\varpi'_i,\bfa_\bullet}=F_{\frb,\bfa_\bullet}$, respectively. It remains to check the subalgebras in \eqref{eq:fgnotations}.
The first identity in (2) and \eqref{eq:def of Ri and Rbi} give
$x_{\varpi_i,\bfa'_i}\in\sigma(R_{\bullet,i}^{-,r})$ and
$y_{\varpi'_i,\bfa'_i}\in R_{\bullet,i}^{-,r}$.
In the second identity $u_{\varpi_i,\bfa_i}\in\mathbf U_{\bullet,i}^-$,
and $\tT_{\bw}^{-1}\tau_{\bullet,i}\tau(u_{\varpi_i,\bfa_i})$
also belongs to $\mathbf U_{\bullet,i}^-$, since it lies in $\U^-$
and has weight in $Q_{\bullet,i}$. As $\tau_{\bullet,i}\tau$
preserves $R_i$, this gives $u_{\varpi_i,\bfa_i}\in R_i$ and
$a_{\varpi_i',\bfa_i}\in\sigma(R_i)$.
\end{proof}

Recall the $\diamond$-action of $\tU^0$ of $\tU$ from \cite[\S 5.1]{CLPRW26}, given by
\begin{align}
    \label{eq:diamond action of QG}
    (K_\lambda K'_{\lambda'}) \diamond x := v^{\frac{1}{2}(\lambda-\lambda',\nu)} K_\lambda K'_{\lambda'} x, \quad \forall \lambda,\lambda' \in Q, x \in \tU_{-\nu}.
\end{align}
For $\lambda,\lambda'\in Q_\bullet$, we have $\bbK_{\lambda,\lambda'}=K_\lambda K'_{\lambda'}$ by \eqref{eq:definition of bfK}. By \eqref{eq:topproduct} and Lemma~\ref{lem:Bi is a N-filtered algebra and its graded algebra}, we have $\bbK_{\lambda,\lambda'}\star x=K_\lambda K'_{\lambda'}x$ for any $x\in P_\bullet^-$. Hence the two $\diamond$-actions in \eqref{eq:definition of biamond acion} and \eqref{eq:diamond action of QG} coincide on $P_\bullet^-$ for $\lambda,\lambda'\in Q_\bullet$, that is,
\[  
\bbK_{\alpha,\beta} \diamond x= (K_\alpha K'_\beta) \diamond x, \quad \forall \alpha,\beta \in Q_\bullet, x \in P_\bullet^-. 
\]
For any two reduced expressions $w_\bullet=s_{\fri}$ and $w_0=s_{\fri'}$, it is clear that
\[ \{(K_\lambda K_{\lambda'}') \diamond \tPhi^{-1}(\vartheta_{\fri,\bfa} \otimes \vartheta_{\fri',\bfa'}) \mid \lambda,\lambda' \in Q_\bullet, \bfa \in \N^{N_\bullet},\bfa' \in \N^N\}
\]
is a basis of $P_\bullet^-$. This implies that
\begin{equation}\label{def:dual PBW basis of ZBi}
   \{ \bbK_{\lambda,\lambda'} \diamond \mathfrak{D}(E_{\fri,\bfa},F_{\fri',\bfa'}) \mid (\lambda,\lambda') \in \Lambda_\bullet, \bfa \in \N^{N_\bullet}, \bfa' \in \N^N \}  
\end{equation} 
is a basis of $\Bi$, called the dual PBW basis of $\Bi$ associated with $(\fri,\fri')$.

\begin{theorem}
    \label{prop:RBS of ihopf on dual PBW}
    For any $i \in \wI, \bfa^\pm_\bullet \in \N^{N_\bullet}, \bfa_i \in \N^{N_i}, \bfa_i' \in \N^{N'_i}$ and $(\lambda, \lambda') \in \Lambda_\bullet$, we have
    \begin{align}
        \label{eq:RBS of ihopf on dual PBW}
        {{}^\star\tTT_{w_\bullet}}{{}^\star\tTT_i}\left( \bbK_{\lambda,\lambda'} \diamond \mathfrak{D} \left(E_{\tau_{\bullet,i} \frb,\bfa_\bullet^+}, F_{\varpi_i,(\bfa_i, \bfa^-_\bullet,\bfa_i')} \right) \right)
        =\bbK_{\gamma,\gamma'} \diamond \mathfrak{D} \left(E_{\tau \frb,\bfa_\bullet^-}, F_{\varpi'_i,(\bfa'_i, \bfa^+_\bullet,\bfa_i)} \right),
    \end{align}
    where
    \begin{gather*}
         \mu=\wt(E_{\tau_{\bullet,i}\frb,\bfa^+_\bullet}),\quad \nu_1=-\wt(u_{\varpi_i,\bfa_i}), \quad \nu_2=-\wt(f_{\varpi_i,\bfa_\bullet^-}), \\ \gamma=w_{\bullet,i}\lambda-\tau_{\bullet,i}(\nu_1+\nu_2), \quad \gamma'=w_{\bullet,i}\lambda'+\tau_{\bullet,i}(\theta\nu_1-\mu).
    \end{gather*}
\end{theorem}

\begin{proof}
    It follows from \eqref{eq:definition of balance} that 
    \[ F_{\varpi_i,(\bfa_i, \bfa^-_\bullet,\bfa_i')}=\Bal(u_{\varpi_i,\bfa_i},f_{\varpi_i,\bfa^-_\bullet},x_{\varpi_i,\bfa'_i}), \quad 
    F_{\varpi'_i,(\bfa'_i, \bfa^+_\bullet,\bfa_i)}=\Bal(y_{\varpi'_i,\bfa'_i},g_{\varpi'_i,\bfa^+_\bullet},a_{\varpi'_i,\bfa_i});\]
    cf. \eqref{eq:fgnotations}.
    Then Proposition \ref{prop:T_bw TT_i on W} and Lemma \ref{lem:argument of reduced expression} provide \eqref{eq:RBS of ihopf on dual PBW} in the case $\lambda=\lambda'=0$. For general $(\lambda,\lambda') \in \Lambda_\bullet$, Lemma \ref{lem: applied formula of RBS on ihopf} implies that
    \begin{align*}
        & {{}^\star\tTT_{w_\bullet}}{{}^\star\tTT_i}\left(\bbK_{\lambda,\lambda'} \diamond \mathfrak{D} \left(E_{\tau_{\bullet,i} \frb,\bfa_\bullet^+}, F_{\varpi_i,(\bfa_i, \bfa^-_\bullet,\bfa_i')} \right) \right) \\
        &= {{}^\star\tTT_{w_\bullet}} \left( \bbK_{\bfr_i \lambda,\bfr_i \lambda'} \diamond {{}^\star\tTT_i} \left( \mathfrak{D} \left(E_{\tau_{\bullet,i} \frb,\bfa_\bullet^+}, F_{\varpi_i,(\bfa_i, \bfa^-_\bullet,\bfa_i')} \right) \right) \right) \\
        &= \bbK_{w_{\bullet,i}\lambda,w_{\bullet,i}\lambda'} \diamond {{}^\star\tTT_{w_\bullet}}{{}^\star\tTT_i}\left(\mathfrak{D} \left(E_{\tau_{\bullet,i} \frb,\bfa_\bullet^+}, F_{\varpi_i,(\bfa_i, \bfa^-_\bullet,\bfa_i')} \right) \right) \\
        &= \bbK_{w_{\bullet,i}\lambda-\tau_{\bullet,i}(\nu_1+\nu_2),w_{\bullet,i}\lambda'+\tau_{\bullet,i}(\theta\nu_1-\mu)} \diamond \mathfrak{D} \left(E_{\tau \frb,\bfa_\bullet^-}, F_{\varpi'_i,(\bfa'_i, \bfa^+_\bullet,\bfa_i)} \right),
    \end{align*}
    which is the desired result.
\end{proof}

\section{Braid invariance of the dual canonical basis}
\label{sec:permutations on DCB}

In this section, we show that the dual canonical basis of the integral form
$\intform{\tUi}$ is invariant under the action of
$\mathrm{Br}(W_\bullet)\rtimes\mathrm{Br}(W^\circ)$.
We also show that the dual canonical basis of $\intform{\tUi}$ is preserved by the anti-involution $\sigma^\imath$ and the diagram involution $\tau$.

\subsection{Dual canonical basis of $\tU$.}
\label{subsec:intform on tU}

We recall the dual canonical basis of $\tU$ constructed in \cite{CLPRW26}; see also \cite{BG17a} for the double canonical basis. In our normalization, Lusztig's generators of $\ff$ are
\[
 \theta_i=(v_i-v_i^{-1})^{-1}\vartheta_i,\qquad i\in\I.
\]
Let $\mathbf C^{\mathrm{can}}$ be the canonical basis of $\ff$ with respect to these generators \cite{Lus90a,Ka91,Lus93}. Let $\{ b^* \mid b \in \mathbf{C}^{\mathrm{can}} \}$ be the basis dual to $\mathbf{C}^{\mathrm{can}}$ with respect to the bilinear form $\varphi_B$ restricted to $\ff$, i.e. $\varphi_B(b^*,b')=\delta_{b,b'}$, for $b,b' \in \bfC^{\mathrm{can}}$. In particular, $\theta_i^*=\vartheta_i$ by \eqref{eq:fullpair}. For any $\alpha=\sum_{i \in \I} n_i \alpha_i \in Q$, define
\[ 
\mathrm{N}(\alpha)=\frac{1}{2} (\alpha,\alpha)-\sum_{i \in \I} \epsilon_i n_i \in \Z. 
\]
Recall the bar-involution $\bau$ on $\tU$ from Lemma~ \ref{lem:anti-involut-QG}. 
Let
\[ \bfC:=\{ v^{\frac{1}{2}\mathrm{N}(\wt(b))} b^* \mid b \in \bfC^{\mathrm{can}} \}, \quad \bfC_\bullet:=\bfC \cap \ff_\bullet, \]
where $\ff_\bullet=\EuFo{\vartheta_j \mid j \in \bI}$. Then $\ov{b^\pm}=b^\pm$ for any $b \in \bfC$. Let $\calA=\Z[v^{\frac{1}{2}},v^{-\frac{1}{2}}]$ and $\intform{\ff}={\rm Span}_{\calA}\bfC$. It is known that $\intform{\ff}$ is an $\calA$-algebra \cite[Theorem 14.4.13]{Lus93}. 

Recall the $\diamond$-action on $\tU$ of $\tU^0$ given by \eqref{eq:diamond action of QG}. 

\begin{theorem}[\cite{CLPRW26}]\label{thm:dual can basis of U}
    For any $b_1,b_2 \in \bfC$, there exists a unique bar-invariant element $C_{b_1,b_2} \in \tU$ such that
    \begin{equation} \label{eq:dual basis of U to tensor basis}
    C_{b_1,b_2} \in \tPhi^{-1} (b_1 \otimes b_2) +\sum_{\substack{(0,0)\neq(\alpha,\beta) \in Q^+\times Q^+ \\ \alpha+\beta+\wt(b_i')=\wt(b_i)}} v^{-1} \Z[v^{-1}] (K_{\alpha}K'_\beta) \diamond  \tPhi^{-1} (b_1' \otimes b_2'),
    \end{equation}
    where $b_1',b_2' \in \bfC$. Moreover,
    \[ 
    \bfC^\dbl:= \{ (K_\alpha K_\beta') \diamond C_{b_1,b_2} \mid \alpha,\beta \in Q, b_1,b_2 \in \bfC \} 
    \]
    is a bar-invariant basis of $\tU$. In particular, $C_{b,1}=b^+$ and $C_{1,b}=b^-$ for any $b \in \bfC$.
    \label{thm:DCB of QG}
\end{theorem}

Let $\intform{\tU}={\rm Span}_{\calA} \bfC^{\mathrm{dbl}}$ be the integral form of $\tU$. Put $\bfC^\pm=\{b^\pm\mid b\in\bfC\}$ and write $ \intform{\U}^\pm =\intform{\tU} \cap \U^\pm={\rm Span}_{\calA} \bfC^\pm$ and $ \intform{\tU}^0 =\intform{\tU} \cap \tU^0$. It follows from \cite[Lemma 4.2]{CLPRW26} that $\intform{\tU}, \intform{\U}^\pm$ and $\intform{\tU}^0$ are $\calA$-algebras, and as usual the multiplication provides a triangular decomposition
\begin{align}
    \intform{\tU} \cong \intform{\U}^+ \otimes \intform{\tU}^0 \otimes \intform{\U}^-.
    \label{eq:triangular decomposition of integral form on tU}
\end{align}

\subsection{Dual canonical basis of $\tUi$ via dual PBW basis.}
\label{subsec:DCB of ihopf via PBW}

Recall the subalgebras $P_\bullet^-=\EuFo{L_\bullet, F_i \mid i \in \wI} \subseteq \tU$ and $\bbBb=P_\bullet^- \otimes \Q(v^{\frac{1}{2}})[t_i^{\pm 1} \mid i \in \wI] $ from \eqref{eq:rawsource}. Let $\intform{P}_\bullet^-= \intform{\tU} \cap P_\bullet^-$ and $\ZBr=\sum_{\lambda \in Q_\circ} \intform{P}_\bullet^- t_\lambda $. Then
\[ \ZBr=\bigoplus_{\substack{\lambda \in Q_\circ, \\ b \in P_\bullet^- \cap \bfC^\dbl }} \calA b t_\lambda. \]

\begin{lemma}[{\cite[Proposition 6.4, Corollary 6.8]{LWZ26}}]
    \label{lem:intform of ihopf}
    \quad
    \begin{enumerate}
        \item $\ZBr$ is an $\N$-graded $\calA$-algebra with $\intform{\bbcP}^-_{\bullet,n}=\ZBr \cap \check{\mathbb P}^-_{\bullet,n}$.
        \item $\ZBi:=(\ZBr,\star)$ is an $\calA$-subalgebra of $\Bi$, called the integral form of $\Bi$.
        \item Let $\intform{\tUi}:=\xi_\bullet^\imath (\ZBi)$ be the integral form of $\tUi$. Then $\intform{\tUi}=\intform{\tU} \cap \tUi$.
    \end{enumerate}
\end{lemma}

\begin{lemma}[{\cite[Lemmas 6.9, 6.11]{LWZ26}}]
    \label{lem:bar-involution on ihopf}
    (1) There exists a bar-involution $\iov{\phantom{x}}$ on $\Bi$, which is a $\Q$-algebra anti-involution such that for any $i \in \wI, \lambda\in Q_\circ$ and $x \in L_\bullet$,
    \[ \iov{v^{1/2}}=v^{-1/2}, \quad \iov{F_i}=F_i, \quad \iov{x}=\ov{x}, \quad \iov{t_\lambda}= d_\tau(\lambda)^{-2} \varsigma_{\lambda,\diamond}^{-2} t_\lambda. \]
    Moreover, $\iov{\phantom{x}}$ preserves $\ZBi$.

    (2) For $(\lambda,\lambda') \in \Lambda_\bullet$ and $u \in \Bi$, we have $\iov{\bbK_{\lambda,\lambda'} \diamond u}= \bbK_{\lambda,\lambda'} \diamond \iov{u}$. In particular, $\bbK_{\lambda,\lambda'}$ is fixed by $\iov{\phantom{x}}$.
\end{lemma}

\begin{lemma}[{\cite[Lemma 6.10]{LWZ26}}]
    \label{lem:the partial order grading on Bi}
    (1) $\Bi$ is a $(Q \oplus Q_\bullet)$-graded algebra with weights given by
    \begin{gather*}
        \wt_\po(F_i)=(\alpha_i,0), \quad \wt_\po(t_i)=(\alpha_i+\alpha_{\tau i}, \theta \alpha_i+\alpha_{\tau i}), \quad \forall i \in \wI,\\
        \wt_\po(F_j)=(\alpha_j,0), \quad \wt_{\po}(E_j)=(0,\alpha_j), \quad \wt_\po(K_j)=\wt_\po(K'_j)=(\alpha_j,\alpha_j), \quad \forall j \in \bI.
    \end{gather*}
    We write
    \[ \Bi=\bigoplus_{\nu \in Q,\nu' \in Q_\bullet} (\Bi)_{\nu,\nu'}. \]
    
    (2) The $\imath$bar involution preserves $(\Bi)_{\nu,\nu'}$, for fixed $\nu,\nu'$.
\end{lemma}


For $b \in \bfC$ with $\wt(b)=\nu$, set $\wht(b)=\sum_{i \in \wI} m_i$ if $p_\circ \nu=\sum_{i \in \wI} m_i \alpha_i$. Let $\Lambda^+_\bullet=\{ (\lambda,\lambda') \in \Lambda_\bullet \mid \lambda,\lambda' \in Q^+ \}$. We define a partial order $\preceq$ on the set $\Lambda^+_\bullet \times \bfC_\bullet \times \bfC$ as follows: $(\lambda_1,\lambda_2,b_1,b_2) \preceq (\lambda_1',\lambda_2',b_1',b_2')$ if and only if

    (1) $\wt_\po(\bbK_{\lambda_1,\lambda_2} \diamond C_{b_1,b_2})=\wt_\po(\bbK_{\lambda_1',\lambda_2'} \diamond C_{b_1',b'_2})$, and
    
    (2) $\wht(b_2) > \wht(b_2')$ or $(\lambda_1,\lambda_2,b_1,b_2)=(\lambda_1',\lambda_2',b_1',b_2')$.

Write $(\lambda_1,\lambda_2,b_1,b_2) \prec (\lambda_1',\lambda_2',b_1',b_2')$ if $(\lambda_1,\lambda_2,b_1,b_2) \preceq (\lambda_1',\lambda_2',b_1',b_2')$ and $(\lambda_1,\lambda_2,b_1,b_2) \neq (\lambda_1',\lambda_2',b_1',b_2')$.

Let $\hBi=\langle E_j,F_j,K_j,K_j',F_i,t_i\mid i\in\wI,j\in\bI\rangle$ and $\ZhBi=\hBi\cap\ZBi$.
\begin{proposition}[{\cite[Proposition 6.12]{LWZ26}}]
    \label{prop:ibar-involution on DCB of QG}
    For any $(\lambda_1,\lambda_2) \in \Lambda^+_\bullet$ and $b_1 \in \bfC_\bullet, b_2 \in \bfC$, we have
    \begin{align}
        \iov{\bbK_{\lambda_1,\lambda_2} \diamond C_{b_1,b_2}} \in \bbK_{\lambda_1,\lambda_2} \diamond C_{b_1,b_2}+ \sum_{ (\lambda_1,\lambda_2,b_1,b_2) \prec (\lambda_1',\lambda_2',b_1',b_2')} \calA \cdot \bbK_{\lambda_1',\lambda_2'} \diamond C_{b_1',b_2'}.
        \label{eq:ibar-involution on DCB of QG}
    \end{align}
\end{proposition}

\begin{theorem}[{\cite[Theorem 6.13, Corollary 6.14]{LWZ26}}]
    \label{thm:DCB of ihopf}
    For any $(\lambda_1,\lambda_2) \in \Lambda^+_\bullet$ and $b_1 \in \bfC_\bullet, b_2 \in \bfC$, there exists a unique element $C^\imath_{\lambda_1,\lambda_2,b_1,b_2} \in \hBi$ fixed by $\iov{\phantom{x}}$, such that
    \[ C^\imath_{\lambda_1,\lambda_2,b_1,b_2} \in \bbK_{\lambda_1,\lambda_2} \diamond C_{b_1,b_2}+\sum_{(\lambda_1,\lambda_2,b_1,b_2) \prec (\lambda_1',\lambda_2',b_1',b_2')} v^{-\frac{1}{2}} \Z[v^{-\frac{1}{2}}] \cdot \bbK_{\lambda_1',\lambda_2'} \diamond C_{b_1',b_2'}. \]
    Moreover, $\{ C^\imath_{\lambda_1,\lambda_2,b_1,b_2}  \mid (\lambda_1,\lambda_2) \in \Lambda^+_\bullet, b_1 \in \bfC_\bullet, b_2 \in \bfC\}$ forms a basis for $\ZhBi$. 
\end{theorem}

Denote $C^\imath_{b_1,b_2}:=C^\imath_{0,0,b_1,b_2}$. Then we have
$\bbK_{\lambda_1,\lambda_2} \diamond C^\imath_{b_1,b_2}=C^\imath_{\lambda_1,\lambda_2,b_1,b_2}$ by Lemma \ref{lem:bar-involution on ihopf}~(2) and Theorem \ref{thm:DCB of ihopf}. In this way, 
$\{ \bbK_{\lambda_1,\lambda_2} \diamond C^\imath_{b_1,b_2} \mid (\lambda_1,\lambda_2) \in \Lambda^+_\bullet, b_1 \in \bfC_\bullet, b_2 \in \bfC\}$ forms a basis for $\ZhBi$ and $\{ \bbK_{\lambda_1,\lambda_2} \diamond C^\imath_{b_1,b_2} \mid (\lambda_1,\lambda_2) \in \Lambda_\bullet, b_1 \in \bfC_\bullet, b_2 \in \bfC\}$ forms a basis for $\ZBi$.

   Recall that for any reduced expression $w_0=s_{\fri}$, the dual PBW basis $\{ \vartheta_{\fri,\bfa} \mid \bfa \in \N^N \}$ of $\ff$ given by \eqref{def:dual-PBW basis of f} is also an $\calA$-basis of $\intform{\ff}$; see \cite{Lus93, BG17b}. A direct construction of the dual canonical basis $\mathbf{C}$ was given in \cite[Theorem 1.1]{BG17b} via the dual PBW basis: for each $\ba=(a_1,\dots,a_N)\in\N^N$, there is a unique element $b_{\fri,\ba}\in\mathbf{C}$ such that 
	\begin{equation} 
		\label{eq: QG dPBW and dCB}
		b_{\fri,\ba} \in \vartheta_{\fri,\ba} +\sum_{\ba'\prec\ba}v^{-1}\Z[v^{-1}]\vartheta_{\mathfrak i,\ba'}
	\end{equation}
	where $\preceq$ is the partial order on $\N^N$ defined in \cite[Subsection 4.2]{BG17b}. Note that $\ba'\prec\ba$ implies $\wt(\vartheta_{\fri,\ba})=\wt(\vartheta_{\mathfrak i,\ba'})$.
    In spite of the notation $b_{\fri,\ba}$, we emphasize that the dual canonical basis $\mathbf{C}$ is independent of the choice of the reduced expression $\mathfrak i$.

    Throughout the rest of this section, we assume that $\fri$ is a reduced expression of $w_\bullet$ and $\fri'$ is a reduced expression of  $w_0$. Recall \eqref{eq:definition of W} and \eqref{def:dual PBW basis of ZBi}. By Theorem~\ref{thm:dual can basis of U}, Lemma~\ref{lem:intform of ihopf} and \eqref{eq: QG dPBW and dCB}, we have the following corollary.
    \begin{corollary}
     $ \{ \bbK_{\la,\la'} \diamond \mathfrak{D}(E_{\fri,\bfa},F_{\fri',\bfa'}) \mid (\la,\la')\in\Lambda_\bullet^+, (\bfa, \bfa')\in \N^{N_\bullet}\times\N^N \}$ forms an $\mathcal A$-basis of $\ZhBi$. Moreover, for any $b_{\fri,\bfa}\in\bfC_\bullet,b_{\fri',\bfa'} \in \bfC$, we have\begin{equation}\label{eq:Wb-WPBW-1}
     \mathfrak{D}(b_{\fri,\bfa}^+,b_{\fri',\bfa'}^-)\in \mathfrak{D}(E_{\fri,\bfa},F_{\fri',\bfa'})+\sum_{\substack{\bfc\preceq\bfa, \bfc'\preceq \bfa',(\bfa,\bfa')\ne(\bfc,\bfc')}} v^{-1}\Z[v^{-1}] \mathfrak{D}(E_{\fri,\bfc},F_{\fri',\bfc'}).   
     \end{equation}
     \end{corollary}

    Then we define a partial order on $\Lambda^+_\bullet \times \N^{N_\bullet} \times \N^N$ as follows: $(\la,\la',\bfa,\bfa') \preceq (\mu,\mu',\bfc,\bfc')$ if and only if
    \begin{equation}\label{eq:order of UPBW-1}
        \wt_\po(\bbK_{\la,\la'} \diamond \mathfrak{D}(E_{\fri,\bfa},F_{\fri',\bfa'}))=\wt_\po(\bbK_{\mu,\mu'} \diamond \mathfrak{D}(E_{\fri,\bfc},F_{\fri',\bfc'}))
    \end{equation}
    and at least one of (1)-(3) holds.
    \begin{itemize}
        \item[(1)] $\wht(b_{\fri',\bfa'})>\wht(b_{\fri',\bfc'})$.
        \item[(2)] $\wht(b_{\fri',\bfa'})=\wht(b_{\fri',\bfc'})$ and $(\mu-\la,\mu'-\la')\in (Q^+_\bullet\times Q^+_\bullet)\backslash\{(0,0)\}$. 
        \item[(3)] $(\la,\la')=(\mu,\mu')$ and $\bfc\preceq \ba, \bfc'\preceq \ba'$ (here $\preceq$ are the partial orders on $\N^{N_\bullet}$ and $\N^N$ defined in \cite[Subsection 4.2]{BG17b}).
    \end{itemize}
    By \eqref{eq:dual basis of U to tensor basis}, \eqref{eq: QG dPBW and dCB}, \eqref{eq:Wb-WPBW-1} and Lemma~\ref{lem:the partial order grading on Bi}, we know that
    \begin{align*}
      &\wt_\po(\bbK_{\la,\la'} \diamond \mathfrak{D}(E_{\fri,\bfa},F_{\fri',\bfa'}))= \wt_\po(\bbK_{\la,\la'} \diamond C_{b_{\fri,\bfa},b_{\fri',\bfa'}})\\
      &= \big(\la+\la'+\wt(b_{\fri',\bfa'}),p_\bullet(\la+\la')+(\theta+\tau)p_\circ\la'+\wt(b_{\fri,\bfa})\big).
    \end{align*}
    Thus, the set $\{h'\mid h\prec h'\prec h'',h,h',h''\in\Lambda^+_\bullet \times \N^{N_\bullet} \times \N^N\}$ is finite for fixed $h,h''$.

    We shall use the dual PBW basis $ \{ \bbK_{\la,\la'} \diamond \mathfrak{D}(E_{\fri,\bfa},F_{\fri',\bfa'}) \mid (\la,\la')\in\Lambda_\bullet^+, (\bfa, \bfa')\in \N^{N_\bullet}\times\N^N \}$  to give a second
    construction of the dual canonical basis $\{ \bbK_{\lambda_1,\lambda_2} \diamond C^\imath_{b_1,b_2} \mid (\lambda_1,\lambda_2) \in \Lambda^+_\bullet, b_1 \in \bfC_\bullet, b_2 \in \bfC\}$ of $\ZhBi$ (see Theorem~\ref{thm:DCB of ihopf}).
    
    \begin{proposition}
      \label{thm:DCB of ihopf via dual PBW basis}
    For any $(\la,\la') \in \Lambda^+_\bullet$ and $(\bfa, \bfa')\in \N^{N_\bullet}\times\N^N$, there exists a unique element $C^\imath_{\la,\la',\ba,\ba'} \in \ZhBi$ satisfying  $\overline{C^\imath_{\la,\la',\ba,\ba'}}^\imath=C^\imath_{\la,\la',\ba,\ba'}$ and
    \begin{equation}\label{eq:DCB of ihopf via dual PBW basis}
        \begin{aligned}
        C^\imath_{\la,\la',\ba,\ba'} \in &\bbK_{\la,\la'} \diamond \mathfrak{D}(E_{\fri,\bfa},F_{\fri',\bfa'})+\sum_{(\la,\la',\bfa,\bfa') \prec (\mu,\mu',\bfc,\bfc')} v^{-\frac{1}{2}} \Z[v^{-\frac{1}{2}}] \cdot \bbK_{\mu,\mu'} \diamond \mathfrak{D}(E_{\fri,\bfc},F_{\fri',\bfc'}).
    \end{aligned}
    \end{equation}
    Then $\{ C^\imath_{\la,\la',\ba,\ba'} \mid (\la,\la') \in \Lambda^+_\bullet, (\bfa, \bfa')\in \N^{N_\bullet}\times\N^N\}$ forms a basis for $\ZhBi$. In particular, we have $C^\imath_{\la,\la',\ba,\ba'}=\bbK_{\la,\la'} \diamond C^\imath_{0,0,\ba,\ba'}=C^\imath_{\la,\la',b_{\fri,\bfa},b_{\fri',\bfa'}}$.  
    \end{proposition}
    \begin{proof}
     Following the partial order $\preceq$ on the $\Lambda^+_\bullet \times \bfC_\bullet \times \bfC$ and \eqref{eq:ibar-involution on DCB of QG}, we get
     \begin{align*}
        \iov{\bbK_{\la,\la'} \diamond C_{b_{\fri,\bfa},b_{\fri',\bfa'}}} \in \bbK_{\la,\la'} \diamond C_{b_{\fri,\bfa},b_{\fri',\bfa'}}+ \sum_{ (\la,\la',\bfa,\bfa') \prec (\mu,\mu',\bfc,\bfc')} \calA \cdot \bbK_{\mu,\mu'} \diamond C_{b_{\fri,\bfc},b_{\fri',\bfc'}}.
        \end{align*}
        Since
    \begin{equation*}
      C_{b_{\fri,\bfa},b_{\fri',\bfa'}}- \mathfrak{D}(E_{\fri,\bfa},F_{\fri',\bfa'})= C_{b_{\fri,\bfa},b_{\fri',\bfa'}}- \mathfrak{D}(b_{\fri,\bfa}^+,b_{\fri',\bfa'}^-)+ \mathfrak{D}(b_{\fri,\bfa}^+,b_{\fri',\bfa'}^-)-\mathfrak{D}(E_{\fri,\bfa},F_{\fri',\bfa'}), 
    \end{equation*}
    by \eqref{eq:dual basis of U to tensor basis}, \eqref{eq:Wb-WPBW-1} and the partial order $\preceq$ on the $\Lambda^+_\bullet \times \N^{N_\bullet}\times\N^N$, we have
    \begin{equation}\label{eq:DCB-PBW and PBW-DCB}
      \begin{aligned}
      \bbK_{\la,\la'} \diamond C_{b_{\fri,\bfa},b_{\fri',\bfa'}}\in& \bbK_{\la,\la'} \diamond \mathfrak{D}(E_{\fri,\bfa},F_{\fri',\bfa'})\\ &+\sum_{\substack{(\la,\la',\bfa,\bfa') \prec (\mu,\mu',\bfc,\bfc')\\\wht(b_{\fri',\ba'})=\wht(b_{\fri',\bfc'})}}v^{-\frac{1}{2}} \Z[v^{-\frac{1}{2}}] \cdot \bbK_{\mu,\mu'} \diamond \mathfrak{D}(E_{\fri,\bfc},F_{\fri',\bfc'}),\\
      \bbK_{\la,\la'} \diamond \mathfrak{D}(E_{\fri,\bfa},F_{\fri',\bfa'}) \in&\bbK_{\la,\la'} \diamond C_{b_{\fri,\bfa},b_{\fri',\bfa'}}\\
      &+\sum_{\substack{(\la,\la',\bfa,\bfa') \prec (\mu,\mu',\bfc,\bfc')\\\wht(b_{\fri',\ba'})=\wht(b_{\fri',\bfc'})}}v^{-\frac{1}{2}} \Z[v^{-\frac{1}{2}}] \cdot \bbK_{\mu,\mu'} \diamond C_{b_{\fri,\bfc},b_{\fri',\bfc'}}.
    \end{aligned}  
    \end{equation}
    The above shows that
    \begin{equation*}
      \iov{\bbK_{\la,\la'} \diamond \mathfrak{D}(E_{\fri,\bfa},F_{\fri',\bfa'})} \in \bbK_{\la,\la'} \diamond \mathfrak{D}(E_{\fri,\bfa},F_{\fri',\bfa'})+ \sum_{ (\la,\la',\bfa,\bfa') \prec (\mu,\mu',\bfc,\bfc')} \calA \cdot \bbK_{\mu,\mu'} \diamond \mathfrak{D}(E_{\fri,\bfc},F_{\fri',\bfc'}).  
    \end{equation*}
   By Lusztig's lemma, applied in each homogeneous component, we obtain the existence and uniqueness of $C^\imath_{\la,\la',\ba,\ba'}$. 
    By Theorem~\ref{thm:DCB of ihopf} and
\eqref{eq:DCB-PBW and PBW-DCB}, we see that
$C^\imath_{\la,\la',b_{\fri,\bfa},b_{\fri',\bfa'}}$
satisfies \eqref{eq:DCB of ihopf via dual PBW basis}.
By uniqueness, we obtain
\[
C^\imath_{\la,\la',\bfa,\bfa'}
=
C^\imath_{\la,\la',b_{\fri,\bfa},b_{\fri',\bfa'}}.
\]
\end{proof}

\begin{remark}
\label{rem:unique-dcb}
The uniqueness assertion in
Theorem~\ref{thm:DCB of ihopf} and
Proposition~\ref{thm:DCB of ihopf via dual PBW basis}
extends to $\ZBi$ as follows. For $(\la,\la')\in\Lambda_\bullet$ set
$C^\imath_{\la,\la',\bfa,\bfa'}=C^\imath_{\la,\la',b_{\fri,\bfa},b_{\fri',\bfa'}}$.
Then for any $(\la,\la')\in\Lambda_\bullet$,
$C^\imath_{\la,\la',b_1,b_2}$ and
$C^\imath_{\la,\la',\bfa,\bfa'}$
are the unique $\imath$bar-invariant elements satisfying
\begin{align*}
C^\imath_{\la,\la',b_1,b_2}
\in{}&
\mathbb K_{\la,\la'}\diamond C_{b_1,b_2}+\sum_{\substack{
(\mu,\mu')\in\Lambda_\bullet\\
c_1\in\bfC_\bullet,\ c_2\in\bfC}}
v^{-\frac12}\Z[v^{-\frac12}]
\mathbb K_{\mu,\mu'}\diamond C_{c_1,c_2},
\end{align*}
and
\begin{align*}
C^\imath_{\la,\la',\bfa,\bfa'}
\in{}&
\mathbb K_{\la,\la'}\diamond
\mathfrak D(E_{\fri,\bfa},F_{\fri',\bfa'})+\sum_{\substack{
(\mu,\mu')\in\Lambda_\bullet\\
(\bfc,\bfc')\in\N^{N_\bullet}\times\N^N}}
v^{-\frac12}\Z[v^{-\frac12}]
\mathbb K_{\mu,\mu'}\diamond
\mathfrak D(E_{\fri,\bfc},F_{\fri',\bfc'}),
\end{align*}
respectively.
\end{remark}

Define 
\[
\hUi:=\xi_\bullet^\imath(\widehat{\mathbf P}_\bullet^\imath)
=
\big\langle E_j,F_j,K_j,K'_j,B_i,h_i
\mid j\in\mathbb I_\bullet,\ i\in\mathbb I_\circ\big\rangle,
\]
and $\intform{\hUi}:=\xi_\bullet^\imath(\ZhBi)
.$
The dual canonical bases on $\ZhBi$ and $\ZBi$ can be transferred to those of integral forms $\intform{\hUi}$ and $\intform{\tUi}$ of iquantum groups via the isomorphism $\xi_\bullet^\imath$. 
    
\subsection{Permutations on dual canonical basis of $\Bi$.}
\label{subsec:permutations on DCB of ihopf}
Recall the anti-involution $\sigma^\star$ of $\Bi$ in \eqref{eq:def of anti on Bi}. Since the involution $\bau^\imath$ of $\Bi$ is $(\xi_\bullet^\imath)^{-1}\circ\bau^\imath\circ\xi_\bullet^\imath$ and $\sigma^\imath\circ\bau^\imath=\bau^\imath\circ\sigma^\imath$ on $\tUi$, we know $\sigma^\star\circ\bau^\imath=\bau^\imath\circ\sigma^\star$ on $\Bi$. 
\begin{proposition}\label{prop:DCB is preserved by sigma}
The dual canonical basis $\{ C^\imath_{\lambda_1,\lambda_2,b_1,b_2} \mid (\lambda_1,\lambda_2) \in \Lambda^+_\bullet, b_1 \in \bfC_\bullet, b_2 \in \bfC\}$ of $\ZhBi$ is preserved
by the anti-involution $\sigma^\star$. Moreover, 
\begin{equation}
 \sigma^\star(C^\imath_{\lambda_1,\lambda_2,b_1,b_2})= C^\imath_{\lambda_2,\lambda_1,\sigma(b_1),\sigma(b_2)}. 
\end{equation}
\end{proposition}
\begin{proof}
   We also write $\sigma$ for the anti-involution of $\ff$ fixing each $\vartheta_i$. By \cite[Lemma 3.5]{BG17a}, we have $\sigma(b)\in\mathbf{C}$ for  $b\in\mathbf{C}$. By \cite[Corollary 5.9]{CLPRW26} and \eqref{eq:formula of sigma on Bi}, for $C_{b_1,b_2}\in\bfC^\dbl\cap P_\bullet^-$, we have
    \begin{equation*}
        \sigma^\star(C_{b_1,b_2})=\sigma(C_{b_1,b_2})=C_{\sigma(b_1),\sigma(b_2)}.
    \end{equation*}

    Using the proof of the Proposition~\ref{prop:formula of sigma on Bi}, we know $\sigma^\star=\aleph_\bullet^{-1}\circ\sigma\circ\aleph_\bullet$. By \eqref{eq:twisted-linear-map}, \eqref{eq:definition of bfK} and  \eqref{eq:definition of biamond acion}, for $(\la_1,\la_2)\in \Lambda_\bullet^+$ and $x=u t_\gamma, u\in P_\bullet^-\cap\tU_{-\nu}$,
    we have
    \begin{align*}
        \aleph_\bullet^{-1}\circ\sigma\circ\aleph_\bullet(\bbK_{\lambda_1,\lambda_2}\diamond x)=&\aleph_\bullet^{-1}\circ\sigma(\varsigma_{p_\circ\lambda_2,\diamond}^{-1}v^{(\lambda_1-\lambda_2,\nu)/2}K_{\lambda_1}K'_{\lambda_2}\aleph_\bullet(x))\\
    =&\aleph_\bullet^{-1}\big(\varsigma_{p_\circ\lambda_2,\diamond}^{-1}v^{(\lambda_2-\lambda_1,\nu)/2}K_{\la_2}K'_{\la_1}\sigma(\aleph_\bullet(x))\big)\\
    =&\bbK_{\lambda_2,\lambda_1}\diamond\sigma^\star(x).
    \end{align*}
    The third equality follows from $\varsigma_{p_\circ\lambda_2,\diamond}=\varsigma_{p_\circ\lambda_1,\diamond}$ for $(\la_1,\la_2)\in \Lambda_\bullet^+$.

    Applying $\sigma^\star$ to Theorem~\ref{thm:DCB of ihopf}, we get
    \[ \sigma^\star(C^\imath_{\lambda_1,\lambda_2,b_1,b_2}) \in \bbK_{\la_2,\la_1} \diamond C_{\sigma(b_1),\sigma(b_2)}+\sum v^{-\frac{1}{2}} \Z[v^{-\frac{1}{2}}] \cdot \bbK_{\lambda_1',\lambda_2'} \diamond C_{b_1',b_2'}. \]
    Since $\sigma^\star\circ\bau^\imath=\bau^\imath\circ\sigma^\star$ on $\Bi$, we know that $\ov{\sigma^\star(C^\imath_{\lambda_1,\lambda_2,b_1,b_2})}^\imath=\sigma^\star(C^\imath_{\lambda_1,\lambda_2,b_1,b_2})$.
    Using Remark~\ref{rem:unique-dcb}, we obtain $\sigma^\star(C^\imath_{\lambda_1,\lambda_2,b_1,b_2})= C^\imath_{\lambda_2,\lambda_1,\sigma(b_1),\sigma(b_2)}$. 
\end{proof}

\begin{lemma}\label{lem:def-tau-Bi}
  There exists an involution $\widehat{\tau}$ on $\Bi$ given by $\widehat{\tau}(ut_\la)=\tau(u)t_{\tau\la}$, for $u\in P_\bullet^-,\la\in Q_\circ$.
\end{lemma}
\begin{proof}
  Since $\tau$ is an involution of $\tU$ and $\tau$ preserves $\tUi$, we can define
  \begin{equation*}
      \widehat{\tau}=(\xi_\bullet^\imath)^{-1}\circ\tau\circ\xi_\bullet^\imath:\Bi\longrightarrow\Bi.
  \end{equation*}
  Since $\tau$ preserves $\cP_\bullet^-$, we can find that $\tau$ commutes with $\psi,\wpb$ of $\cP_\bullet^-$ and $\sigma^\imath, \bau^\imath$ of $\tUi$.
  By \eqref{eq:decomposition of wpl}, we have
\begin{align*}
\wpb\circ\aleph_\bullet\circ\widehat{\tau}=&\psi\circ\sigma^\imath\circ\bau^\imath\circ\tau\circ\xi_\bullet^\imath
    =\tau\circ\wpb\circ\aleph_\bullet=\wpb\circ\tau\circ\aleph_\bullet.
\end{align*}
Thus, we get $\widehat{\tau}=\aleph_\bullet^{-1}\circ\tau\circ\aleph_\bullet$.
  For $u\in P_\bullet^-,\la\in Q_\circ$, by \eqref{eq:twisted-linear-map} and $d_\tau(\la)=d_\tau(\tau\la)$, we can find that $\widehat{\tau}(ut_\la)=\tau(u)t_{\tau\la}$.
\end{proof}
Clearly, for $x\in\Bi$,
\begin{equation}\label{eq:tau commute bar and formula}
   \widehat{\tau}(\ov x^\imath)=\overline{(\widehat{\tau}(x))}^\imath,\qquad \widehat{\tau}(\bbK_{\lambda_1,\lambda_2} \diamond x)=\bbK_{\tau\lambda_1,\tau\lambda_2} \diamond \widehat{\tau}(x). 
\end{equation}
Note that $\tau$ is a Hopf automorphism of $\tB$ and $\tau(a^\pm)=\tau(a)^\pm$ for $a\in\tB$. Since $\tau$ preserves the Hopf pairing  of $\tB$ and commutes with the antipode $S_B$, by \eqref{eq:inverse of tPhi in positive-negative} and \eqref{eq:definition of W}, we have
\begin{equation}\label{eq:tau commute W}
    \tau(\mathfrak{D}(x,y))=\mathfrak{D}(\tau(x),\tau(y)),\qquad x\in L_\bullet^+, y\in\U^-.
\end{equation}

Recall $\fri=(i_1,\cdots,i_{N_\bullet})$ and $\fri'=(i'_1,\cdots,i'_N)$ are reduced expressions of $\bw$ and $w_0$, respectively. Since $\tau(\I)=\I$ and $\tau(\bI)=\bI$, we know
\begin{equation*}
    \ell(w_0)=\ell(\tau^2(w_0))\leq\ell(\tau(w_0))\leq\ell(w_0),\quad\ell(\bw)=\ell(\tau^2(\bw))\leq\ell(\tau(\bw))\leq\ell(\bw).
\end{equation*}
So $\tau\fri=(\tau i_1,\cdots,\tau i_{N_\bullet})$ and $\tau\fri'=(\tau i'_1,\cdots,\tau i'_N)$ are reduced expressions of $\bw$ and $w_0$. Thus, we have $\tau(\vartheta_{\fri,\bfa})=\vartheta_{\tau\fri,\bfa}$ and $\tau(\mathfrak{D}(E_{\fri,\bfa},F_{\fri',\bfa'}))=\mathfrak{D}(E_{\tau\fri,\bfa},F_{\tau\fri',\bfa'})$. By the bar-invariant characterization in \cite[Theorem 1.1]{BG17b},
$\tau(b_{\fri,\bfa})=b_{\tau\fri,\bfa}$ and
$\tau(b_{\fri',\bfa'})=b_{\tau\fri',\bfa'}$.
\begin{proposition}\label{prop:DCB is preserved by tau}
The dual canonical basis $\{ C^\imath_{\lambda_1,\lambda_2,b_1,b_2} \mid (\lambda_1,\lambda_2) \in \Lambda^+_\bullet, b_1 \in \bfC_\bullet, b_2 \in \bfC\}$ of $\ZhBi$ is preserved
by the involution $\widehat{\tau}$. Moreover, \[
\widehat\tau(C^\imath_{\lambda_1,\lambda_2,b_1,b_2})
=
C^\imath_{\tau\lambda_1,\tau\lambda_2,
\tau(b_1),\tau(b_2)}.
\]   
\end{proposition}
\begin{proof}
By \eqref{eq:tau commute W} and Lemma~\ref{lem:def-tau-Bi}, we have 
\begin{equation*}
 \widehat{\tau}(\bbK_{\lambda_1,\lambda_2} \diamond \mathfrak{D}(E_{\fri,\bfa},F_{\fri',\bfa'}))=\bbK_{\tau\lambda_1,\tau\lambda_2} \diamond \mathfrak{D}(E_{\tau\fri,\bfa},F_{\tau\fri',\bfa'}).   
\end{equation*}
It follows from applying $\widehat{\tau}$ to \eqref{eq:DCB of ihopf via dual PBW basis} that
\begin{equation*}
    \widehat{\tau}(C^\imath_{\la,\la',\ba,\ba'}) \in \bbK_{\tau\la,\tau\la'} \diamond \mathfrak{D}(E_{\tau\fri,\bfa},F_{\tau\fri',\bfa'})+\sum v^{-\frac{1}{2}} \Z[v^{-\frac{1}{2}}] \cdot \bbK_{\mu,\mu'} \diamond \mathfrak{D}(E_{\tau\fri,\bfc},F_{\tau\fri',\bfc'}).
\end{equation*}
By \eqref{eq:tau commute bar and formula}, we know that $\ov{\widehat{\tau}(C^\imath_{\la,\la',\ba,\ba'})}^\imath=\widehat{\tau}(C^\imath_{\la,\la',\ba,\ba'})$. 
Applying Proposition~\ref{thm:DCB of ihopf via dual PBW basis}
to the reduced expressions $\tau\fri$ and $\tau\fri'$,
by Remark~\ref{rem:unique-dcb}, we obtain
$\widehat{\tau}(C^\imath_{\la,\la',\ba,\ba'})=C^\imath_{\tau\la,\tau\la',b_{\tau\fri,\bfa},b_{\tau\fri',\bfa'}}$.
\end{proof}

Combining Propositions \ref{prop:DCB is preserved by sigma} and \ref{prop:DCB is preserved by tau}, we get the following theorem.
\begin{theorem}
\label{thm:dcb-antiinvol-tau}
   The dual canonical basis of $\tUi$ is invariant under the anti-involution $\sigma^\imath$ and the diagram involution $\tau$.
\end{theorem}

Recall the automorphism ${}^\star\tTT_i$ of $\Bi$ for $i\in\bI$ defined in \eqref{eq:RBS on A and B}.
\begin{proposition}\label{prop:ibraid on DCB for i is bI}
 The dual canonical basis $\{ C^\imath_{\lambda_1,\lambda_2,b_1,b_2} \mid (\lambda_1,\lambda_2) \in \Lambda_\bullet, b_1 \in \bfC_\bullet, b_2 \in \bfC\}$ of $\ZBi$ is preserved
by the automorphism ${}^\star\tTT_i^{\pm1}$ of $\Bi$ for $i\in\bI$.   
\end{proposition}
\begin{proof}
  By Proposition~\ref{prop:BG2U} and \cite[Corollary 5.7]{CLPRW26}, for $i\in\bI$, we know that $\tT_i^{\pm1}(\bfC^\dbl\cap P_\bullet^-)=\bfC^\dbl\cap P_\bullet^-$. 
  
  Using Lemmas \ref{lem:RBS of ihopf for bI} and \ref{lem: applied formula of RBS on ihopf}, for $(\lambda_1,\lambda_2) \in \Lambda_\bullet, b_1 \in \bfC_\bullet, b_2 \in \bfC$, we have
  \begin{equation*}
    {}^\star\tTT_i^{\pm1}(\bbK_{\lambda_1,\lambda_2} \diamond C_{b_1,b_2})=\bbK_{s_i\lambda_1,s_i\lambda_2} \diamond\tT_i^{\pm1}(C_{b_1,b_2}).
  \end{equation*}
  Since $\tT_i^{\pm1}$ preserves $\bfC^\dbl\cap P_\bullet^-$, applying the above to Theorem~\ref{thm:DCB of ihopf}, we get
\[{}^\star\tTT_i^{\pm1}(C^\imath_{\lambda_1,\lambda_2,b_1,b_2}) \in \bbK_{s_i\lambda_1,s_i\lambda_2} \diamond\tT_i^{\pm1}(C_{b_1,b_2})+\sum v^{-\frac{1}{2}} \Z[v^{-\frac{1}{2}}] \cdot \bbK_{\lambda_1',\lambda_2'} \diamond C_{b_1',b_2'}.\]
Following \eqref{eq:RBS on A and B} and Lemma~\ref{lem:bauc-braid}, we know that $\ov{{}^\star\tTT_i^{\pm1}(C^\imath_{\lambda_1,\lambda_2,b_1,b_2})}^\imath={}^\star\tTT_i^{\pm1}(C^\imath_{\lambda_1,\lambda_2,b_1,b_2})$. Thus, by \eqref{eq:star of bfK}, \eqref{eq:definition of biamond acion} and Remark~\ref{rem:unique-dcb}, we get
\begin{equation*}
  {}^\star\tTT_i^{\pm1}(C^\imath_{\lambda_1,\lambda_2,b_1,b_2})\in\{ C^\imath_{\lambda_1,\lambda_2,b_1,b_2} \mid (\lambda_1,\lambda_2) \in \Lambda_\bullet, b_1 \in \bfC_\bullet, b_2 \in \bfC\}.  
\end{equation*}  
\end{proof}

\begin{proposition}\label{thm:ibraid on DCB for bw and i is wI}
 The dual canonical basis $\{ C^\imath_{\lambda_1,\lambda_2,b_1,b_2} \mid (\lambda_1,\lambda_2) \in \Lambda_\bullet, b_1 \in \bfC_\bullet, b_2 \in \bfC\}$ of $\ZBi$ is preserved
by the automorphism ${{}^\star\tTT_{w_\bullet}}\circ{{}^\star\tTT_i}$ of $\Bi$ for $i\in\wI$.   
\end{proposition}
\begin{proof}
   Recall that $\frb$ is a reduced expression of $\bw$, and that $\varpi_i$ and $\varpi_i'$ are reduced expressions of $w_0$ from Subsection~\ref{subsec:RBS transfer dual PBW bases}. Applying Proposition~\ref{thm:DCB of ihopf via dual PBW basis} to $\tau_{\bullet,i}\frb$ and $\varpi_i$, and using Remark~\ref{rem:unique-dcb} to allow arbitrary Cartan elements, we obtain
   \begin{equation}\label{eq:apply taub and varphi to DCB via PBW}
        \begin{aligned}
      C^\imath_{\la,\la',\ba,\ba'} \in &\bbK_{\la,\la'} \diamond \mathfrak{D}(E_{\tau_{\bullet,i}\frb,\bfa},F_{\varpi_i,\bfa'})\\
        &+\sum_{(\la,\la',\bfa,\bfa') \prec (\mu,\mu',\bfc,\bfc')} v^{-\frac{1}{2}} \Z[v^{-\frac{1}{2}}] \cdot \bbK_{\mu,\mu'} \diamond \mathfrak{D}(E_{\tau_{\bullet,i}\frb,\bfc},F_{\varpi_i,\bfc'}) . 
    \end{aligned}
    \end{equation}
    To apply Theorem~\ref{prop:RBS of ihopf on dual PBW}, write $\bfa=\bfa_\bullet^+, \ba'=(\bfa_i, \bfa^-_\bullet,\bfa'_i)$. Then applying ${{}^\star\tTT_{w_\bullet}}\circ{{}^\star\tTT_i}$ to \eqref{eq:apply taub and varphi to DCB via PBW} we get
    \begin{align*}
     {{}^\star\tTT_{w_\bullet}}\circ{{}^\star\tTT_i}(C^\imath_{\la,\la',\bfa_\bullet^+,(\bfa_i, \bfa^-_\bullet,\bfa'_i)}) \in &\bbK_{\gamma,\gamma'} \diamond \mathfrak{D}(E_{\tau\frb,\bfa_\bullet^-},F_{\varpi_i',(\bfa'_i, \bfa^+_\bullet,\bfa_i)})\\
     &+\sum v^{-\frac{1}{2}} \Z[v^{-\frac{1}{2}}] \cdot \bbK_{\mu,\mu'} \diamond \mathfrak{D}(E_{\tau\frb,\bfc},F_{\varpi_i',\bfc'}),
    \end{align*}
    where $\gamma=w_{\bullet,i}\lambda-\tau_{\bullet,i}(\nu_1+\nu_2), \gamma'=w_{\bullet,i}\lambda'+\tau_{\bullet,i}(\theta\nu_1-\mu)$.
    
    By Lemma~\ref{lem:bauc-braid}, we know that $\ov{{}^\star\tTT_{w_\bullet}\circ{{}^\star\tTT_i}(C^\imath_{\la,\la',\bfa_\bullet^+,(\bfa_i, \bfa^-_\bullet,\bfa'_i)})}^\imath={}^\star\tTT_{w_\bullet}\circ{{}^\star\tTT_i}(C^\imath_{\la,\la',\bfa_\bullet^+,(\bfa_i, \bfa^-_\bullet,\bfa'_i)})$.  If we write $\bfc_1=\bfa_\bullet^-$ and $\bfc_2=(\bfa'_i, \bfa^+_\bullet,\bfa_i)$, applying Proposition~\ref{thm:DCB of ihopf via dual PBW basis}
to the reduced expressions $\tau\frb$ and $\varpi_i'$,
by Remark~\ref{rem:unique-dcb}, we get
    \begin{equation*}
      {{}^\star\tTT_{w_\bullet}}\circ{{}^\star\tTT_i}(C^\imath_{\la,\la',\bfa_\bullet^+,(\bfa_i, \bfa^-_\bullet,\bfa'_i)})=C^\imath_{\gamma,\gamma',b_{\tau\frb,\bfc_1},b_{\varpi_i',\bfc_2}}.  
    \end{equation*}
\end{proof}

Now we can obtain the main result on the invariance of the dual canonical basis under braid group symmetries.

\begin{theorem}
\label{thm:braid-DCB}
The dual canonical basis of $\tUi$ is invariant
under the braid group action of
$\mathrm{Br}(W_\bullet)\rtimes\mathrm{Br}(W^\circ)$.
In particular, it is preserved by
$\tTT_i$ ($i\in\I_\circ$) and $\tT_i$ ($i\in\I_\bullet$).
\end{theorem}

\begin{proof}
It is equivalent to proving the result for the dual canonical basis of $\Bi$. 

For $j\in\bI$, the assertion follows from
Proposition~\ref{prop:ibraid on DCB for i is bI}. In particular,
both ${}^\star\tTT_{w_\bullet}$ and $({}^\star\tTT_{w_\bullet})^{-1}$
permute the dual canonical basis of $\ZBi$.
For $i\in\wI$, by Proposition~\ref{thm:ibraid on DCB for bw and i is wI},
the composite ${}^\star\tTT_{w_\bullet}\circ{}^\star\tTT_i$
also permutes this basis. Hence so does
\[
    {}^\star\tTT_i=({}^\star\tTT_{w_\bullet})^{-1}
    \circ({}^\star\tTT_{w_\bullet}\circ{}^\star\tTT_i).
\]
The assertion now follows from Theorem~\ref{thm:semidirect braid group action}
and the definition of the transported action in \eqref{eq:RBS on A and B}.
\end{proof}

\end{document}